\documentclass[11pt,letterpaper]{article}

\usepackage[margin=1in]{geometry}
\usepackage[T1]{fontenc}
\usepackage[utf8]{inputenc}
\usepackage{lmodern}
\usepackage{amsmath,amssymb,amsthm,mathtools}
\usepackage{xcolor}
\usepackage{doi}
\usepackage{booktabs}
\usepackage{array}
\usepackage{hyperref}
\usepackage{xspace}
\usepackage{microtype}
\usepackage{enumitem}

\hypersetup{colorlinks=true,linkcolor=blue!50!black,citecolor=blue!50!black,urlcolor=blue!50!black}

\newtheorem{theorem}{Theorem}[section]
\newtheorem{lemma}[theorem]{Lemma}
\newtheorem{proposition}[theorem]{Proposition}
\newtheorem{corollary}[theorem]{Corollary}

\newtheorem{example}[theorem]{Example}
\newtheorem{remark}[theorem]{Remark}
\theoremstyle{definition}
\newtheorem{definition}[theorem]{Definition}

\newcommand{\Ddet}{\operatorname{Ddet}}
\newcommand{\diag}{\operatorname{diag}}
\newcommand{\F}{\mathbb F}

\newcommand{\eps}{\varepsilon}

\title{Dodgson Condensation, Q- and T-Systems, and Recurrences for Structured Determinants}
\author{Max A. Alekseyev\thanks{The George Washington University, Washington, DC, USA. Email: \href{mailto:maxal@gwu.edu}{maxal@gwu.edu}} \and Dmitry I. Khomovsky\thanks{Lomonosov Moscow State University, Moscow, Russia. Email: \href{mailto:khomovskij@physics.msu.ru}{khomovskij@physics.msu.ru}}}
\date{}

\begin{document}
\maketitle

\begin{abstract}
Dodgson condensation computes a determinant by repeatedly taking
adjacent $2\times2$ determinants and dividing by entries from an
earlier layer.  We allow the initial divisors to be specified
independently, subject to compatibility at zeros.  We ask how many
previous values suffice to compute the next one as the matrix grows.

For a band with $m_1$ diagonals below and $m_2$ above the main diagonal,
we obtain a linear recurrence of order at most $\binom{m_1+m_2}{m_1}$
for generic data.  When both input arrays are constant along diagonals,
the coefficients are constant.  When the entries vary, we compute
the coefficients by applying the same rational formulas to a moving
window of fixed size.  The two cases lead to finite systems of
condensation identities called Q-systems and T-systems, respectively.

With equal bandwidths and symmetric divisors, reflection across the
main diagonal can reduce the number of minors needed at each step.
For generic data in odd characteristic we determine the least order
attainable with a fixed window.  For symmetric matrices the order counts
lattice paths with a height restriction.  For skew-symmetric matrices
the odd terms vanish and the order for the even terms is half the
general bound.  Applications include matrices with positive odd powers
of $|i-j|$ off the diagonal and permanents of pentadiagonal matrices
with zero diagonal.
\end{abstract}

\section{Introduction}
How many preceding determinants suffice to compute the next one
as a matrix grows?  For a tridiagonal matrix with constant diagonals,
expansion along the last row gives a linear recurrence of order two.
Dodgson condensation \cite{Dodgson1866} takes a different route to
the same determinants.  It combines four overlapping minors, subtracts
two products, and divides by the minor of their common interior.
This nonlinear rule still makes sense if we replace the initial
divisors, ordinarily all equal to one, by an independent array.
The result can then fail to be linear even in a single row
(Proposition~\ref{prop:nolaplace}).  We ask what makes a short
\emph{linear} recurrence possible in this setting.

Take a tridiagonal matrix with $3$ on the main diagonal and $1$ on
both adjacent diagonals.  In the first step use divisors $2$ on the
main diagonal and $1$ elsewhere.  Keep entries outside the three
diagonals zero as in Section~\ref{sec:zeros-regularization}.
For the leading block of size $n$, write $D_n$ for the final value.
Then $D_1=3$ and $D_2=(3^2-1)/2=4$.  On each adjacent diagonal the
value stays $1$, since the corresponding $2\times2$ block has diagonal
entries $1,1$, an off-band zero and divisor $1$.  Thus
\[
 D_{n+1}D_{n-1}=D_n^2-1\qquad(n\ge2).
\]
Starting from $3,4$, this gives $5,6,7,\ldots$ over the rationals.
Indeed, $D_n=n+2$ satisfies the identity and the initial conditions.
Thus the same values satisfy $D_{n+1}=2D_n-D_{n-1}$.  The issue for
wider bands is how to find the linear relation directly from the input.

\paragraph{From condensation to a linear recurrence.}
We work with two arrays, one giving the entries and the other the
initial divisors.  We call the data \emph{coherent} when we take the
blocks of all sizes from the same two arrays.
A \emph{connected minor} uses consecutive rows and consecutive columns.
We follow the values for blocks starting on the main diagonal
(the principal values) together with those starting on nearby diagonals
(the shifted values).  For Toeplitz arrays, whose entries are constant
along each diagonal, only the size and the diagonal offset matter.
The resulting equations form a finite Q-system.  When the starting
position also matters, retaining it gives a finite T-system.
In both descriptions it is the number of offsets that is finite.

Let $m_1$ and $m_2$ be the lower and upper bandwidths of the first
array and put $d:=m_1+m_2$.  The shifted values one diagonal inside the edge of the band
satisfy an auxiliary linear recurrence of order $d$.  We recover its coefficients by solving a $d\times d$ linear
system in the original data.  Up to a known factor, the principal
value is a determinant formed from $m_1$ solutions of this recurrence.
Place $d$ successive values of each solution in a column.  Choosing
$m_1$ rows in all possible ways gives $\binom d{m_1}$ minors.
We call this list of minors the \emph{state}.  By the Cauchy--Binet
formula, each minor at the next step is a linear combination of
the current minors.  The matrix of these combinations is the
\emph{transfer matrix}.  Eliminating the other coordinates gives a
recurrence for the principal value alone
(Theorems~\ref{thm:inherit}, \ref{thm:nonaut}, and~\ref{thm:rawgeneral}).
Here we have described the case $m_1,m_2>0$.  A one-sided band gives
a first-order relation directly.

\paragraph{What symmetry saves.}
We call data \emph{generic} when we treat the free entries as
indeterminates subject to the stated constraints.  Consider such data
in characteristic zero.  Suppose the first array has
two diagonals on each side and the divisor array is symmetric.  The construction uses two solutions of a
fourth-order recurrence.  A table with four rows and two columns has
six two-row minors.  If the first array is symmetric as well, the six
minors satisfy a linear relation, so five suffice.  Equation~\eqref{eq:primitiveconstraintm2}
shows how to recover the omitted minor from just two of the others.
If the first array is skew-symmetric, the odd principal values
vanish and three coordinates suffice at even sizes
(Theorem~\ref{thm:nonautreflection}).

The same idea works for wider bands.  Reflection across
the main diagonal gives a bilinear pairing of two solutions.  Advancing
both solutions multiplies the pairing by a known factor.  For the
solutions that represent the principal value the pairing vanishes,
so the resulting constraints on their minors persist at every step.
Section~\ref{sec:rawreflectiongeneral} constructs the pairing directly
from the recurrence coefficients.

\paragraph{When the order is best possible.}
For Toeplitz data the coefficients are constant, and we prove sharp
bounds for both reflection symmetries in characteristic zero
(Theorem~\ref{thm:symsharp}).  For varying entries, a restriction on
the coefficients is essential.  If the coefficients could depend on the outputs themselves,
the ratio of consecutive nonzero outputs would give a first-order rule.  Instead, at each size we use the same rational functions of the
input entries within a fixed distance of the growing edge.
We call such a rule \emph{local}.  An order bound is \emph{generically sharp}
if no smaller order works identically for the family, although
particular choices of the entries may admit shorter recurrences.

To prove a lower bound we vary the initial blocks while keeping all
later input entries identical.  Far enough along, a local rule must
use the same coefficients for every one of these choices.  Wherever
the leading coefficient stays nonzero, the first $r$ values determine
the rest by a rule of order $r$.  Hence at most $r$ output sequences
can be linearly independent on that common tail.  We construct enough independent outputs to attain
the upper bounds, as proved in Theorems~\ref{thm:oddcharsharp}
and~\ref{thm:oddcharskewsharp}.  For symmetric data in odd characteristic
$p$, the order for bandwidths $(m,m)$ counts paths of $m$ steps from
height zero back to zero, staying between $0$ and $p-2$.  A step goes
up or down by one or stays level in either of two colors.  Of the $42$
nonnegative paths for $m=4$, only the path up, up, down, down reaches
height two.  Characteristic three therefore leaves $41$ coordinates.

\paragraph{Relation to earlier work.}
The two initial arrays specify data for the octahedron recurrence
\cite{RobbinsRumsey1986,Speyer2007}.  Its name comes from the six
positions in a single identity, four in one layer and one in each
neighboring layer.

Condensation has long been used to exploit structured determinant
families.  Krattenthaler \cite[Section~2.3]{Krattenthaler1999} describes
proofs in which neighboring minors are identified by parameter shifts;
Amdeberhan and Zeilberger \cite{AmdeberhanZeilberger2001} use this
mechanism for computer-assisted determinant evaluation, including
hypergeometric Toeplitz and Hankel families.  Lunnon's number walls
\cite[Sections~3--5]{Lunnon2001} encode linear recurrence information in
arrays of Toeplitz determinants and use frame identities at zero windows.
His generalized walls already start from two initial sequences, with
compatibility conditions and additional frame data where required
\cite[Section~6]{Lunnon2001}.

Adjacent-minor constraints also connect with rank and linearization.
Bergeron and Reutenauer \cite[Section~3]{BergeronReutenauer2010} describe
rank-$k$ arrays with adjacent order-$k$ minors equal to one through an
initial block and row and column recurrence coefficients.  Their rank
criterion from these normalized minors requires nonvanishing adjacent
minors of order $k-1$.  Fallat, Gupta, and Johnson
\cite{FallatGuptaJohnson2025} prove that every condensed layer of a totally
positive Hankel matrix is again Hankel and totally positive; they also
give a counterexample to preservation of total positivity for general
totally positive matrices.

Ordinary banded
Toeplitz determinant recurrences and their compound-matrix interpretation
go back to Shevelev \cite{Shevelev1991,Shevelev1992,Shevelev1993}; related
banded recurrence algorithms appear in \cite{DuDaFonsecaPereira2022}.
Dodgson reduction has also been used to exploit double-band structure
\cite{DuDaFonseca2022,DuDaFonsecaCorrection,DuDaFonsecaMiskolc2023}.
The determinantal Q/T-system solutions used below are due to Di Francesco
and Kedem \cite{DiFrancescoKedem2010SIGMA,DiFrancescoKedem2009T}.
We use these solutions to recover the recurrence coefficients from the
two input arrays, to construct the pairing imposed by reflection, and
to determine when the resulting order bounds are sharp.

The companion paper on vaporisation \cite{AlekseyevKhomovskyVapor2026}
asks when condensation turns a dense matrix into a banded one.
It also constructs ordinary matrices whose consecutive layers of minors
give specified data.  Here we start directly with the two layers.
We can therefore work even when no such ordinary matrix is given.
When both methods apply, they can give the same scalar recurrence
from different sets of intermediate quantities.

\paragraph{Organization.}
Section~\ref{sec:generalized} defines the two-layer update and explains
what to do when a divisor vanishes.
Section~\ref{sec:structural-compression} recalls how a band can arise
after several steps of ordinary condensation.
Section~\ref{sec:banded} treats Toeplitz data.
Section~\ref{sec:variable} allows the entries to vary along the diagonals
and constructs the recurrence and the reflection pairing.
Section~\ref{sec:reflection-coordinates} selects independent coordinates
and proves the local lower bounds.  For explicit formulas in small
bandwidths, including the reduction from six minors to five, see
Section~\ref{sec:selected-applications}.

\section{Generalized Dodgson condensation}\label{sec:generalized}

Let $A=(a_{ij})$ be an $n\times n$ matrix and let $B=(b_{ij})$ be an
$(n-1)\times(n-1)$ matrix over a field $\F$.  The first step replaces
each adjacent $2\times2$ block of $A$ by its determinant divided by
the corresponding entry of $B$.  For the next step the divisors are
the interior entries of $A$.  Thus even when all entries of $B$ are
nonzero, as we assume initially, a zero inside $A$ can cause a
division by zero one step later.  The following compatibility condition
forces the corresponding numerator to vanish as well.

\begin{definition}\label{def:unit}
The pair $(A,B)$ is a \emph{Dodgson block} (a \emph{Dodgson two-layer block}) if every internal zero of $A$ is
compatible with the corresponding $2\times2$ minor of $B$: whenever
$1<i<n$, $1<j<n$, and $a_{ij}=0$, one has
\begin{equation}\label{eq:compat}
 \det\begin{bmatrix}
 b_{i-1,j-1}&b_{i-1,j}\\
 b_{i,j-1}&b_{i,j}
 \end{bmatrix}=0.
\end{equation}
\end{definition}

Starting from $A^{(0)}:=A$ and $B^{(0)}:=B$, define recursively
\begin{align}
 a_{ij}^{(k+1)}
 &=\frac{a_{ij}^{(k)}a_{i+1,j+1}^{(k)}
       -a_{i,j+1}^{(k)}a_{i+1,j}^{(k)}}{b_{ij}^{(k)}},
 \label{eq:condA}\\
 b_{ij}^{(k+1)}&:=a_{i+1,j+1}^{(k)}.
 \label{eq:condB}
\end{align}
Here $A^{(k)}$ has order $n-k$ and $B^{(k)}$ has order $n-k-1$.

\begin{definition}
The \emph{generalized Dodgson determinant} is the scalar remaining after
$n-1$ iterations:
\[
 \Ddet(A,B):=a_{11}^{(n-1)}.
\]
The pair $(A^{(k)},B^{(k)})$ is the $k$th \emph{descendant} of $(A,B)$.
At singular data these values require the specified-continuation convention
of Section~\ref{sec:zeros-regularization}.
\end{definition}

We call $A$ \emph{$(m_1,m_2)$-banded} if $a_{ij}=0$ whenever
$j-i$ lies outside $[-m_1,m_2]$.  The band is \emph{balanced} if
$m_1=m_2=m$.  A sufficiently large banded matrix necessarily has
interior zeros, even when every entry inside the band is nonzero.

\begin{proposition}
\label{prop:forcedrawzero}
Suppose that the first layer $A$ is $(m_1,m_2)$-banded.  If
$n\ge m_2+4$, then the second condensation update necessarily encounters the
zero denominator
\[
 b_{1,m_2+2}^{(1)}=a_{2,m_2+3}^{(0)}=0.
\]
Likewise, if $n\ge m_1+4$, then
\[
 b_{m_1+2,1}^{(1)}=a_{m_1+3,2}^{(0)}=0.
\]
Consequently, if
\[
 n\ge \min(m_1,m_2)+4,
\]
a literal implementation requiring every displayed division in
\eqref{eq:condA} to have nonzero denominator is impossible, independently of
the ground field and independently of the initial layer $B$.  In the balanced
case $(m,m)$ this obstruction begins at $n=m+4$.
\end{proposition}

\begin{proof}
The identity \eqref{eq:condB} gives
$b_{ij}^{(1)}=a_{i+1,j+1}^{(0)}$.  If $n\ge m_2+4$, then
$(i,j)=(1,m_2+2)$ is a valid entry of the $(n-2)\times(n-2)$ layer
$B^{(1)}$, while the corresponding entry of $A$ has column--row offset
$m_2+1$ and hence vanishes by upper bandedness.  The lower-band statement is
the transpose argument with $(i,j)=(m_1+2,1)$.  At the next update these
entries occur as denominators in \eqref{eq:condA}.  Thus ordinary division
cannot continue entrywise without the compatibility/regularization
interpretation.
\end{proof}

\begin{remark}
\label{rem:forcedrawzero}
Proposition~\ref{prop:forcedrawzero} shows that zero intermediate
denominators are not a rare singular specialization in the banded problem:
they are forced by the zero region itself once the block is large enough.
Accordingly, finite-field nonvanishing questions should be posed only after
passing to the finite Q/T-system strip, where the forced exterior zero region
has already been removed.
\end{remark}

\subsection{Relation with the octahedron recurrence}

An identity proved for generic data applies wherever its rational
expressions are defined.
The evolution above is a finite-region form of the
consecutive-layer rational recurrence studied by Robbins and Rumsey
\cite{RobbinsRumsey1986}.  They allowed arbitrary data on the second
initial layer, as recalled explicitly by Speyer
\cite[Section~1.1]{Speyer2007}.  The coefficient form replaces the minus
sign in \eqref{eq:condA} by $+\lambda$; setting $\lambda=-1$ recovers
the displayed update.  The usual $\lambda$-determinant also fixes the
second initial layer to be all ones.  Thus $\Ddet(A,B)$ denotes a
matrix-shaped specialization of an established recurrence.  Laurent,
path, matching, and cluster models describe its generic evolution
\cite{Speyer2007,deKemmeterRobertRuelle2024}.

Di Francesco's network formulas also express selected T-system values as
ordinary determinant minors, with boundary factors absorbed into path-end
weights, including arbitrary data on both initial layers
\cite[Section~6.3]{DiFrancesco2013Lambda}.  The present questions impose
banded or Toeplitz structure and reflection constraints.  We seek linear
recurrences as the block size grows.  In the companion inverse problem
\cite[Section~2.3]{AlekseyevKhomovskyVapor2026}, a full ordinary ancestor
must simultaneously realize the prescribed arrays as two consecutive
connected-minor layers, with the stated depth, bandwidth, boundary data,
or compatibility across sizes.  A scalar network determinant formula
alone does not supply these additional constraints.

For orders two and three,
\begin{equation}\label{eq:ddet2}
 \Ddet(A,B)=\frac{a_{11}a_{22}-a_{12}a_{21}}{b_{11}},
\end{equation}
and
\begin{align}\label{eq:ddet3}
\Ddet(A,B)
=\frac{1}{a_{22}}\Bigg(&
 \frac{(a_{11}a_{22}-a_{12}a_{21})(a_{22}a_{33}-a_{23}a_{32})}
      {b_{11}b_{22}}\notag\\
&-\frac{(a_{12}a_{23}-a_{13}a_{22})(a_{21}a_{32}-a_{22}a_{31})}
      {b_{12}b_{21}}\Bigg).
\end{align}
Condition~\eqref{eq:compat} forces the numerator to vanish when
$a_{22}=0$.  A finite specialization also requires cancellation to the
necessary order on the chosen parameter family, as specified in
Section~\ref{sec:zeros-regularization}.

\begin{proposition}
\label{prop:nolaplace}
For an independent second layer $B$, the function $\Ddet(A,B)$ is not, in
general, linear in a row of $A$.  Consequently there is no universal ordinary
Laplace expansion
\begin{equation}\label{eq:forbiddenlaplace}
 \Ddet(A,B)=\sum_{j=1}^n a_{ij}\,C_{ij},
\end{equation}
in which every cofactor $C_{ij}$ is independent of the entries of the $i$th
row of $A$.
\end{proposition}

\begin{proof}
Already at order three, take
\[
 A=\begin{bmatrix}1&2&3\\ x&y&z\\4&5&6\end{bmatrix},
 \qquad
 B=\begin{bmatrix}1&1\\2&1\end{bmatrix}.
\]
Formula~\eqref{eq:ddet3} gives
\begin{equation}\label{eq:nolaplaceexample}
 \Ddet(A,B)=-\frac92x+\frac{5xz}{y}-z.
\end{equation}
The term $xz/y$ is homogeneous of degree one under a common scaling of the
middle row but is not additive in that row, so no representation of the form
\eqref{eq:forbiddenlaplace} can hold identically.

More generally, write
\[
 A=\begin{bmatrix}a&b&c\\d&e&f\\g&h&i\end{bmatrix},
 \qquad B=\begin{bmatrix}p&q\\r&s\end{bmatrix}.
\]
In the expansion of~\eqref{eq:ddet3}, the coefficient of the nonlinear term
$df/e$ is
\begin{equation}\label{eq:laplacenonlinearcoeff}
 -\frac{bh\,(ps-qr)}{pqrs}
 =-\frac{bh\,\det B}{pqrs}.
\end{equation}
Thus the first obstruction to ordinary row multilinearity is measured
explicitly by a minor of the lower layer.  It disappears on the rank-one
locus $\det B=0$, in particular for the ordinary-determinant specialization
$B=J$.
\end{proof}

\subsection{Zeros and regularization}\label{sec:zeros-regularization}

For independent two-layer data, we first restrict to parameters for
which all divisors used in the calculation are nonzero.  We call such
a domain a \emph{chart}.
A singular specialization is admitted only when the relevant rational
expressions, simplified on a specified parameter family, have finite
values.  An auxiliary indeterminate $\eps$ may be introduced in the
underlying data, with all descendants computed consistently before
cancellation and specialization.  Local compatibility forces the first
singular numerator to vanish at the specialized block; it does not by
itself guarantee cancellation to the necessary order along that family.

For ordinary input, connected minors give canonical polynomial values
through every zero.  Once both layers are supported on a common band, we use
the continuation that retains the exterior zeros and applies \eqref{eq:condA} inside the
band.  Outside the band the undivided relation is $0=0$, so this support
prescription is part of the continuation.  When comparing with ordinary
parents, their minor identities must prove the continued exterior
vanishing, as in Theorem~\ref{thm:band-core-compression}; equality of one
specialized singular block is insufficient.  The remaining rational
formulas, and their finite specializations on this family, define the
\emph{specified forward continuation}.  This convention applies to
regularized iterates and generalized Dodgson values throughout the paper.
Identities between descendants are propagated on one common continuation
before specialization, in agreement with
\cite[Section~2.1]{AlekseyevKhomovskyVapor2026}.

\begin{remark}\label{rem:zero-quotient-is-not-zero}
Replacing a quotient by zero whenever its denominator vanishes does not
implement this convention.  For example, ordinary condensation of
\[
 H_\eps:=\begin{bmatrix}1&1&0\\1&\eps&1\\0&1&1\end{bmatrix}
\]
ends with
\[
 \frac{(\eps-1)^2-1}{\eps}=\eps-2.
\]
At $\eps=0$ the determinant is $-2$, although the unsimplified quotient
is $0/0$.  For ordinary input one may always define a zero-denominator
specialization by its connected minors, or perturb the original matrix
and cancel before specializing.  Independently assigning values to
undefined intermediate quotients can destroy the minor identities.
\end{remark}

The common-family requirement is visible in the slightly more general
ordinary matrix
\[
 H_\eps(u):=\begin{pmatrix}u&1&0\\1&\eps&1\\0&1&1\end{pmatrix}.
\]
Its first descendant has layers
\[
 \left(\begin{pmatrix}u\eps-1&1\\1&\eps-1\end{pmatrix},[\eps]\right).
\]
At $\eps=0$ this block is independent of $u$, whereas
$\det H_0(u)=-u-1$.  Thus ordinary parents with the same numerical singular
block can have different terminal determinants.  A common rational
continuation retains the information that this specialization loses.

\paragraph{Pivoted and connected-minor reductions.}
Sylvester reduction uses bordered minors with a common pivot core, and
Bareiss elimination uses nested cores with exact divisions
\cite{BrualdiSchneider1983,Bareiss1968}.  Dodgson condensation instead
uses overlapping consecutive row and column intervals.  Pivoting the
original matrix and recomputing its minors therefore differs from
permuting a single intermediate layer while retaining its denominator
layer.  For a comparison with pivoted reductions, see
\cite[Section~2.4]{AlekseyevKhomovskyVapor2026}.

\subsection{Desnanot--Jacobi, transpose, and homogeneity}

For a square matrix $M$, let $M_i^j$ denote deletion of row $i$ and column
$j$, with analogous notation for two deleted rows and columns.

\begin{lemma}\label{lem:DJD}
If $(A,B)$ is a Dodgson block of order $n\ge3$, then
\begin{align}\label{eq:DJD}
&\Ddet(A,B)\,
 \Ddet\!\left(A_{1,n}^{1,n},B_{1,n-1}^{1,n-1}\right)\\
&\qquad=\Ddet\!\left(A_1^1,B_1^1\right)
          \Ddet\!\left(A_n^n,B_{n-1}^{n-1}\right)
 -\Ddet\!\left(A_1^n,B_1^{n-1}\right)
          \Ddet\!\left(A_n^1,B_{n-1}^{1}\right).
\end{align}
\end{lemma}

\begin{proof}
After $k$ condensation steps, the entries of $A^{(k)}$ are the generalized
connected minors of order $k+1$ and the entries of $B^{(k)}$ are those of
order $k$, each attached to the corresponding consecutive row and column
intervals.  At the final nontrivial step, equation~\eqref{eq:condA} is exactly
\eqref{eq:DJD} for the four corner descendants.  The regularized
interpretation handles vanishing intermediate denominators.
\end{proof}

\begin{lemma}\label{lem:transpose-scale}
For an order-$n$ Dodgson block and $c\ne0$,
\[
 \Ddet(A^T,B^T)=\Ddet(A,B),
 \qquad
 \Ddet(cA,B)=c^n\Ddet(A,B).
\]
Both identities extend to regularized specializations.
\end{lemma}

\begin{proof}
Transpose invariance follows at every local update.  For homogeneity, if the
$k$th $A$-layer scales as $c^{k+1}$ and the $k$th $B$-layer as $c^k$, then
\eqref{eq:condA} makes the next $A$-layer scale as $c^{k+2}$ and
\eqref{eq:condB} makes the next $B$-layer scale as $c^{k+1}$.  The unique
entry of the final $A$-layer therefore scales as $c^n$.
\end{proof}

\begin{theorem}\label{thm:classical}
Let $J_{n-1}$ be the all-ones matrix.  Then
\[
 \Ddet(A,J_{n-1})=\det A.
\]
\end{theorem}

\begin{proof}
The two starting layers represent ordinary connected minors of orders one and
zero.  Induction with the classical Desnanot--Jacobi identity shows that the
subsequent layers contain ordinary connected minors of consecutive orders.
The final entry is therefore $\det A$.
\end{proof}

\subsection{Determinants and permanents under condensation}\label{sec:perm-condensation}

For an ordinary matrix, the \emph{permanent} is the sum in the
permutation expansion of the determinant with every permutation sign
replaced by $+1$.  Can we condense determinants and permanents together?
Write
$M_{\rm NW},M_{\rm NE},M_{\rm SW},M_{\rm SE}$ for the four adjacent
order-$(n-1)$ corner submatrices of an order-$n$ matrix $M$, and $M_\circ$
for its central order-$(n-2)$ submatrix.  All row and column orders are
inherited from $M$.  The Desnanot--Jacobi identity determines $\det M$
from the five local determinants whenever $\det M_\circ\ne0$.
Retaining the permanent of each local block as well does not in general
determine the permanent of $M$.

\begin{proposition}\label{prop:perm-local-nonclosure}
Even among $4\times4$ matrices over $\mathbb Q$ with positive entries and
nonzero determinants of all four adjacent $3\times3$ submatrices and the
central $2\times2$ submatrix, the five corresponding determinant--permanent
pairs do not determine the determinant--permanent pair of the full matrix.
\end{proposition}

\begin{proof}
Take
\[
 M:=\begin{pmatrix}
 1&2&1&2\\2&1&1&2\\1&1&2&1\\2&2&1&2
 \end{pmatrix},\qquad
 N:=\begin{pmatrix}
 1&2&1&2\\2&1&1&2\\1&1&2&1\\1&2&2&1
 \end{pmatrix}.
\]
Direct expansion gives the following values for the local blocks of
both matrices:
\[
 \begin{array}{c|rr}
 \text{block}&\text{determinant}&\text{permanent}\\\hline
 \mathrm{NW}&-4&16\\
 \mathrm{NE},\ \mathrm{SW},\ \mathrm{SE}&-3&19\\
 \text{center}&1&3
 \end{array}
\]
The central submatrix is
$M_\circ=N_\circ=\left(\begin{smallmatrix}1&1\\1&2\end{smallmatrix}\right)$.
However,
\[
 \det M=\det N=3,\qquad
 \operatorname{per}M=125,\qquad \operatorname{per}N=107.
\]
All five local determinants are nonzero, so a zero central denominator
does not account for the discrepancy.
\end{proof}

More detailed local data give a different reconstruction problem.
For an indeterminate $q$, define the full inversion polynomial of an
order-$n$ matrix $M=(m_{ij})$ by
\[
 P_q(M):=\sum_{\sigma\in S_n}q^{\operatorname{inv}(\sigma)}
                  \prod_{i=1}^n m_{i,\sigma(i)},
\]
where $S_n$ is the symmetric group and $\operatorname{inv}(\sigma)$ is the
inversion number.  Its evaluations are $P_1(M)=\operatorname{per}M$ and
$P_{-1}(M)=\det M$.  Over $\mathbb Q$, the determinant--permanent pair
records precisely the sums of its even-degree and odd-degree coefficients.
The southwest full inversion polynomials of the displayed matrices have
constant terms $2$ and $4$, respectively.  Thus
Proposition~\ref{prop:perm-local-nonclosure} does not settle reconstruction
from the five corresponding full polynomials.

For certain patterns of zeros one can change signs of entries so that
the determinant of the resulting matrix equals the original permanent.
Such a choice of signs is called a \emph{P\'olya signing}.
For a pentadiagonal matrix with zero main diagonal it suffices to
negate the first superdiagonal, for every leading block at once
(Corollary~\ref{cor:polya-pentaperm}).  In characteristic zero the
permanents then have generic local recurrence order six.  The order
drops to five on the family with nonzero off-diagonals for which the
products around each triangle of consecutive indices agree in the two
directions (Theorems~\ref{thm:penta-perm-local-minimal6}
and~\ref{thm:penta-perm-local-minimal}).  This argument applies the
determinant theory to a signed matrix.  The general two-layer
construction below concerns determinants.

\section{How condensation produces a band}
\label{sec:structural-compression}\label{sec:background}

A dense matrix can have many zero minors.  If the zeros fill the
region outside a fixed band, the subsequent condensation steps need
only keep the entries in that band.  We recall when this occurs and
which recurrence bounds are already known for ordinary determinants.

\subsection{Where the minors vanish and how many steps are needed}
For an ordinary matrix $H=(h_{ij})_{1\le i,j\le n}$ define
\begin{equation}\label{eq:qsconnectedminor}
 C_t(i,j):=\det H[i:i+t-1,j:j+t-1],\qquad C_0(i,j):=1.
\end{equation}
The index intervals in a submatrix are inclusive.  The layers after $k$
ordinary condensation steps are $C_{k+1}(i,j)$ and $C_k(i+1,j+1)$,
including at zero intermediate denominators.

For nonnegative integers $b_+,b_-$ put
\[
 \mathfrak r_+(b_+;H):=\max_c\operatorname{rank}H[1:c,c+b_++1:n],\qquad
 \mathfrak r_-(b_-;H):=\max_c\operatorname{rank}H[c+b_-+1:n,1:c].
\]
Empty rectangles have rank zero; for an infinite array use the supremum
over finite rectangles.  These are ranks outside a fixed diagonal band
\cite{EidelmanGohberg2008}.  We use the following support theorem from
the companion paper \cite[Theorem~4.1]{AlekseyevKhomovskyVapor2026}.

\begin{theorem}
\label{thm:band-core-compression}\label{thm:qscompression}
Suppose $\mathfrak r_\pm(b_\pm;H)\le r_\pm$, and put
\[
 w_\pm:=b_\pm+r_\pm,\qquad R:=\max(r_-,r_+).
\]
Then
\begin{align}\label{eq:qssupport}
 C_t(i,j)&=0&&\text{if }t>r_+\text{ and }j-i>w_+,\\
 C_t(i,j)&=0&&\text{if }t>r_-\text{ and }i-j>w_-.
\end{align}
After $R$ condensation steps the first layer is $(w_-,w_+)$-banded;
after $R+1$ steps both layers have this support.
\end{theorem}

The theorem applies to independent separated upper and lower tails,
\begin{equation}\label{eq:band-core-separated-data}
 H_{ij}:=\begin{cases}
 F_i^+(G_j^+)^T,&j-i>b_+,\\
 d_{ij},&-b_-\le j-i\le b_+,\\
 F_i^-(G_j^-)^T,&i-j>b_-,
 \end{cases}
\end{equation}
where the generator vectors have lengths $r_+$ and $r_-$, and the
entries $d_{ij}$ in the core are arbitrary.  The depth and width bounds
are generically sharp.  A converse from vanishing connected minors
requires the nonvanishing of the preceding connected minors; both the
sharpness and the regular converse are proved in
\cite[Appendix~B.1]{AlekseyevKhomovskyVapor2026}.

For a Toeplitz array, the sequence of diagonal values is its
\emph{symbol}.  Suppose that all sizes use the same infinite symbol
and that each of its two tails eventually satisfies a linear recurrence
with constant coefficients.  There is then an exact depth criterion.  The minimum first- and
second-layer depths, over all fixed widths, are $R$ and $R+1$, where $R$
is the larger minimal tail recurrence order.  The surviving widths depend on how far
out each recurrence starts to hold
\cite[Theorem~6.3]{AlekseyevKhomovskyVapor2026}.
In characteristic zero, over a splitting field, each tail eventually
becomes a sum of polynomials times geometric sequences \cite[Theorem~6.1]{AlekseyevKhomovskyVapor2026}.
Functional equations require their sampling domain to be specified; the
fixed-grid, fixed-step, and variable-step classifications are given in
\cite[Section~6.3]{AlekseyevKhomovskyVapor2026}.

Continuous upper and lower separated formulas that agree on the
diagonal can improve the support by one diagonal on each side
\cite[Theorem~6.16]{AlekseyevKhomovskyVapor2026}.
In particular, for
\[
 H_{ij}:=\sum_{\nu=1}^{r}c_\nu q_\nu^{|i-j|},\qquad
 c_\nu>0,\quad 0<q_1<\cdots<q_r<1,
\]
the exact depths are $r$ and $r+1$, and the surviving semibandwidth is
$r-1$ \cite[Proposition~6.17]{AlekseyevKhomovskyVapor2026}.
We use these layer descriptions in the nonlinear recurrence arguments
below.  Band formation itself does not imply a constant-coefficient
recurrence: already a diagonal array can have arbitrarily prescribed
nonzero principal determinants.  Translation invariance, or another
condition controlling the transfer coefficients, is a separate input.

\subsection{Recurrence bounds for ordinary banded determinants}
Write $\mathcal E$ for forward shift, $(\mathcal E F)_n:=F_{n+1}$.
A nonzero polynomial $P$ is an \emph{annihilator} of $F$ if
$P(\mathcal E)F=0$.  Its roots are the \emph{characteristic roots}
of the corresponding recurrence.  Thus an annihilator of degree $r$ gives a
homogeneous linear recurrence of order $r$ with constant coefficients.
A sequence admitting such a recurrence is called \emph{C-finite}.
We call a recurrence \emph{autonomous} when its coefficients are
constant and \emph{nonautonomous} when they depend on the index.

For a fixed $(m_1,m_2)$-banded Toeplitz matrix
$T_n=(a_{j-i})_{i,j=1}^n$, ordinary row--column expansion gives an
annihilating constant-coefficient recurrence of order at most
$\binom{m_1+m_2}{m_1}$.  To see where the count comes from,
the expansion records two sets of boundary indices, one on each side,
of the same size $j$.  There are
$\sum_j\binom{m_1}{j}\binom{m_2}{j}=\binom{m_1+m_2}{m_1}$ such pairs.
When entries vary along the diagonals the same construction gives a
transfer matrix that changes at each step
\cite{Shevelev1991,AlekseyevKhomovskyRecurrences2026}.

For a balanced band $(m,m)$ in characteristic zero, symmetry
reduces the generic order for Toeplitz determinants to $(3^m+1)/2$, and skew symmetry reduces it to $2\cdot3^{m-1}$.
These ordinary bounds and their generic sharpness are proved in
\cite{AlekseyevKhomovskySymmetries2026}.  Section~\ref{sec:symmetry}
extends them to compatible independent denominator layers.

\section{Banded Toeplitz matrices and Q-systems}\label{sec:banded}

For a Toeplitz matrix, moving a square block one place down and one
place to the right leaves it unchanged.  Thus the northwest and
southeast blocks in a condensation step give the same value.  The
other two blocks start one diagonal to either side.  This observation
will turn condensation into a system of recurrences indexed by the
diagonals of the band.

Let $T_n:=(a_{q-p})_{p,q=1}^n$ be an $(m_1,m_2)$-banded Toeplitz
matrix, and let $B_{n-1}:=(b_{q-p})_{p,q=1}^{n-1}$ be Toeplitz and
compatible with the zero region of $T_n$.  Put
\[
 \mathcal D_n^{(m_1,m_2)}:=\Ddet(T_n,B_{n-1}).
\]
Compatibility forces the far tails of $(b_s)$ to be geometric wherever
$a_s=0$.

Put
\[
 d:=m_1+m_2,\qquad c_j:=a_{j-m_1}\quad(0\le j\le d),
\]
with $c_j:=0$ outside this range.  Define the shifted layers
\begin{align*}
 T_n^{[j]}&:=\bigl(c_{j+q-p}\bigr)_{p,q=1}^n,\\
 B_{n-1}^{[j]}&:=\bigl(b_{j-m_1+q-p}\bigr)_{p,q=1}^{n-1}.
\end{align*}
For generic compatible data let
\[
 X_{j,0}:=b_{j-m_1},\qquad
 X_{j,n}:=\Ddet\bigl(T_n^{[j]},B_{n-1}^{[j]}\bigr)\quad(n\ge1).
\]
Then $X_{j,1}=a_{j-m_1}$ and
$\mathcal D_n^{(m_1,m_2)}=X_{m_1,n}$.
Thus $j=0$ and $j=d$ mark the two edges, and $j=m_1$ marks the
main diagonal.  For a balanced band this is the middle index.

\begin{lemma}\label{lem:qsystem}
For $1\le j\le d-1$ and $n\ge2$,
\begin{equation}\label{eq:qminus}
 X_{j,n}X_{j,n-2}
 =X_{j,n-1}^2-X_{j-1,n-1}X_{j+1,n-1}.
\end{equation}
The boundary sequences are geometric:
\begin{align}\label{eq:qboundaries}
 X_{0,n}&=b_{-m_1}\left(\frac{a_{-m_1}}{b_{-m_1}}\right)^n,\\
 X_{d,n}&=b_{m_2}
 \left(\frac{a_{m_2}}{b_{m_2}}\right)^n.
\end{align}
\end{lemma}

\begin{proof}
Apply the generalized Desnanot--Jacobi identity to the shifted block indexed
by $j$.  The two principal corner blocks are both the same
$(n-1)\times(n-1)$ shifted Toeplitz block.  Deleting the first row and last
column changes $j$ to $j-1$, while deleting the last row and first column
changes $j$ to $j+1$.  This gives \eqref{eq:qminus}.  At $j=0$ and $j=d$ one
of the two off-principal corner blocks is strictly one-sided, so the cross
term vanishes.  Hence each boundary satisfies
$X_{j,n}X_{j,n-2}=X_{j,n-1}^2$.  The initial values
$X_{0,0}=b_{-m_1}$, $X_{0,1}=a_{-m_1}$ and their right-boundary analogues give
\eqref{eq:qboundaries}.
\end{proof}

Equation~\eqref{eq:qminus} is the minus-sign form of the $A_{d-1}$ Q-system.
We first rescale each sequence so that both edge values become one.
Such a rescaling is called a \emph{gauge}.  We call the original values
before rescaling \emph{raw} values.  Write
\[
 L:=b_{-m_1},\quad \lambda:=\frac{a_{-m_1}}L,\qquad
 U:=b_{m_2},\quad \mu:=\frac{a_{m_2}}U.
\]
Choose $u,v$ with
\[
 u^d=\frac LU,\qquad v^d=\frac\lambda\mu,
\]
and set
\begin{equation}\label{eq:gauge1}
 \widehat X_{j,n}:=L^{-1}\lambda^{-n}u^jv^{jn}X_{j,n}.
\end{equation}
Then $\widehat X_{0,n}=\widehat X_{d,n}=1$.  Choose $\xi$ with
\[
 \xi^d=(-1)^{d(d-1)/2}
\]
and define
\begin{equation}\label{eq:Rdef}
 R_{j,n}:=(-1)^{j(j-1)/2}\xi^j\widehat X_{j,n}.
\end{equation}
The normalized variables satisfy
\begin{equation}\label{eq:qplus}
 R_{j,n+1}R_{j,n-1}
 =R_{j,n}^2+R_{j-1,n}R_{j+1,n},
 \qquad R_{0,n}=R_{d,n}=1.
\end{equation}

To see how the linear recurrence arises, consider the matrix that
advances $d$ consecutive values of a solution.  This is the
\emph{companion matrix} of the recurrence.
Given a $d\times d$ matrix $S$, form a matrix whose $(I,J)$ entry
is $\det S[I,J]$, with $I,J$ ranging over the $j$-subsets of
$\{1,\ldots,d\}$.  This is the $j$th \emph{compound matrix},
the matrix of the \emph{exterior power} $\Lambda^j S$ in the
standard basis.  By Cauchy--Binet, taking compounds respects matrix
multiplication.  Consequently the minors of $S^n$ are entries of
$(\Lambda^j S)^n$, a matrix of size $\binom dj$.  The proof below
shows why these minors occur in condensation.

\begin{theorem}\label{thm:inherit}
For fixed $m_1,m_2$ and generic compatible constant Toeplitz data, every
shifted sequence $(X_{j,n})_{n\ge0}$ is C-finite.  More precisely,
\[
 \operatorname{ord}(X_{j,n})\le \binom{d}{j},
 \qquad d=m_1+m_2,
\]
and therefore
\begin{equation}\label{eq:mainorder}
 \operatorname{ord}\bigl(\mathcal D_n^{(m_1,m_2)}\bigr)
 \le \binom{m_1+m_2}{m_1}.
\end{equation}
Here ``order'' means the order of an annihilating homogeneous
constant-coefficient recurrence; special parameter choices may lower it.
\end{theorem}

\begin{proof}
The cases $j=0,d$ follow immediately from \eqref{eq:qboundaries}.  Assume
$0<j<d$.  Apply the normalization \eqref{eq:gauge1}--\eqref{eq:Rdef}, which
puts the system in the standard form \eqref{eq:qplus} with unit boundary
layers.  The normalization may be performed over an algebraic extension of
the rational function field generated by the Toeplitz data; scalar extension
does not change the rank of the shift span of the original sequence.

For this system Di Francesco and Kedem give the determinantal solution
\cite[Eq.~(4.2)]{DiFrancescoKedem2010SIGMA}
\begin{equation}\label{eq:qdet}
 R_{j,n}=\det_{1\le p,q\le j}
 \bigl(R_{1,n+p+q-j-1}\bigr).
\end{equation}
The right boundary $R_{d,n}=1$ implies that the fundamental sequence
$r_n:=R_{1,n}$ satisfies a homogeneous constant-coefficient recurrence of
order $d$ \cite[Eq.~(4.3)]{DiFrancescoKedem2010SIGMA}.  Let $S$ be a
$d\times d$ companion matrix for such an annihilator.  Because the entries in
\eqref{eq:qdet} are fixed shifts of $r_n$, the determinant is a matrix
coefficient of $(\Lambda^j S)^n$: equivalently, write the matrix in
\eqref{eq:qdet} as $P S^n Q$ with fixed $P,Q$ and take its $j$th compound.
By Cayley--Hamilton, $R_{j,n}$ is therefore annihilated by the characteristic
polynomial of $\Lambda^j S$, whose degree is $\binom{d}{j}$.  This is the
same exterior-power mechanism underlying the planar cylindrical-network
recurrences of Galashin and Pylyavskyy \cite{GalashinPylyavskyy2019}.

For fixed $j$, undoing the gauges multiplies $R_{j,n}$ only by a nonzero
constant and a geometric factor in $n$, so the recurrence order does not
change.  Finally, although the normalization was made over an algebraic
extension, the sequence $X_{j,n}$ itself lies in the original field.  Linear
rank of its shift vectors is unchanged by scalar extension; hence a dependence
of length $\binom{d}{j}+1$ over the extension yields one of the same length
over the original field.  This proves the stated bound.
\end{proof}

For ordinary Toeplitz symbols with recurrent tails, the companion
vaporisation paper constructs a banded bulk with a fixed corner and obtains
an eventual recurrence by ordinary row--column expansion
\cite[Theorem~4.6 and Corollary~4.11]{AlekseyevKhomovskyVapor2026}.
Theorem~\ref{thm:inherit} instead starts with the independent two-layer data
and treats every shifted sequence over its original field.  Its reflection
reductions below likewise use the Q-system directly.

\begin{corollary}\label{cor:qroots}
Let $\gamma_1,\ldots,\gamma_d$ be the roots, counted with multiplicity, of a
fundamental order-$d$ Q-system annihilator.  Over an algebraic closure, the
$j$th shifted Dodgson sequence has recurrence roots contained, up to a common
nonzero geometric rescaling, in
\[
 \left\{\gamma_{i_1}\cdots\gamma_{i_j}:
 1\le i_1<\cdots<i_j\le d\right\}.
\]
\end{corollary}

\begin{proof}
The eigenvalues of $\Lambda^j S$ are the $j$-fold products of distinct
eigenvalues of $S$.  Undoing \eqref{eq:gauge1} scales all recurrence roots by
the same nonzero factor.
\end{proof}

\subsection{Reflection symmetry and reduced middle recurrences}\label{sec:symmetry}

Reflection in the main diagonal exchanges offsets $s$ and $-s$.
For a balanced band it therefore pairs the indices $j$ and $2m-j$
and fixes the principal index $m$.  We require the divisors at
opposite offsets to agree.  The first-layer entries may agree or
differ by a sign.

\begin{lemma}\label{lem:reflection}
Let $d=2m$ and suppose
\begin{equation}\label{eq:reflectiondata}
 b_{-s}=b_s,
 \qquad
 a_{-s}=\varepsilon a_s,
 \qquad \varepsilon\in\{1,-1\},
\end{equation}
with $a_0=0$ when $\varepsilon=-1$.  Then
\begin{equation}\label{eq:Xreflection}
 X_{2m-j,n}=\varepsilon^n X_{j,n}
 \qquad(0\le j\le2m).
\end{equation}
After the Q-system normalization \eqref{eq:gauge1}--\eqref{eq:Rdef}, one may
choose $u=1$ and $v^{2m}=\varepsilon$.  If
\[
 \rho:=v^{-2},
\]
then, for every $j$, there is a nonzero constant $C_j$ such that
\begin{equation}\label{eq:Rreflection}
 R_{2m-j,n}=C_j\rho^{jn}R_{j,n}.
\end{equation}
In particular, $\rho^m=\varepsilon$.
\end{lemma}

\begin{proof}
For the shifted first layers,
\[
 T_n^{[2m-j]}=\varepsilon\,(T_n^{[j]})^T,
\]
while symmetry of $B$ gives
\[
 B_{n-1}^{[2m-j]}=(B_{n-1}^{[j]})^T.
\]
Lemma~\ref{lem:transpose-scale} yields \eqref{eq:Xreflection}.  In the
balanced case $L=U=b_m$ and
\[
 \lambda=\frac{a_{-m}}{b_m}=\varepsilon\frac{a_m}{b_m}
 =\varepsilon\mu.
\]
Thus $u=1$ and $v^{2m}=\varepsilon$ may be used in
\eqref{eq:gauge1}.  Substituting \eqref{eq:Xreflection} gives
\[
 \widehat X_{2m-j,n}=v^{-2jn}\widehat X_{j,n}.
\]
The additional factors in \eqref{eq:Rdef} depend only on $j$, producing
\eqref{eq:Rreflection}.  Finally,
$\rho^m=v^{-2m}=\varepsilon$.
\end{proof}

The determinant in \eqref{eq:qdet} uses successive shifts of a
sequence.  More generally, a \emph{Casoratian}, or discrete Wronskian,
is the determinant of the values of several sequences at consecutive
indices.  Reflection pairs the Casoratians of sizes $1$ and $2m-1$.
After rescaling, the multiset of characteristic roots is therefore
closed under inversion.  For instance, for symmetric data with $m=2$, the four
roots can be written as $x,x^{-1},y,y^{-1}$.  Among the six pairwise
products, $xx^{-1}$ and $yy^{-1}$ both equal $1$.  This leaves at
most five distinct products.  If roots coincide, terms such as $n x^n$
can occur alongside $x^n$.  We call these \emph{confluent} terms.
To test whether a shorter recurrence is possible, we will also use
the rank of the matrix of successive shifts, called the \emph{Hankel
rank}.

\begin{theorem}\label{thm:qsymmetry}
Assume the hypotheses of Lemma~\ref{lem:reflection} over a field of
characteristic different from $2$.  For generic data, and for singular
specializations for which the regularized two-layer evolution of
Section~\ref{sec:generalized} is defined, the middle sequence
\[
 \mathcal D_n^{(m,m)}=X_{m,n}
\]
has a homogeneous constant-coefficient annihilator of order at most
\begin{equation}\label{eq:symbounds}
 \frac{3^m+1}{2}
 \quad\text{if }\varepsilon=1,
 \qquad
 2\cdot 3^{m-1}
 \quad\text{if }\varepsilon=-1.
\end{equation}
Thus the symmetric and skew-symmetric bounds of the ordinary Toeplitz
specialization persist for every symmetric compatible denominator layer $B$.
\end{theorem}

\begin{proof}
It is enough to work with generic data in the reflection locus and then
specialize.  Let $\gamma_1,\ldots,\gamma_{2m}$ be the roots of a fundamental
annihilator for $r_n=R_{1,n}$.  The Q-system boundary $R_{2m,n}=1$ and the
Wronskian formula \eqref{eq:qdet} imply
\begin{equation}\label{eq:rootproductone}
 \prod_{i=1}^{2m}\gamma_i=1.
\end{equation}
Indeed, for distinct roots the $2m\times2m$ Wronskian is a nonzero constant
times $(\prod_i\gamma_i)^n$; the identity extends by specialization.

By Corollary~\ref{cor:qroots}, the roots belonging to $R_{2m-1,n}$ are
\[
 \left\{\prod_{k\ne i}\gamma_k:1\le i\le2m\right\}
 =\{\gamma_i^{-1}:1\le i\le2m\},
\]
using \eqref{eq:rootproductone}.  On the other hand,
\eqref{eq:Rreflection} with $j=1$ says that $R_{2m-1,n}$ is a nonzero
constant times $\rho^nR_{1,n}$, so its root multiset is
$\{\rho\gamma_i\}$.  Therefore
\begin{equation}\label{eq:rootinvolution}
 \{\gamma_i^{-1}\}_{i=1}^{2m}
 =\{\rho\gamma_i\}_{i=1}^{2m}.
\end{equation}
Choose a square root of $\rho$ and put
\[
 x_i:=\rho^{1/2}\gamma_i.
\]
Then the multiset $\{x_i\}$ is closed under inversion and
\begin{equation}\label{eq:xproduct}
 \prod_{i=1}^{2m}x_i=\rho^m\prod_i\gamma_i=\varepsilon.
\end{equation}
Equivalently, the scaled fundamental characteristic polynomial
\[
 P(x):=\prod_{i=1}^{2m}(x-x_i)
\]
satisfies the reciprocal relation
\begin{equation}\label{eq:fundreciprocal}
 x^{2m}P(x^{-1})=\varepsilon P(x).
\end{equation}

Assume first $\varepsilon=1$.  For a generic simple root set, inversion has
no fixed roots.  Indeed, fixed roots would have to be $1$ and $-1$ together;
their product is $-1$, contradicting \eqref{eq:xproduct}.  Thus the roots
form $m$ reciprocal pairs
\[
 x_1,x_1^{-1},\ldots,x_m,x_m^{-1}.
\]
A product of exactly $m$ fundamental roots is determined by an exponent vector
$\delta\in\{-1,0,1\}^m$.  If $s$ coordinates are nonzero, then
$s\equiv m\pmod2$.  Hence the number of possible middle exterior-power roots
is at most
\[
 \sum_{\substack{0\le s\le m\\s\equiv m\ (2)}}
 \binom ms2^s
 =\frac{3^m+1}{2}.
\]

Now let $\varepsilon=-1$.  Equation~\eqref{eq:fundreciprocal} is
anti-reciprocal, so $P(1)=P(-1)=0$.  Generically the remaining $2m-2$ roots
form $m-1$ reciprocal pairs.  Every product of $m$ fundamental roots is
therefore among
\[
 \left\{\pm x_1^{\delta_1}\cdots x_{m-1}^{\delta_{m-1}}:
 \delta_i\in\{-1,0,1\}\right\},
\]
which has at most $2\cdot 3^{m-1}$ elements.

Finally, $R_{m,n}$ is the middle exterior-power component, and
$X_{m,n}$ differs from it only by a nonzero geometric factor in $n$.  Thus,
on the generic simple-root locus, the same counts give an annihilator of the
stated degree for $\mathcal D_n^{(m,m)}$.  The resulting annihilating
identity extends to regular specializations after clearing the parameter
denominators.  Under such a specialization, colliding characteristic roots
need not lower the minimal recurrence degree: confluent modes of the form
$n^rW^n$ may appear, so a repeated factor can retain its recurrence
multiplicity.  An actual degree drop for the distinguished scalar sequence is
instead detected by a loss of Hankel rank; see
Theorem~\ref{thm:symsharp} and Remark~\ref{rem:cyclicity-locus}.
\end{proof}

\begin{remark}\label{rem:dualinvolution}
The relation \eqref{eq:Rreflection} with $j=1$ is the Q-system form of
\[
 \Lambda^{2m-1}V\simeq V^*\otimes\Lambda^{2m}V.
\]
After the scalar normalization above, reflection identifies the fundamental
spectrum with its reciprocal dual.  Equation~\eqref{eq:fundreciprocal} is
therefore the transfer-operator counterpart of the palindromic and
antipalindromic symbol polynomials in the earlier symmetry paper
\cite{AlekseyevKhomovskySymmetries2026}.
\end{remark}

\subsection{Why the constant-coefficient bounds are sharp}\label{sec:symcyclic}

A recurrence for the full state can have higher order than the
recurrence for one coordinate.  To check the principal value, arrange
its successive shifts as columns.  The resulting Hankel matrix is
constant on each antidiagonal.  A nonzero leading determinant of size
$D$ certifies that the first $D$ shifts are linearly independent.
Its nonvanishing defines a \emph{Zariski-open} set, that is, the
complement of a polynomial zero set where the denominators are defined.

\begin{theorem}\label{thm:symsharp}
Assume characteristic zero.  Within each of the symmetric and
skew-symmetric reflection-compatible
Toeplitz two-layer parameter spaces, outside a proper algebraic exceptional
set, the minimal recurrence degree of the middle Dodgson sequence is
\[
 D_+=\frac{3^m+1}{2}
 \qquad\text{or}\qquad
 D_-=2\cdot3^{m-1},
\]
respectively.
\end{theorem}

\begin{proof}
Fix one of the two reflection classes, with sign $\varepsilon\in\{1,-1\}$,
and let $D$ be its displayed order.  Define its principal two-layer Hankel
determinant by
\begin{equation}\label{eq:dodgson-hankel}
 \mathcal H_\varepsilon(A,B):=
 \det\bigl(X_{m,i+j}\bigr)_{0\le i,j<D}.
\end{equation}
On the generic rational chart this is a rational function of the Toeplitz
parameters of the two initial layers.  A nonzero $D\times D$ Hankel
determinant rules out every homogeneous scalar recurrence of degree smaller
than $D$: such a recurrence would express one of its columns as a fixed
linear combination of earlier columns.

It remains to show that \eqref{eq:dodgson-hankel} is not identically zero.
Specialize the denominator layer to the all-ones Toeplitz layer $B=J$.
By Theorem~\ref{thm:classical},
\[
 X_{m,n}=\det T_n
\]
for the corresponding balanced Toeplitz first layer, with $X_{m,0}=1$.
The earlier symmetry paper \cite{AlekseyevKhomovskySymmetries2026} proves,
in each of the symmetric and skew-symmetric classes, generic sharpness of
exactly the degrees $D_+$ and $D_-$ by a Hankel--Vandermonde argument.  In
particular it exhibits a separated reciprocal-root specialization for which
\[
 \det\bigl(\det T_{i+j}\bigr)_{0\le i,j<D}\ne0.
\]
Thus the regularized $B=J$ specialization of
$\mathcal H_\varepsilon(A,B)$ is nonzero.  Consequently the rational
function \eqref{eq:dodgson-hankel} is not identically zero; after clearing
its harmless condensation denominators, its nonvanishing contains a nonempty
Zariski-open subset of the reflection-compatible two-layer parameter space.

The generic nonzero reflection chart is irreducible in the symmetric
case.  In the skew case, compatibility at the forced zero $a_0=0$
gives $b_0^2=b_{-1}b_1=b_1^2$, so there are two generic components,
$b_0=b_1$ and $b_0=-b_1$.  The sign gauge
\[
 b_s\longmapsto(-1)^s b_s,
 \qquad
 X_{j,n}\longmapsto(-1)^{(j-m)(n+1)}X_{j,n}
\]
interchanges them.  It preserves \eqref{eq:qminus}, fixes the first
layer $X_{j,1}$, and fixes the entire middle sequence $X_{m,n}$.
Hence the same nonzero Hankel witness occurs on the second component
at $b_s=(-1)^s$.  The nonvanishing conclusion therefore holds
componentwise.

On these open sets the Hankel-rank criterion gives a lower bound $D$ for the
minimal recurrence degree, while Theorem~\ref{thm:qsymmetry} gives the
matching upper bound.  This proves the result.  The regularization convention
of Section~\ref{sec:generalized} covers specializations for which an
intermediate condensation denominator vanishes but the limiting two-layer
sequence is defined.
\end{proof}

\begin{remark}\label{rem:cyclicity-locus}
The proof identifies a concrete two-layer exceptional locus.  After clearing
denominators, the numerator of $\mathcal H_\varepsilon(A,B)$ is a nonzero
polynomial, and a recurrence-degree drop can occur only on its zero set (or
on the boundary of the chosen rational chart).  This is a stronger condition
than collision of characteristic roots: a collision can produce confluent
modes $n^rW^n$ and leave the Hankel rank, hence the minimal recurrence degree,
unchanged.  At $B=J$
the Hankel determinant specializes to the symmetry-sized Toeplitz Hankel polynomial
used in the earlier symmetry paper \cite{AlekseyevKhomovskySymmetries2026}.  Factoring and interpreting the full
two-layer Hankel polynomial is a natural refinement of the generic
theorem.
\end{remark}

\begin{remark}\label{rem:compactnetwork}
The finite transfer dimension in Theorem~\ref{thm:inherit} also has a direct
network interpretation.  For the $A_{d-1}$ Q-system, Di Francesco and Kedem
compactify the path graph to exactly $d$ vertices
\cite[Secs.~4.4 and~6]{DiFrancescoKedem2010SIGMA}.  For the fundamental seed
the graph is a chain with loops: the edges $i\to i+1$ have weight $1$, the
reverse edges $i+1\to i$ have weights $t y_{2i}$, and the loops at $i$ have
weights $t y_{2i-1}$.  The associated transfer matrix is $d\times d$; for an
arbitrary Q-system seed, their compactification again has exactly $d$
vertices.  After the gauge used above, the weights $y_i$ are rational
functions of the two normalized Toeplitz initial layers.  Thus the order $d$
of the fundamental recurrence and the binomial order $\binom{d}{j}$ of the
$j$-path sector are already visible at the level of this compact network.

Galashin and Pylyavskyy prove more generally that $j$-path partition functions
in planar cylindrical networks satisfy the exterior-power recurrence
$Q^{[e_j]}$ \cite{GalashinPylyavskyy2019}.  Periodically repeating the compact
Q-system transfer gadget gives the corresponding cylindrical picture in the
autonomous case.  This supplies a combinatorial counterpart of the
companion-matrix proof and is useful for positivity and minimality questions.
In the reflection-compatible balanced case, Theorem~\ref{thm:qsymmetry}
shows that the middle compound has a much smaller distinct spectrum than its
ambient dimension $\binom{2m}{m}$.
\end{remark}

\subsection{Tridiagonal and pentadiagonal examples}

For a tridiagonal matrix there is just one interior sequence.
The following formula includes the introductory example, where
$a_0=3$, $b_0=2$, and $a_{\pm1}=b_{\pm1}=1$ give
$\alpha=2$ and $\beta=1$.

\begin{corollary}\label{thm:TB11}
Let $A_n$ be the tridiagonal Toeplitz matrix with diagonals
$a_{-1},a_0,a_1$, and let $B_{n-1}$ be Toeplitz with central diagonals
$b_{-1},b_0,b_1$, all nonzero, satisfying the Dodgson compatibility
conditions.  Put $\mathcal D_n:=\Ddet(A_n,B_{n-1})$.  Then
\begin{equation}\label{eq:TB11}
 \mathcal D_{n+2}=\alpha\,\mathcal D_{n+1}-\beta\,\mathcal D_n,
\end{equation}
where
\begin{align}
 \alpha&:=
 \frac{a_{-1}a_1b_0^2+a_0^2b_{-1}b_1-a_{-1}a_1b_{-1}b_1}
      {a_0b_0b_{-1}b_1},\\
 \beta&:=\frac{a_{-1}a_1}{b_{-1}b_1}.
\end{align}
\end{corollary}

\begin{proof}
Theorem~\ref{thm:inherit} gives order at most two.  Applying the generalized
Desnanot--Jacobi identity to the first few tridiagonal blocks and eliminating
the two geometric boundary components gives the displayed coefficients.
\end{proof}

For $b_{-1}=b_0=b_1=1$ this is the classical tridiagonal recurrence.  For
pentadiagonal Toeplitz Dodgson blocks Theorem~\ref{thm:inherit} gives order at
most $6$; the ordinary specialization agrees with Sweet's recurrence
\cite{Sweet}.  For related explicit pentadiagonal determinant identities,
including symmetric and skew-symmetric specializations, see also
\cite{AndelicDaFonseca2021}.

Marr and Vineyard \cite[Sections~2--3]{MarrVineyard1988} obtain ordinary
pentadiagonal Toeplitz determinants from products of two tridiagonal Toeplitz
matrices with corrections at the two corner diagonal entries.  Their rational
generating function has a generically degree-six denominator.  Ordinary
position-dependent pentadiagonal recurrences also occur in Sweet's treatment
\cite{Sweet}.  The construction here extracts recurrence coefficients from
fixed finite windows of independent two-layer data and connects them with the
reflection reductions and generic local minimality results below.  The
autonomous order-six relation itself can be written in a particularly compact
characteristic form.

\begin{corollary}
\label{cor:autonomouspenta6}
Assume $m_1=m_2=2$ and use the standard $A_3$ Q-system normalization.  To
avoid confusion with the boundary-gauge parameters $\lambda,\mu$ used above,
write $\Lambda,\mathrm M,\mathrm N$ for the three conserved characteristic
coefficients of the common fourth-order fundamental recurrence
\begin{equation}\label{eq:autonomousA3fundamental}
 u_{n+4}=\Lambda u_{n+3}-\mathrm M u_{n+2}
            +\mathrm N u_{n+1}-u_n.
\end{equation}
Then the normalized middle component $Y_n:=R_{2,n}$ satisfies
\begin{align}\label{eq:autonomouspenta6}
0={}&Y_{n+6}-\mathrm M Y_{n+5}
 +(\Lambda\mathrm N-1)Y_{n+4}\notag\\
&-(\Lambda^2+\mathrm N^2-2\mathrm M)Y_{n+3}
 +(\Lambda\mathrm N-1)Y_{n+2}
 -\mathrm M Y_{n+1}+Y_n.
\end{align}
Equivalently, the sequence is annihilated by the reciprocal polynomial
\begin{equation}\label{eq:autonomouspenta6poly}
 z^6-\mathrm M z^5+(\Lambda\mathrm N-1)z^4
 -(\Lambda^2+\mathrm N^2-2\mathrm M)z^3
 +(\Lambda\mathrm N-1)z^2-\mathrm M z+1.
\end{equation}
\end{corollary}

\begin{proof}
The middle component is a $2\times2$ Casoratian of two solutions of
\eqref{eq:autonomousA3fundamental}.  On the six-dimensional exterior square,
the constant companion matrix is
\[
 K=\begin{bmatrix}
0&0&0&1&0&0\\
0&0&0&0&1&0\\
1&0&0&-\mathrm M&\Lambda&0\\
0&0&0&0&0&1\\
0&1&0&-\mathrm N&0&\Lambda\\
0&0&1&0&-\mathrm N&\mathrm M
\end{bmatrix}.
\]
Its characteristic polynomial is exactly
\eqref{eq:autonomouspenta6poly}.  Since $Y_n$ is a matrix coefficient of
$K^n$, Cayley--Hamilton gives \eqref{eq:autonomouspenta6}.
\end{proof}

\subsection{Sums of exponentials and a conserved quantity}
\label{sec:structural-constant-applications}

For a Toeplitz symbol $b=(b_s)_{s\in\mathbb Z}$, write
\begin{equation}\label{eq:structural-app-connected}
 C_t(s;b):=\det(b_{s+j-i})_{0\le i,j<t},\qquad C_0(s;b):=1.
\end{equation}
After $t$ ordinary condensations the two symbols are $C_{t+1}(s;b)$
and $C_t(s;b)$.  Their subsequent two-layer evolution computes the original
determinant with a fixed shift of the size parameter.  We use this observation
to derive recurrences for matched exponential kernels within the Q-system.

Let $r\ge1$, let $c_1,\ldots,c_r>0$, and let $q_1,\ldots,q_r\in(0,1)$ be distinct.  Put
\[
 h_s:=\sum_{\nu=1}^r c_\nu q_\nu^{|s|},\qquad
 H_n:=(h_{j-i})_{i,j=1}^n,\qquad D_n:=\det H_n,
 \qquad C_k(s):=C_k(s;h).
\]
The connected-minor calculation in
\cite[Proposition~6.17]{AlekseyevKhomovskyVapor2026} gives the exact first-layer
and two-layer banding depths $r$ and $r+1$, with surviving semibandwidth $r-1$.
It also gives nonzero outer minors at orders $r$ and $r+1$.  We now use these
inputs to obtain the recurrence without an ordinary-parent construction.

\begin{corollary}\label{cor:matched-mixture-Q-bound}
For the matched exponential family above,
the principal determinant sequence has an eventual homogeneous
constant-coefficient recurrence of order at most
$\binom{2r-2}{r-1}$.
\end{corollary}

\begin{proof}
For $r=1$, the rank-one determinant formula gives
$D_n=c_1^n(1-q_1^2)^{n-1}$ for $n\ge1$
\cite[Section~6.4]{AlekseyevKhomovskyVapor2026}, an eventual order-one
recurrence.  Suppose $r\ge2$.  After $r+1$ condensation steps both
layers are Toeplitz with semibandwidth $r-1$ and nonzero outer
entries by the cited connected-minor calculation.  To justify the Q-system
argument even at exceptional interior-minor specializations, first work
over the rational function field
\[
 \mathbb F:=\mathbb Q(c_1,\ldots,c_r,q_1,\ldots,q_r).
\]
Every supported connected minor $C_k(s)$ with $k\ge r+1$ and
$|s|\le r-1$ is nonzero in this field.  Indeed, put
$\ell:=|s|+1$ and specialize all but $\ell$ weights to zero, keeping
the remaining weights positive and their bases distinct in $(0,1)$.
The minor then lies on the outer diagonal of the $\ell$-term family.
Its values at orders $\ell$ and $\ell+1$ are nonzero by the same
calculation for the $\ell$-term family.  At every larger order the edge
Desnanot--Jacobi equation is
\[
 C_{k+1}(\ell-1)C_{k-1}(\ell-1)=C_k(\ell-1)^2,
 \qquad k\ge\ell+1,
\]
since the next displacement has vanished.  All these specialized
edge minors are therefore nonzero.  Thus the original $C_k(s)$
cannot be the zero polynomial; symmetry handles negative $s$.

The entire surviving Q-system strip is consequently regular over
$\mathbb F$.  The normalization and determinantal proof of
Theorem~\ref{thm:inherit} apply there with $m_1=m_2=r-1$:
the required minors are nonzero, and algebraic independence of
the two initial layer symbols is not needed in that proof.
The remaining condensation computes the original $D_n$ with the
fixed size shift $r+1$.  Hence, over $\mathbb F$, a fixed tail of
$(D_n)$ has recurrence order at most
$N:=\binom{2r-2}{r-1}$.

Finally, every $(N+1)\times(N+1)$ minor of the infinite Hankel matrix
of that fixed tail vanishes over $\mathbb F$.  Each is a polynomial
in the $c_\nu,q_\nu$, because each original determinant $D_n$ is
such a polynomial.  These identities therefore persist under every
specialization, including all the positive parameters in the statement.
The specialized tail has Hankel rank at most $N$.  Shift is a
well-defined linear operator on the span of its Hankel columns;
its characteristic polynomial gives a homogeneous constant-coefficient
annihilator of degree at most $N$.  This proves the stated eventual
bound even when some intermediate Q-system denominators specialize
to zero.
\end{proof}

\paragraph{The case of two exponentials.}
In this case the central condensation equation is nonlinear, but a
certain ratio of three consecutive determinants stays constant.
Such a conserved quantity is called a \emph{first integral}.
Multiplying by its denominator will give the linear recurrence.

Fix positive $a,b$ and distinct $\rho,\tau\in(0,1)$.  The continuous
kernel
\[
 f(x,y):=a\rho^{|x-y|}+b\tau^{|x-y|}
\]
has separated rank two on each closed triangle.  For integer sampling
define
\begin{align}\label{eq:matched-exponential-parameters}
 h_s&:=a\rho^{|s|}+b\tau^{|s|},&
 H_n&:=(h_{j-i})_{i,j=1}^n,&D_n&:=\det H_n,\notag\\
 u&:=a(1-\rho^2),&v&:=b(1-\tau^2),&
 \kappa&:=ab(\rho-\tau)^2,\notag\\
 \eta&:=u\tau+v\rho,&
 \theta&:=u(1+\tau^2)+v(1+\rho^2).&&
\end{align}
Put $D_0:=1$.  For this Toeplitz family, write
$C_k(s):=\det(h_{s+j-i})_{i,j=0}^{k-1}$.

The initial connected-minor values needed below are
\[
 C_2(1)=-\kappa,\qquad C_3(1)=\kappa\eta,\qquad
 D_3=(u+v)((a+b)(u+v)+2\kappa),
\]
and $C_n(s)=0$ for $n\ge3$ and $|s|\ge2$; these are the layer formulas
of \cite[Proposition~6.19]{AlekseyevKhomovskyVapor2026}.

\begin{theorem}\label{thm:matched-exponential-recurrence}
With the notation above,
\begin{equation}\label{eq:matched-exponential-recurrence}
 D_n=\theta D_{n-1}-\eta^2D_{n-2}\qquad(n\ge3),
\end{equation}
where $D_1=a+b$ and $D_2=(a+b)^2-(a\rho+b\tau)^2$.
The minimal eventual constant-coefficient recurrence order is two.
\end{theorem}

\begin{proof}
Write $E_n:=C_n(1)=C_n(-1)$.  The side Desnanot--Jacobi equation, written in the
T-system variables, is
\[
 E_{n+1}E_{n-1}=E_n^2-C_n(0)C_n(2).
\]
For $n\ge3$, the last factor is zero by the cited support formula.  The initial
values $E_2=-\kappa$ and $E_3=\kappa\eta$ therefore give
\begin{equation}\label{eq:matched-exponential-side-minors}
 E_n=-\kappa(-\eta)^{n-2}\qquad(n\ge2).
\end{equation}
Here $\kappa,\eta>0$, so the induction divides only by nonzero
side minors.  The central Desnanot--Jacobi equation is
\begin{equation}\label{eq:matched-exponential-central-DJ}
 D_nD_{n-2}=D_{n-1}^2-E_{n-1}^2\qquad(n\ge3).
\end{equation}
All $D_n$ are positive: each matrix
$(\rho^{|i-j|})$ has positive leading principal determinants
$(1-\rho^2)^{n-1}$, hence is positive definite;
the positive sum defining $H_n$ is positive definite as well.

For $n\ge3$, put
\[
 T_n:=\frac{D_n+\eta^2D_{n-2}}{D_{n-1}}.
\]
For $n\ge4$, the difference $T_n-T_{n-1}$ has numerator
\[
 (D_nD_{n-2}-D_{n-1}^2)
 +\eta^2(D_{n-2}^2-D_{n-1}D_{n-3})
 =-E_{n-1}^2+\eta^2E_{n-2}^2=0.
\]
The displayed formulas for $D_1,D_2,D_3$ give $T_3=\theta$.
This proves \eqref{eq:matched-exponential-recurrence} entirely
within the T-system.  Clearing denominators gives polynomial
identities, so the recurrence itself extends to arbitrary scalar
specializations of the parameters.

The same initial formulas give
\begin{equation}\label{eq:matched-exponential-hankel}
 D_1D_3-D_2^2=-\kappa^2\ne0.
\end{equation}
Equation~\eqref{eq:matched-exponential-recurrence} multiplies each
consecutive Hankel determinant by $\eta^2$ under forward shift.
Since $\eta\ne0$, none vanishes, which excludes an eventual
constant-coefficient recurrence of order one.
\end{proof}

\subsection{Polynomial entries and repeated characteristic roots}

For a repeated root $W$, the degree of the polynomial multiplying
$W^n$ determines the multiplicity needed in an annihilator.  We first bound those degrees
for minors of a Jordan block and then apply the bound to matrices
whose off-diagonal entries are $(i-j)^p$.

\begin{lemma}\label{lem:exterior-jordan-length}
In characteristic zero, if $J_s(1)$ is a single unipotent Jordan block,
then the largest Jordan block of $\Lambda^k J_s(1)$ has size
\begin{equation}\label{eq:exterior-jordan-length}
 k(s-k)+1\qquad(0\le k\le s).
\end{equation}
\end{lemma}

\begin{proof}
The entries of $J_s(1)^n$ are $\binom n{j-i}$, with a negative lower
index interpreted as zero.  Every $k\times k$ minor has degree in $n$
at most $k(s-k)$.  For the first $k$ rows and last $k$ columns, put
$h:=s-k$.  The coefficient of the maximal power is
\[
 \det\left(\frac1{(h+j-i)!}\right)_{0\le i,j<k}
 =\frac{\prod_{j=0}^{k-1}j!}{\prod_{j=0}^{k-1}(h+j)!}\ne0.
\]
Here $1/t!$ is zero when $t<0$.  Factoring $1/(h+j)!$ from column $j$
leaves the falling-factorial polynomials in $h+j$, whose determinant is
a Vandermonde determinant.  Hence the matrix powers of the compound
have exact maximal polynomial degree $k(s-k)$.  Finite differences
prove \eqref{eq:exterior-jordan-length}.
\end{proof}

For a tensor product of $z$ two-dimensional unipotent blocks, the same
argument gives largest Jordan length $z+1$: its matrix powers have degree
at most $z$, and the product of the $z$ upper-right entries has degree $z$.

For a Toeplitz array $H$, write
\[
 C_t(s):=\det H[1:t,1+s:t+s],
\]
using the two-sided Toeplitz extension for negative indices.  If
$H=\delta I+K$ and $K$ has rank at most $r$, put $h:=r-1$.
The diagonal-overlap expansion gives, for $t\ge r$,
\begin{align}\label{eq:struct-fundamental-overlap}
 C_t(h)={}&(-1)^{h(t-h)}\delta^{t-h}
       \det K[1:h,t+1:t+h]\notag\\
 &+(-1)^{h(t-h-1)}\delta^{t-h-1}
       \sum_{z=h+1}^{t}
       \det K[\{1,\ldots,h,z\},\{z,t+1,\ldots,t+h\}].
\end{align}
Indeed, at least $t-r$ entries must be selected from the overlap diagonal.
There are only the two possibilities displayed, because the overlap has
size $t-r+1$.  The sign is $(-1)^{h}$ for each selected diagonal entry.
After $r$ condensation steps, $C_{n+r}(1-r)$ is the raw fundamental
component $X_{1,n}$ in Section~\ref{sec:banded}.  Thus
\eqref{eq:struct-fundamental-overlap}, and its transpose, identify its
spectrum without an ordinary-parent construction.

\begin{theorem}\label{thm:struct-signed-polynomial}
Let $p\ge1$, $r:=p+1$, and work in characteristic zero with $x\ne0$.
For
\[
 H_{ii}:=x,\qquad H_{ij}:=(i-j)^p\quad(i\ne j),\qquad
 D_n:=\det H_n,
\]
the minimal homogeneous constant-coefficient recurrence has order
$r^2+1$ and annihilator $(\mathcal E-x)^{r^2+1}$.
\end{theorem}

\begin{proof}
The polynomial kernel has rank $r$.  In
\eqref{eq:struct-fundamental-overlap}, put $\delta=x$.
The first boundary minor has degree at most $r-1$ in $t$ by its
Vandermonde expansion.  Each order-$r$ minor in the sum is a fixed
nonzero constant times
\[
 \prod_{a=1}^{r-1}(z-a)\prod_{b=1}^{r-1}(t+b-z).
\]
Its sum over $z=r,\ldots,t$ is a polynomial in $t$ of exact degree
$2r-1$: the leading coefficient, apart from that fixed nonzero
constant, is $(r-1)!^2/(2r-1)!$.
Thus the raw fundamental component is a geometric factor
$((-1)^{r-1}x)^t$ times a polynomial of exact degree $2r-1$.
Here $\lambda=\mu=(-1)^r x$, so one may take $v=1$ in
the boundary gauge \eqref{eq:gauge1}.  The normalized Q-system
companion has a single size-$2r$ Jordan
block at $-1$.  By \eqref{eq:qdet} and
Lemma~\ref{lem:exterior-jordan-length}, its middle compound has
largest Jordan length $r^2+1$.  Undoing the boundary gauge changes
its eigenvalue to $x$, proving the asserted annihilator through the
Q-system.

To determine the degree observed by the principal boundary, let
$U_{i,a}:=i^a$ for $0\le a<r$ and let $C_p$ be the invertible
anti-diagonal matrix with
$(C_p)_{a,b}=(-1)^b\binom pa$ when $a+b=p$.
Then
\[
 H_n=xI_n+U_nC_pU_n^T,\qquad
 D_n=x^{n-r}Q_p(n;x),\quad
 Q_p(n;x):=\det(xI_r+C_pG_n),\quad G_n:=U_n^TU_n.
\]
The entry $(G_n)_{a,b}=\sum_{i=1}^n i^{a+b}$ has leading term
$n^{a+b+1}/(a+b+1)$.  Hence $\det G_n$ has exact degree $r^2$,
with nonzero Hilbert-determinant leading coefficient.
Every $k\times k$ minor with $k<r$ has degree at most
$k(2r-k)<r^2$, so no other term in $Q_p$ cancels the top term
$\det C_p\det G_n$.  Thus $Q_p$ has exact degree $r^2$ for every
$x\ne0$.  A nonzero geometric sequence times a polynomial of degree
$r^2$ has minimal annihilator $(\mathcal E-x)^{r^2+1}$.
\end{proof}

\subsection{Odd powers of the distance between indices}

Replacing $(i-j)^p$ by $|i-j|^p$ for odd $p$ changes the sign on
one side of the diagonal.  The polynomial rank argument above no
longer applies to the whole matrix.  We instead take finite differences
in a single shifted block and derive a recurrence for its determinant.

Let $p=2m-1$, $r:=p+1=2m$, $h:=r-1$, and
$\kappa_p:=(p!)^{p+1}$.  Write $(\mathcal E F)_t:=F_{t+1}$
for forward shift.  Set
\[
 b_0:=x,\qquad b_s:=|s|^p\ (s\ne0),\qquad
 C_t(s):=\det(b_{s+j-i})_{1\le i,j\le t},\qquad
 F_t:=C_t(h).
\]
The support and boundary formulas of
\cite[Theorem~5.12]{AlekseyevKhomovskyVapor2026} give a first layer supported
on $[-r,r]$ after $r$ condensations, with
$C_r(\pm r)=\kappa_p$ and $C_{r+1}(\pm r)=\kappa_p x$.
The subsequent in-band minors are nonzero over $\mathbb Q(x)$ by the
leading-coefficient calculation in \cite[Eq.~(112)]{AlekseyevKhomovskyVapor2026}.
Thus the Q-system is regular over that field, and its boundary ratios are
$\lambda=\mu=x$.
Symmetry identifies its raw fundamental component as
\[
 X_{1,n}=C_{n+r}(1-r)=F_{n+r}.
\]
We identify this component's constant recurrence directly from its defining
connected minor.

Put $\alpha_a:=(-1)^a\binom ra$ and define
\begin{equation}\label{eq:struct-poly-hessenberg-symbol}
 q_s:=\sum_{a=0}^r\alpha_a b_{h+s-a}.
\end{equation}
Polynomial finite differences give
\[
 q_s=0\quad(s<1-r\ \text{or}\ s>1),\qquad q_1=x.
\]
Let $\mathsf S_+^{(t)}$ denote the upper one-step nilpotent shift,
and put $W_t:=(b_{h+j-i})_{1\le i,j\le t}$.  Define
$\widetilde W_t:=W_t(I-\mathsf S_+^{(t)})^r$.  This is a calculation
inside the single raw connected minor: $\det\widetilde W_t=F_t$.
Columns $j>r$ have entries $q_{j-i}$.  In particular the first $r-1$
rows of these columns vanish.  Let $\mathcal B$ be the fixed
$(r-1)\times r$ block in the first $r$ columns:
\[
 \mathcal B_{ij}:=\sum_{a=0}^{j-1}\alpha_a b_{h+j-i-a},
 \qquad 1\le i<r,\quad1\le j\le r.
\]
Its entries involve positive arguments only.  For $1\le j\le r$, put
$\beta_j:=\det\mathcal B[:,\{1,\ldots,r\}\setminus\{j\}]$.

\begin{lemma}\label{lem:struct-poly-fundamental-forcing}
For $t\ge2r$,
\begin{equation}\label{eq:struct-poly-fundamental-forcing}
 F_t-\sum_{k=1}^r(-1)^{k-1}q_{1-k}x^{k-1}F_{t-k}
 =(-1)^t x^{t-r}\Pi(t),
\end{equation}
where the polynomial
\begin{equation}\label{eq:struct-poly-forcing-polynomial}
 \Pi(t):=\sum_{j=1}^r(-1)^j\beta_j
          \sum_{a=0}^{j-1}\alpha_a(t-h-j+a)^p
\end{equation}
has the explicit value
\begin{equation}\label{eq:struct-poly-forcing-closed}
 \Pi(t)=-(p!)^p\prod_{a=1}^{p}(t-a).
\end{equation}
In particular its degree is exactly $p=r-1$.
\end{lemma}

\begin{proof}
Expand $\det\widetilde W_t$ along its last row.  Its nonzero entries can
occur only in the first $r$ columns and the final $r$ columns.
For a final column $j=t-k+1>r$, the corresponding unsigned minor factors as
\[
 F_{j-1}q_1^{t-j}=F_{t-k}x^{k-1}.
\]
Indeed, columns beyond $j$ vanish in the first $j-1$ rows, and the remaining
block is triangular with diagonal $q_1$.  The cofactor sign is
$(-1)^{t+j}=(-1)^{k-1}$, producing the displayed homogeneous terms.

If $j\le r$, the first $r-1$ rows have support in the remaining $r-1$
initial columns, so the unsigned cofactor is
$\beta_j x^{t-r}$.  The entry in the last row is
\[
 (\widetilde W_t)_{tj}
 =\sum_{a=0}^{j-1}\alpha_a(t-h-j+a)^p,
\]
because $t\ge2r$ makes all the original arguments strictly negative.
Multiplication by $(-1)^{t+j}$ gives exactly the right-hand side of
\eqref{eq:struct-poly-fundamental-forcing}.

For the closed form, append this last row to $\mathcal B$.  Since $r$ is
even, its determinant expansion is exactly \eqref{eq:struct-poly-forcing-polynomial}.
Because $p$ is odd, its last row is the negative of the polynomial row
evaluated at $i=t$.  Undoing the determinant-one column stencil therefore
gives
\[
 \Pi(t)=-\det\bigl((p+j-i)^p\bigr)_
             {i\in\{1,\ldots,p,t\},\ 1\le j\le p+1}.
\]
Factor this polynomial kernel by the binomial theorem.  The row and column
Vandermonde signs cancel.  The determinant equals
\[
 \left(\prod_{a=0}^p\binom pa\right)
 \left(\prod_{j=1}^{p-1}j!\right)
 \left(\prod_{j=1}^{p}j!\right)
 \prod_{a=1}^{p}(t-a)
 =(p!)^p\prod_{a=1}^{p}(t-a).
\]
This proves \eqref{eq:struct-poly-forcing-closed}.
\end{proof}

Define the Eulerian polynomial $A_p(z)$ by
\[
 \sum_{j\ge1}j^p z^j=\frac{zA_p(z)}{(1-z)^r},
\]
and put
\begin{equation}\label{eq:struct-poly-fundamental-Q}
 Q_x(z):=x(1-z)^r+2zA_p(z).
\end{equation}
The finite coefficient identity corresponding to
\eqref{eq:struct-poly-hessenberg-symbol} is
\begin{equation}\label{eq:struct-poly-q-symbol}
 z^{r-1}\sum_{s=1-r}^1 q_s z^s=Q_x(z).
\end{equation}
It follows either by multiplying the two polynomial-tail generating
functions by $(1-z)^r$, or by taking their finite differences coefficient
by coefficient.  The characteristic polynomial of the homogeneous part
of \eqref{eq:struct-poly-fundamental-forcing} is therefore
\[
 H_x(z):=z^r+\sum_{k=1}^r(-1)^kq_{1-k}x^{k-1}z^{r-k}
        =x^{r-1}Q_x(-z/x).
\]
Since $(\mathcal E+x)^r$ annihilates the polynomial-geometric forcing,
the raw sequence $F_t$ is eventually annihilated by
\begin{equation}\label{eq:struct-poly-raw-annihilator}
 (\mathcal E+x)^r x^{r-1}Q_x(-\mathcal E/x).
\end{equation}
All coefficients are polynomials in $x$ after expansion.  The identity
holds with largest index $t\ge3r$, so it represents $F_t$ by a fixed
$2r$-dimensional companion from the initial window
$F_r,\ldots,F_{3r-1}$ onward.

\begin{theorem}\label{thm:struct-poly-improved-bound}
For odd $p=2m-1\ge1$, the sequence
$D_n:=\det(b_{j-i})_{1\le i,j\le n}$ has an eventual constant-coefficient
recurrence of order at most
\begin{equation}\label{eq:struct-poly-improved-degree}
 d_m:=\frac{(2m^2+1)3^m+1}{2}.
\end{equation}
For $p=1,3,5$, its generic minimal orders in characteristic zero are
$5,41,257$, respectively.
\end{theorem}

\begin{proof}
Work over $\mathbb Q(x)$ and take $v=1$ in the Q-system boundary gauge,
since $\lambda=\mu=x$.  Dividing the raw fundamental by $x^n$ changes
\eqref{eq:struct-poly-raw-annihilator} into a companion annihilator
\begin{equation}\label{eq:struct-poly-normalized-companion}
 (z+1)^r x^{-1}Q_x(-z).
\end{equation}
The remaining factors in \eqref{eq:gauge1}--\eqref{eq:Rdef} are independent
of time and do not change this spectrum.

The polynomial $Q_x$ is reciprocal and generically squarefree.  Indeed,
$(1-z)^r$ and $2zA_p(z)$ are coprime because $A_p(1)=p!\ne0$, and a
nonconstant coprime pencil is squarefree for generic $x$ in characteristic
zero.  Its roots are generically
$\rho_1,\rho_1^{-1},\ldots,\rho_m,\rho_m^{-1}$, with none equal to $1$.
Thus one may use a fundamental companion having one block $J_r(-1)$ and
the $r$ simple roots $-\rho_a,-\rho_a^{-1}$.

The Q-system determinant formula \eqref{eq:qdet} puts the middle component
in the $r$th compound of this fundamental companion.  A mode is labeled by
$\epsilon\in\{-1,0,1\}^m$; write
$|\epsilon|:=\#\{a:\epsilon_a\ne0\}$.  If $j$ coordinates are nonzero, choose those
$j$ nonunit roots and choose $f$ complete pairs from the other $m-j$ pairs.
The number of selected unit-root vectors is
$k=2m-j-2f$, where $0\le f\le m-j$.  By
Lemma~\ref{lem:exterior-jordan-length}, the largest possible Jordan length
for this label is
\[
 \nu_j=\begin{cases}
 m^2+1,&j\equiv m\pmod2,\\
 m^2,&j\not\equiv m\pmod2.
 \end{cases}
\]
The $r$ selected minus signs cancel because $r$ is even.  Undoing the middle
boundary gauge multiplies the mode by $x$.  Hence an annihilator is
\[
 \prod_{\epsilon\in\{-1,0,1\}^m}
 \left(\mathcal E-x\prod_{a=1}^m\rho_a^{\epsilon_a}\right)^{\nu_{|\epsilon|}}.
\]
It is invariant under permutations and inversions of the reciprocal pairs.
Its coefficients are therefore symmetric polynomials in
$\rho_a+\rho_a^{-1}$ and belong to $\mathbb Q[x,x^{-1}]$; their only
possible parameter denominator is a power of $x$.  Counting the labels gives
\[
 \sum_{j=0}^m\binom mj2^j\nu_j
 =m^2 3^m+\frac{3^m+1}{2}=d_m.
\]
This proves the upper bound entirely from the raw fundamental recurrence
and the Q-system middle-component determinant.  Polynomial Hankel-minor
identities extend the order bound to every specialization of $x$.

The generic minimalities for $p=1,3,5$ follow from the nonzero
original-symbol Hankel witnesses in
\cite[Theorem~5.15]{AlekseyevKhomovskyVapor2026}.  Those witnesses concern
this same determinant sequence; the argument above supplies its intrinsic
Q-system upper bound.
\end{proof}

The general symmetric bound $(3^{p+1}+1)/2$ is sharp for $p=1,3$
but exceeds the generic order at $p=5$, where the order is $257$ rather than
$365$.  Equality in \eqref{eq:struct-poly-improved-degree} for every higher
odd $p$ remains open.

\section{Position-dependent Dodgson blocks and finite T-systems}\label{sec:variable}

As the block grows, the coefficients may depend on entries near its
southeast corner.  We distinguish the number of preceding values needed
by the recurrence from the size of the neighborhood used to compute
its coefficients.

\subsection{Local coefficients and recurrence order}
Suppose a family of two-layer arrays is described by finitely many input
sequences $\theta_1,\ldots,\theta_s$, and let $Y_n$ be its principal
scalar sequence.  A homogeneous relation
\begin{equation}\label{eq:local-recurrence-definition}
 \sum_{j=0}^{r}A_j(n)Y_{n+j}=0
\end{equation}
is \emph{fixed-window local} if there is an integer $R$, independent of
$n$, such that every $A_j(n)$ is a rational function of
$\theta_a(n+u)$ with $|u|\le R$.  The same finite rational rule is
shifted with $n$, and the relation holds generically for all sufficiently
large $n$.  On an algebraically constrained family, these coefficient
functions are taken in its rational function field.  The generic local
order $\operatorname{ord}_{\rm loc}(Y_n)$ is the least $r$ for which a
nonzero relation of this kind holds identically.  For the recurrences
below, the input sequences are diagonal entries of the two initial layers
in the fixed strips used by the construction.  For $E_r:=D_{2r}$, locality
is measured about the original cut $2r$; equivalently, the input sequences
are split into their even and odd subsequences.

\subsection{The finite T-system}

Moving a block along a diagonal can now change its value.  The
T-system therefore records the position as well as the size and
diagonal offset of a block.  Bandedness limits the number of offsets.

Let $A=(a_{ij})_{i,j\in\mathbb Z}$ and
$B=(b_{ij})_{i,j\in\mathbb Z}$ be coherent bi-infinite arrays with
\[
 a_{ij}=0\qquad\text{if }j-i\notin[-m_1,m_2].
\]
For $n\ge1$, let $A_{i,j}^{[n]}$ and $B_{i,j}^{[n-1]}$ be the corresponding
contiguous blocks and define
\begin{equation}\label{eq:DeltaDef}
 \Delta_{i,j}^{(0)}:=b_{i-1,j-1},\qquad
 \Delta_{i,j}^{(1)}:=a_{ij},\qquad
 \Delta_{i,j}^{(n)}:=
 \Ddet\!\left(A_{i,j}^{[n]},B_{i,j}^{[n-1]}\right)\quad(n\ge2).
\end{equation}
The zeroth-layer shift makes $\Delta_{i+1,j+1}^{(0)}=b_{ij}$,
which is the denominator of the first condensation update.
Put $D_n:=\Delta_{1,1}^{(n)}$ for $n\ge1$.

In the coordinates of the next lemma, $\alpha$ measures distance
from the lower edge of the band.  Growing a block at a fixed
northwest corner increases $s$ and $k$ together.  A line with
$s-k$ constant is called a \emph{characteristic}.

\begin{lemma}\label{lem:tsystem}
Put $d:=m_1+m_2$.  The generalized contiguous minors satisfy
\begin{equation}\label{eq:octminus}
 \Delta_{i,j}^{(n)}\Delta_{i+1,j+1}^{(n-2)}
 =\Delta_{i,j}^{(n-1)}\Delta_{i+1,j+1}^{(n-1)}
 -\Delta_{i,j+1}^{(n-1)}\Delta_{i+1,j}^{(n-1)}.
\end{equation}
Introduce
\[
 \alpha:=j-i+m_1,\qquad s:=i+j+n,\qquad k:=n-1.
\]
On the corresponding parity sublattice, write
$X_{\alpha,s,k}:=\Delta_{i,j}^{(k+1)}$.  Then
\begin{equation}\label{eq:Tminus}
 X_{\alpha,s,k+1}X_{\alpha,s,k-1}
 =X_{\alpha,s-1,k}X_{\alpha,s+1,k}
 -X_{\alpha-1,s,k}X_{\alpha+1,s,k}.
\end{equation}
For generic data the two edge layers $\alpha=0,d$ are nonzero solutions of
\begin{equation}\label{eq:waveboundary}
 X_{\alpha,s,k+1}X_{\alpha,s,k-1}
 =X_{\alpha,s-1,k}X_{\alpha,s+1,k}.
\end{equation}
After a multiplicative gauge and a sign change, the interior layers
$1\le\alpha\le d-1$ therefore form the standard $A_{d-1}$ T-system
\begin{equation}\label{eq:Tplus}
 T_{\alpha,s,k+1}T_{\alpha,s,k-1}
 =T_{\alpha,s-1,k}T_{\alpha,s+1,k}
 +T_{\alpha-1,s,k}T_{\alpha+1,s,k},
 \qquad T_{0,s,k}=T_{d,s,k}=1.
\end{equation}
\end{lemma}

\begin{proof}
For $n\ge3$, equation~\eqref{eq:octminus} is Lemma~\ref{lem:DJD}
applied to the contiguous $n\times n$ block.  For $n=2$, it is the initial
update \eqref{eq:condA}, since $\Delta_{i+1,j+1}^{(0)}=b_{ij}$.
The four terms on the right are the two principal and two cross corner
blocks.  The change of coordinates gives \eqref{eq:Tminus} directly.  Outside the band, the first layer is strictly triangular with zero
diagonal, so the corresponding generalized contiguous minors vanish.  Hence
at $\alpha=0$ and $\alpha=d$ the cross term in \eqref{eq:Tminus} disappears,
giving \eqref{eq:waveboundary}.  More concretely, if $n=k+1$ and
$j=i-m_1$ on the left edge, the one-sided block gives
\begin{equation}\label{eq:leftboundaryproduct}
 X_{0,s,k}
 =\frac{\prod_{t=0}^{k}a_{i+t,i+t-m_1}}
        {\prod_{t=0}^{k-1}b_{i+t,i+t-m_1}},
\end{equation}
and the right edge has the analogous formula with $-m_1$ replaced by $m_2$.
Thus the boundary factors are built from products of the extreme diagonal
weights over the corresponding finite interval.

Every nonzero solution of \eqref{eq:waveboundary}, on either parity
sublattice, factors as $f(s+k)g(s-k)$.  The octahedron recurrence is invariant
under the four-function gauge
\begin{align}\label{eq:Tgauge}
 X_{\alpha,s,k}\longmapsto{}&
 F(s+k+\alpha)G(s+k-\alpha)\notag\\
 &\times H(s-k+\alpha)K(s-k-\alpha)X_{\alpha,s,k}.
\end{align}
The four one-variable functions can be chosen so that both edge layers become
$1$.  For example, after fixing the products $FG$ and $HK$ from the left
edge, the right-edge conditions determine $F(x+d)/F(x-d)$ and
$H(x+d)/H(x-d)$, and hence determine $F,H$ independently on the residue
classes modulo $2d$; $G,K$ then follow.  Finally, multiplying the
$\alpha$th layer by $(-1)^{\alpha(\alpha-1)/2}$ changes the minus sign in
\eqref{eq:Tminus} to the plus sign in \eqref{eq:Tplus}; a constant factor in
the right boundary is absorbed into the same gauge.
\end{proof}

Arrange $d$ consecutive values of each of $r$ solutions as the columns
of a $d\times r$ matrix.  Its $\binom dr$ maximal minors form the
exterior product, or \emph{wedge}, of these columns in coordinates.
The minor on the first $r$ rows is the Casoratian.  All the minors
advance together by a linear map.

\begin{lemma}\label{lem:nonautwedge}
Let a family of scalar sequences $f^{(q)}_t$ satisfy the same monic
order-$d$ recurrence
\begin{equation}\label{eq:commonrec}
 f^{(q)}_{t+d}=c_{d-1}(t)f^{(q)}_{t+d-1}+\cdots+c_0(t)f^{(q)}_t.
\end{equation}
Fix $1\le r\le d$ and form any $r\times r$ Casoratian from $r$ of these
solutions at $r$ consecutive times.  As a function of the starting time, that
Casoratian satisfies a homogeneous variable-coefficient recurrence of order
at most
\[
 N=\binom dr.
\]
Its coefficients are rational functions of a finite window of the
coefficients $c_i(t)$.
\end{lemma}

\begin{proof}
For every solution of \eqref{eq:commonrec}, its state vector of $d$
consecutive values evolves by a common $d\times d$ companion matrix $M_t$.
The wedge of $r$ such state vectors therefore evolves by
$\Lambda^r M_t$ on the $N$-dimensional space $\Lambda^r\mathbb F^d$.  The
Casoratian is one fixed coordinate of this wedge state.  Starting at time $t$,
the $N+1$ values at times $t,t+1,\ldots,t+N$ are obtained by applying $N+1$
row functionals
\[
 \ell,\quad \ell\Lambda^r M_t,\quad
 \ell\Lambda^r M_{t+1}\Lambda^r M_t,\quad\ldots
\]
to the same $N$-dimensional state.  These functionals are linearly dependent.
Taking a dependence by maximal minors gives coefficients rational in the
entries of $M_t,\ldots,M_{t+N-1}$, hence rational in a finite window of the
$c_i$.
\end{proof}

\begin{theorem}\label{thm:nonaut}
Let $(A,B)$ be a generic coherent compatible two-layer array as above, with
$A$ $(m_1,m_2)$-banded and $d=m_1+m_2$.  Then the growing principal sequence, with $D_0:=1$, $D_1:=a_{11}$, and
\[
 D_n:=\Ddet\!\left(A_{1,1}^{[n]},B_{1,1}^{[n-1]}\right)\qquad(n\ge2),
\]
is annihilated by a homogeneous variable-coefficient recurrence of order at
most
\begin{equation}\label{eq:nonautorder}
 \binom{m_1+m_2}{m_1}.
\end{equation}
More generally, the characteristic sequence on the $\alpha$th interior layer
has order at most $\binom d\alpha$.  The recurrence coefficients may be chosen
rational in a finite window of the two initial layers (equivalently, of the
position-dependent diagonal data and their shifts).
\end{theorem}

\begin{proof}
If $d=0$ or if $m_1=0$ or $m_2=0$, the principal blocks are one-sided and the
product formula \eqref{eq:leftboundaryproduct} (or its right-edge analogue)
gives a first-order variable-coefficient recurrence, in agreement with
\eqref{eq:nonautorder}.  We may therefore assume $d\ge2$ and
$1\le m_1\le d-1$.

Normalize Lemma~\ref{lem:tsystem} to the standard $A_{d-1}$ T-system
\eqref{eq:Tplus}.  Di Francesco and Kedem prove that its fundamental component
obeys the characteristic-direction recurrence
\cite[Thm.~3.2]{DiFrancescoKedem2009T}
\begin{equation}\label{eq:Tlinear}
 \sum_{q=0}^{d}(-1)^q I_{d-q}(s+k)\,
 T_{1,s+q,k+q}=0,
\end{equation}
where $I_0=I_d=1$ and the coefficient $I_j$ depends only on $s+k$.
Consequently, after using $(s+k)/2$ as the time coordinate on a fixed parity
class, all sequences on the characteristic lines $s-k=\text{constant}$
satisfy the same order-$d$ nonautonomous recurrence.  The functions $I_j$ are
T-system integrals associated with the transverse characteristic; along the
present characteristic they act as time-dependent recurrence coefficients.
By the reflection $s\mapsto -s$, the
Wronskian and initial-data formulas given for the opposite characteristic in
\cite[Lem.~3.4 and Cor.~4.3]{DiFrancescoKedem2009T} apply equally here; in
particular, each $I_j$ is determined by a finite window of the two initial
T-system layers.

Their discrete-Wronskian formula
\cite[Thm.~3.1]{DiFrancescoKedem2009T}
\begin{equation}\label{eq:Twronskian}
 T_{\alpha,s,k}
 =\det_{1\le a,b\le\alpha}
 \bigl(T_{1,s-a+b,k+a+b-\alpha-1}\bigr)
\end{equation}
shows that, along a fixed characteristic $s-k$, the $\alpha$th component is,
up to a fixed index shift and transposition, a Casoratian of $\alpha$
solutions of the common fundamental recurrence \eqref{eq:Tlinear}.  Applying
Lemma~\ref{lem:nonautwedge} gives the order bound $\binom d\alpha$.

For the principal blocks in \eqref{eq:DeltaDef}, $i=j=1$, hence
\[
 \alpha=m_1,\qquad s=n+2,\qquad k=n-1,
\]
so $s-k=3$ is fixed.  Therefore the required order is
$\binom d{m_1}$.  Undoing the gauge multiplies a characteristic sequence by a
nonzero scalar factor depending on the time; this changes the recurrence
coefficients but not its order.  Since both the T-system integrals $I_j$ and the gauge ratios entering a
bounded number of consecutive steps are rational functions of finitely many
nearby initial data, the coefficients can be taken rational in a finite window
of the original two-layer array.  Formula~\eqref{eq:leftboundaryproduct} and
its right-edge analogue show explicitly that bounded ratios of the boundary
gauge factors involve only bounded products of the extreme diagonal weights,
so no unbounded history is introduced when the gauge is undone.
\end{proof}

\subsection{How reflection reduces the number of minors}\label{sec:nonautreflection}

For Toeplitz data, different products of eigenvalues of one fixed
transfer can coincide (Section~\ref{sec:symmetry}).  Even when the
transfer varies, reflection can force linear relations among the minors
themselves.  We derive this distinction, discussed for ordinary Toeplitz
matrices in \cite{AlekseyevKhomovskySymmetries2026}, from the T-system.

Assume throughout this subsection that $d=2m$ and that the coherent two-layer
arrays satisfy the global reflection conditions
\begin{equation}\label{eq:globalreflection}
 A^T=\varepsilon A,\qquad B^T=B,
 \qquad \varepsilon\in\{1,-1\},
\end{equation}
with zero diagonal in the first layer when $\varepsilon=-1$.

\begin{lemma}\label{lem:nonautreflection}
For every $i,j$ and $n\ge0$,
\begin{equation}\label{eq:Deltareflection}
 \Delta_{j,i}^{(n)}=\varepsilon^n\Delta_{i,j}^{(n)}.
\end{equation}
Equivalently, in the balanced T-system coordinates of
Lemma~\ref{lem:tsystem},
\begin{equation}\label{eq:Xnonautreflection}
 X_{2m-\alpha,s,k}=\varepsilon^{k+1}X_{\alpha,s,k}.
\end{equation}
In particular, when $\varepsilon=-1$,
\begin{equation}\label{eq:skewoddzero}
 D_{2r+1}=0.
\end{equation}
\end{lemma}

\begin{proof}
The contiguous block with northwest corner $(j,i)$ is
$\varepsilon$ times the transpose of the corresponding first-layer block
with northwest corner $(i,j)$, while the denominator block is its transpose.
Lemma~\ref{lem:transpose-scale} gives \eqref{eq:Deltareflection}.  Transpose
fixes $s=i+j+n$ and $k=n-1$, while
$\alpha=j-i+m$ is sent to $2m-\alpha$, proving
\eqref{eq:Xnonautreflection}.  For $i=j$ and $\varepsilon=-1$,
\eqref{eq:Deltareflection} gives $D_n=(-1)^nD_n$.
\end{proof}

The simplest pairing already occurs for a second-order recurrence.
If $u,v$ both solve $f_{t+2}=a_tf_{t+1}-b_tf_t$, set
$W_t:=u_tv_{t+1}-u_{t+1}v_t$.  Substituting the recurrence gives
\[
 W_{t+1}=u_{t+1}(a_tv_{t+1}-b_tv_t)
         -(a_tu_{t+1}-b_tu_t)v_{t+1}=b_t W_t.
\]
Thus the pairing of the two solution windows changes by a factor
independent of the solutions.  In particular, a zero pairing stays zero.

For wider bands reflection exchanges the first interior layer with
the layer of complementary minors.  As in the cofactor formula for the inverse,
this identifies vectors with linear functionals.  This \emph{self-duality}
gives a nondegenerate pairing $\beta_t$.  A map that multiplies
all pairings by the same nonzero scalar is called a \emph{similitude}.
A subspace is \emph{isotropic} if its vectors pair to zero with one
another.  We use the normalized T-system here and the original
coordinates in Section~\ref{sec:rawgeneral}.

\begin{lemma}\label{lem:selfdualmodule}
On the generic locus of \eqref{eq:globalreflection}, let
$\mathcal V_t$ be the $2m$-dimensional state space of the fundamental
characteristic recurrence and let
\[
 \mathsf M_t:\mathcal V_t\longrightarrow\mathcal V_{t+1}
\]
be its transfer matrix.  There are nondegenerate bilinear forms
$\beta_t$ and nonzero scalars $\chi_t$ such that
\begin{equation}\label{eq:similitude}
 \mathsf M_t^T\beta_{t+1}\mathsf M_t=\chi_t\beta_t,
\end{equation}
and
\begin{equation}\label{eq:betatype}
 \beta_t^T=-\varepsilon\,\beta_t.
\end{equation}
Moreover, the $m$ characteristic solutions whose Casoratian gives the
principal middle component span a maximal $\beta_t$-isotropic subspace.
The matrices of $\beta_t$ and the ratios $\chi_t$ may be chosen rational in a
finite window of the two initial layers.
\end{lemma}

\begin{proof}
Choose, locally, $2m$ consecutive fundamental characteristic solutions
$u_1,\ldots,u_{2m}$ forming a basis.  By the discrete-Wronskian formula
\eqref{eq:Twronskian}, the layer $\alpha=2m-1$ consists of complementary
$(2m-1)$-fold Casoratians of these solutions.  Since the boundary
$T_{2m,s,k}=1$ trivializes the determinant module, these complementary
Wronskians are the dual basis, up to nonzero local gauge factors.  Reflection
\eqref{eq:Xnonautreflection} identifies that dual layer with the reflected
fundamental layer.  Hence reflection gives an isomorphism
\[
 \mathcal V\simeq\mathcal V^\vee\otimes\chi
\]
for a rank-one difference module $\chi$, which in a state basis is precisely
\eqref{eq:similitude}.

With the characteristic solutions ordered from left to right, complementary
Wronskians show that the Gram matrix is anti-diagonal: the covector dual to
$u_r$ is represented by the reflected solution $u_{2m+1-r}$.  Interchanging
the omitted solution in the complementary $(2m-1)$-Wronskian changes its
orientation by $(-1)^{2m-1}=-1$, while the first-layer reflection contributes
the factor $\varepsilon$.  With this standard complementary-Wronskian
orientation, therefore,
\[
 \beta_t(u_r,u_s)=0\quad(r+s\ne2m+1),\qquad
 \beta_t(u_r,u_{2m+1-r})
 =-\varepsilon\,\beta_t(u_{2m+1-r},u_r),
\]
which proves \eqref{eq:betatype}.  The principal middle Casoratian uses one
of the two consecutive half-blocks
$u_1,\ldots,u_m$ after shifting the characteristic index.  The anti-diagonal
form therefore vanishes on their span, which is maximal isotropic because it
has dimension $m$.

All Wronskians and reflection gauges involved above use only finitely many
nearby T-system variables, and those are rational functions of a finite
window of the original two layers.  This gives the final locality statement.
\end{proof}

By \eqref{eq:betatype}, in characteristic different from two, symmetric
data give an alternating form (the symplectic case), and skew data a
symmetric form (the orthogonal case).  For discrete symplectic systems
see \cite{DoslyKratz2007,ZemanekClark2022}.  Identifying the reflected
layers for symmetric data amounts to the Dynkin folding $A_{2m-1}\to C_m$
\cite{InoueIyamaKellerKunibaNakanishi2013}.

Choose a basis of an $m$-dimensional subspace (an $m$-plane) and
write its vectors as columns.  Their maximal minors form the
\emph{Pl\"ucker vector}.  A basis change multiplies all these minors
by the same nonzero scalar, so they determine a line independent of
the basis.  For an alternating
form $\omega$, an isotropic $m$-plane in dimension $2m$ is
\emph{Lagrangian}.  The contraction $\mathsf c_\omega$ pairs two wedge
factors by $\omega$ and sums the wedges of the remaining factors with
alternating signs.  Its kernel is the \emph{primitive space}.
For a nondegenerate symmetric form on a $2m$-dimensional space $V$,
the orthogonal complement of an $m$-plane again has dimension $m$.
The Hodge operator on $\Lambda^m V$ carries the Pl\"ucker line of
each plane to that of its complement.  After extending the field
and normalizing the operator to square to the identity, its $+1$ and
$-1$ eigenspaces are called the \emph{Hodge halves}.

\begin{lemma}\label{lem:middleisotropic}
Let $V$ have dimension $2m$.
\begin{enumerate}[label=(\roman*)]
\item Over a field of characteristic zero, for a nondegenerate alternating form $\omega$, the primitive middle
space
\[
 \ker\!\left(\mathsf c_\omega:\Lambda^mV\to\Lambda^{m-2}V\right)
\]
has dimension
\begin{equation}\label{eq:spdim}
 D_{\mathrm{Sp}}(m):=
 \binom{2m}{m}-\binom{2m}{m-2},
\end{equation}
with the second binomial interpreted as $0$ for $m=1$, and it contains the
Pl\"ucker vector of every Lagrangian $m$-plane.

\item Over a field of characteristic different from $2$, for a nondegenerate symmetric form, after a harmless scalar extension,
\begin{equation}\label{eq:Hodgesplit}
 \Lambda^mV=\Lambda^m_+V\oplus\Lambda^m_-V,
 \qquad
 \dim\Lambda^m_\pm V=\frac12\binom{2m}{m},
\end{equation}
and the Pl\"ucker vector of every maximal isotropic $m$-plane lies in one
Hodge summand.
\end{enumerate}
\end{lemma}

\begin{proof}
These are the standard middle-degree symplectic and orthogonal reductions,
used in the same representation-theoretic role in our earlier symmetry paper
\cite{AlekseyevKhomovskySymmetries2026}.  In the symplectic case the
Lefschetz contraction is onto in middle degree, giving \eqref{eq:spdim}, and
an isotropic wedge contracts to zero.  In the orthogonal case the normalized
Hodge operator pairs complementary coordinate wedges, so its two middle
eigenspaces have equal dimension; a maximal isotropic plane equals its
orthogonal complement, making its Pl\"ucker line Hodge invariant.
\end{proof}

For $m=2$ in characteristic zero these formulas explain the counts
in the introduction.  Of the six minors, five suffice for symmetric
data and three at even times for skew data.  We apply Lemma~\ref{lem:nonautwedge} within
these smaller spaces.  We call the successive transfers and their
ordered products the \emph{cocycle}.  A family of subspaces carried
into one another by the transfers is an \emph{invariant subbundle}
when its dimension is constant.

\begin{theorem}\label{thm:nonautreflection}
Assume \eqref{eq:globalreflection} and generic regular data.
\begin{enumerate}[label=(\roman*)]
\item If $\varepsilon=1$ and the coefficient field has characteristic zero, the principal sequence $D_n$ is annihilated by a
homogeneous variable-coefficient recurrence of order at most
\begin{equation}\label{eq:nonautsymbound}
 D_{\mathrm{Sp}}(m)
 =\binom{2m}{m}-\binom{2m}{m-2}.
\end{equation}

\item If $\varepsilon=-1$ and the coefficient field has characteristic different from $2$, the odd terms vanish.  The even subsequence
$E_r:=D_{2r}$ is annihilated by a homogeneous variable-coefficient recurrence
of order at most
\begin{equation}\label{eq:nonautskewbound}
 D_{\mathrm O}(m):=\frac12\binom{2m}{m}.
\end{equation}
Equivalently, the full sequence has a recurrence using only even shifts and
of total shift width at most $\binom{2m}{m}$.
\end{enumerate}
In both cases the coefficients may be chosen rational in a finite window of
the reflection-compatible two-layer data.
\end{theorem}

\begin{proof}
In the symmetric case, gauge \eqref{eq:similitude} to a symplectic cocycle.
The principal $m$-frame is Lagrangian by
Lemma~\ref{lem:selfdualmodule}, so its exterior state lies in
$\ker\mathsf c_{\beta_t}$.  The transfer matrices intertwine the contractions,
therefore these primitive spaces form an invariant rank-$D_{\mathrm{Sp}}(m)$
subbundle.  Applying the same finite-dimensional elimination as in
Lemma~\ref{lem:nonautwedge}, now inside this smaller bundle, gives
\eqref{eq:nonautsymbound}.

In the skew case, \eqref{eq:skewoddzero} gives the first assertion.  The
principal exterior state is the Pl\"ucker vector of a maximal isotropic plane
for the symmetric form of Lemma~\ref{lem:selfdualmodule}; hence at each even
time it lies in one Hodge half.  The two-step transfer carries that Hodge half
to the corresponding half two times later.  Its rank is
$D_{\mathrm O}(m)$ by Lemma~\ref{lem:middleisotropic}, so elimination on the
even-time cocycle gives \eqref{eq:nonautskewbound}.  Writing that recurrence
in the original index uses only powers of $S^2$.

Finally, the reduced forms, contractions, Hodge operators, and transfer
matrices are all obtained from finite Wronskian windows, so the resulting
scalar coefficients are rational in a bounded window of the initial data.
As in Theorem~\ref{thm:nonaut}, a dependence found after a scalar extension
descends to the original coefficient field.
\end{proof}

\begin{remark}\label{rem:structuralspectral}
There are three reasons why the order can drop.  First, in
characteristic zero the relations among the minors leave
$D_{\mathrm{Sp}}(m)$ coordinates for symmetric data and
$\frac12\binom{2m}{m}$ at even times for skew data.  This argument
works even when the transfer changes at every step.
Second, for a fixed transfer, different products of characteristic
roots can coincide.  This gives the Toeplitz bounds $(3^m+1)/2$
and $2\cdot3^{m-1}$ for the full sequences, respectively
(see also \cite{AlekseyevKhomovskySymmetries2026}).
Third, in odd characteristic some linear combinations of symmetric
states can give zero at every later observation.  Removing these
directions leaves $D_p(m)$ coordinates
(Theorem~\ref{thm:oddcharreflection}).  For $p=3$ this number is
$(3^m+1)/2$ even for varying transfers.  Thus at $m=4$ it falls from
$42$ to $41$ for a different reason than in the Toeplitz calculation.
\end{remark}

\begin{remark}
The $A_r$ T-system has network solutions with time-dependent edge weights
\cite{DiFrancescoKedem2013Boundaries,DiFrancesco2014Networks}.  The
fundamental sequence is a matrix coefficient of a product of $d\times d$
local transfer matrices, and the $\alpha$th component is the corresponding
$\alpha$-path minor.  Lemma~\ref{lem:nonautwedge} is the scalar form of
finite-dimensional elimination on the compound matrices $\Lambda^\alpha M_t$.
\end{remark}

\subsection{Computing the recurrence from the two initial layers}\label{sec:rawgeneral}

We can recover the fundamental recurrence directly from small blocks of
unscaled, or \emph{raw}, data.  The principal value is then a Casoratian
divided by a boundary factor.

Put
\[
 p:=m_1,\qquad q:=m_2,\qquad d:=p+q,
 \qquad N:=\binom dp,
\]
and assume $1\le p\le d-1$.  For an integer $i$ define
\begin{equation}\label{eq:rawgeneralUi}
 U_i(t):=\Delta_{i,i-p+1}^{(t-i+1)}.
\end{equation}
The fundamental layer of the boundary gauge factors into a time factor and a
characteristic factor, so all $U_i$ satisfy one common monic order-$d$
recurrence
\begin{equation}\label{eq:rawgeneralrec}
 U_i(t+d)=\sum_{r=0}^{d-1}c_r(t)U_i(t+r).
\end{equation}

For the $d$ equations determining the $c_r(t)$, set $i=t-h$ for
$0\le h\le d-1$.  Write $U_{t-h}(t+r)$, $0\le r\le d$, as
\begin{equation}\label{eq:rawgeneralUhr}
 U_{h,r}(t):=\Delta_{t-h,t-h-p+1}^{(h+r+1)}.
\end{equation}
Define
\begin{equation}\label{eq:rawgeneralH}
 H_t:=\bigl(U_{h,d-1-r}(t)\bigr)_{0\le h,r\le d-1},
 \qquad
 v_t:=\bigl(U_{h,d}(t)\bigr)_{0\le h\le d-1}^{T}.
\end{equation}
Then
\begin{equation}\label{eq:rawgeneralc}
 \begin{bmatrix}c_{d-1}(t)\\c_{d-2}(t)\\\vdots\\c_0(t)\end{bmatrix}
 =H_t^{-1}v_t.
\end{equation}
The raw extraction therefore uses a $d\times d$ solve and generalized minors
of order at most $2d$.

For $n\ge p$, define
\begin{equation}\label{eq:rawgeneralGamma}
 \Gamma_n:=\prod_{r=1}^{p-1}
 \Delta_{p-r+1,1-r}^{(n-p+2r)},
\end{equation}
with empty product $1$ for $p=1$.

\begin{lemma}\label{lem:rawgeneralcas}
For $D_n=\Delta_{1,1}^{(n)}$,
\begin{equation}\label{eq:rawgeneralcas}
 \Gamma_nD_n
 =\det_{\substack{0\le h\le p-1\\1\le b\le p}}
 \left(\Delta_{h+1,h+2-p}^{(n-h+b-1)}\right)
 =\det_{1\le i,b\le p}\bigl(U_i(n+b-1)\bigr).
\end{equation}
\end{lemma}

\begin{proof}
Work on the generic chart used for the boundary normalization in
Lemma~\ref{lem:tsystem}.  Write that normalization as
\[
 T_{\alpha,s,k}=\sigma_\alpha\,
 \mathfrak g_{\alpha,s,k}X_{\alpha,s,k},
 \qquad \sigma_\alpha:=(-1)^{\alpha(\alpha-1)/2},
\]
where, by \eqref{eq:Tgauge},
\[
 \mathfrak g_{\alpha,s,k}:=
 F(s+k+\alpha)G(s+k-\alpha)
 H(s-k+\alpha)K(s-k-\alpha).
\]
The left boundary is normalized to one, so
$\mathfrak g_{0,s,k}^{-1}=X_{0,s,k}$.

Set $s:=n+2$, $k:=n-1$, $x:=s+k$, and $y:=s-k$.
The raw entry underlying the $(a,b)$ entry of
\eqref{eq:Twronskian} at layer $\alpha=p$ is
\[
 X_{1,s-a+b,k+a+b-p-1}
 =\Delta_{p-a+1,\,2-a}^{(n+a+b-p-1)}.
\]
Its gauge factor separates into a column factor and a row factor:
\[
 \mathfrak g_{1,s-a+b,k+a+b-p-1}
 =F(x+2b-p)G(x+2b-p-2)
  H(y-2a+p+2)K(y-2a+p).
\]
Let $E$ be the $p\times p$ matrix in the first determinant of
\eqref{eq:rawgeneralcas}, with rows indexed by $h=0,\ldots,p-1$.
The substitution $h=p-a$ reverses the rows, with sign $\sigma_p$.
Thus \eqref{eq:Twronskian} gives
\[
 \sigma_p\mathfrak g_{p,s,k}D_n
 =\sigma_p P\det E,
\]
where
\[
 P:=\prod_{b=1}^{p}F(x+2b-p)G(x+2b-p-2)
     \prod_{a=1}^{p}H(y-2a+p+2)K(y-2a+p).
\]
In the quotient $\mathfrak g_{p,s,k}/P$, the four endpoint factors
$F(x+p)$, $G(x-p)$, $H(y+p)$, and $K(y-p)$ cancel.  Pairing the
remaining factors gives explicitly
\begin{align*}
 \frac{\mathfrak g_{p,s,k}}{P}
 &=\prod_{r=1}^{p-1}
   \frac{1}{F(x-p+2r)G(x-p+2r)H(y+p-2r)K(y+p-2r)}\\
 &=\prod_{r=1}^{p-1}\mathfrak g_{0,s,k-p+2r}^{-1}
  =\prod_{r=1}^{p-1}X_{0,s,k-p+2r}\\
 &=\prod_{r=1}^{p-1}
   \Delta_{p-r+1,\,1-r}^{(n-p+2r)}
  =\Gamma_n.
\end{align*}
This proves the first equality, including its sign.  The second follows
from \eqref{eq:rawgeneralUi} by setting $i=h+1$.
All identities are rational identities in the original two layers, so
they also hold wherever the prescribed continuation is defined.
\end{proof}

Introduce
\begin{equation}\label{eq:rawgeneralL}
 \mathcal L:=S^d-\sum_{r=0}^{d-1}c_r(t)S^r,
 \qquad (Sf)(t):=f(t+1).
\end{equation}
Let
\begin{equation}\label{eq:rawgeneralExt}
 \operatorname{Ext}^{p}(\mathcal L)
 =\sum_{j=0}^{N}q_j(t)S^j,
 \qquad N=\binom dp,
\end{equation}
be a scalar representative of its $p$th exterior power.  This
\emph{scalarization} eliminates all but the Casoratian coordinate as in
Lemma~\ref{lem:nonautwedge}.  Since $S c_j(t)=c_j(t+1)S$, the order of
factors matters.  For this cyclic-vector construction in Ore operator
notation, see
\cite{BronsteinMuldersWeil1997,KauersJaroschekJohansson2015,BouKaedbeyVanHoeij2026}.

\begin{theorem}\label{thm:rawgeneral}
For a generic coherent position-dependent $(m_1,m_2)$-banded Dodgson array,
\begin{equation}\label{eq:rawgeneralann}
 \sum_{j=0}^{N}q_j(n)\Gamma_{n+j}D_{n+j}=0.
\end{equation}
Equivalently,
\begin{equation}\label{eq:rawgeneralannD}
 \sum_{j=0}^{N}\widehat q_j(n)D_{n+j}=0,
 \qquad
 \widehat q_j(n):=q_j(n)\frac{\Gamma_{n+j}}{\Gamma_n}.
\end{equation}
Every coefficient is rational in a finite window of the original two-layer
data.  The matrix-dependent extraction requires only the $d\times d$ solve
\eqref{eq:rawgeneralc}; the binomial dimension enters only in the universal
exterior-power scalarization.
\end{theorem}

\begin{proof}
The sequences $U_i$ solve $\mathcal Lf=0$ and
Lemma~\ref{lem:rawgeneralcas} identifies $\Gamma_nD_n$ with their
$p\times p$ Casoratian.  Hence \eqref{eq:rawgeneralann} follows from
\eqref{eq:rawgeneralExt}.  The boundary factor satisfies
\begin{equation}\label{eq:rawgeneralGammaratio}
 \frac{\Gamma_{n+j}}{\Gamma_n}
 =\prod_{r=1}^{p-1}
   \frac{\prod_{s=0}^{j-1}a_{n+r+1+s,n+r+1-p+s}}
        {\prod_{s=0}^{j-1}b_{n+r+s,n+r-p+s}},
\end{equation}
so the conversion back to $D_n$ uses only a finite strip.
\end{proof}

\begin{remark}\label{rem:rawduality}
Transposition exchanges $p=m_1$ and $q=m_2$.  Thus one may perform the
exterior construction using degree $\min(m_1,m_2)$.  This is the scalar form
of
\[
 \Lambda^pV\simeq(\Lambda^{d-p}V)^*\otimes\Lambda^dV.
\]
The scalar order remains $\binom d{m_1}=\binom d{m_2}$, but the individual
Casoratians become smaller for strongly unbalanced bands.
\end{remark}

The table compares the scalar order bound with the size of the linear
system \eqref{eq:rawgeneralc} and the largest block needed to form it.
\begin{center}
\begin{tabular}{ccccc}
\toprule
$(m_1,m_2)$ & $d$ & scalar order & raw solve & largest raw minor\\
\midrule
$(1,1)$ & $2$ & $2$  & $2\times2$ & $4$\\
$(2,2)$ & $4$ & $6$  & $4\times4$ & $8$\\
$(3,2)$ & $5$ & $10$ & $5\times5$ & $10$\\
$(3,3)$ & $6$ & $20$ & $6\times6$ & $12$\\
$(4,4)$ & $8$ & $70$ & $8\times8$ & $16$\\
\bottomrule
\end{tabular}
\end{center}

\subsection{A bilinear pairing from the recurrence coefficients}
\label{sec:rawreflectiongeneral}

To construct the pairing of Lemma~\ref{lem:selfdualmodule}, cut each
solution window of length $2m$ into equal halves.  Only positions on
opposite sides of the cut and at most $m$ steps apart will be paired.
Hence the block connecting the two halves is triangular.

Assume throughout this subsection that $p=q=m$, so $d=2m$, and write the raw
fundamental operator as
\begin{equation}\label{eq:rawbalancedL}
 \mathcal L=S^{2m}-\sum_{j=0}^{2m-1}c_j(t)S^j.
\end{equation}
For a Laurent difference operator
$\mathcal A=\sum_k \alpha_k(t)S^k$, let
\begin{equation}\label{eq:formaladjoint}
 \mathcal A^*:=\sum_k S^{-k}\alpha_k(t)
\end{equation}
be its formal adjoint.  Thus a term $\alpha_k(t)S^k$ becomes
$\alpha_k(t-k)S^{-k}$.  Centering the recurrence places its shifts
between $-m$ and $m$, so reflection can be read off by comparing
opposite shifts.

\begin{lemma}
\label{lem:rawprojectiveadjoint}
Assume the balanced reflection conditions \eqref{eq:globalreflection} with
sign $\varepsilon\in\{1,-1\}$.  On the generic raw chart there is a nonzero
scalar gauge $\eta_t$ such that, for
\[
 \mathcal A:=S^{-m}\mathcal L,
\]
one has
\begin{equation}\label{eq:rawprojectiveadjoint}
 \mathcal A^*=\varepsilon\,\eta\mathcal A\eta^{-1},
\end{equation}
where $\eta$ denotes multiplication by the sequence $\eta_t$.  Put
\begin{equation}\label{eq:rawgeneralrt}
 r_t:=\frac{\eta_{t+1}}{\eta_t},\qquad
 R_j(t):=\prod_{h=0}^{j-1}r_{t+h},\qquad R_0(t):=1.
\end{equation}
Then
\begin{equation}\label{eq:rawgeneralouteridentity}
 c_0(t)R_m(t)=-\varepsilon,
\end{equation}
and, for $1\le j\le m-1$,
\begin{equation}\label{eq:rawgeneraldualidentities}
 c_{m+j}(t)c_0(t+j)
 \prod_{h=j}^{m-1}r_{t+h}=-c_{m-j}(t+j).
\end{equation}
Moreover,
\begin{equation}\label{eq:rawgeneralcentralidentity}
 (1-\varepsilon)c_m(t)=0.
\end{equation}
For $m\ge2$, on the open chart where the displayed denominator is nonzero,
$r_t$ is itself a fixed-window rational function of the raw coefficients:
\begin{equation}\label{eq:rawgeneralrtexplicit}
 r_t=-\frac{c_1(t)}
 {c_0(t)c_{2m-1}(t-m+1)}.
\end{equation}
\end{lemma}

\begin{proof}
The $(2m-1)$st T-system layer is, by the discrete-Wronskian formula
\eqref{eq:Twronskian}, the family of complementary Casoratians of a
fundamental family on the first layer.  Equivalently,
$\Lambda^{2m-1}\mathcal V\simeq\mathcal V^\vee\otimes\det\mathcal V$.
The normalized boundary $T_{2m,s,k}=1$ trivializes the determinant line, as
in the proof of Lemma~\ref{lem:selfdualmodule}; in scalar Ore coordinates
the resulting dual characteristic module is the formal-adjoint module of the
centered operator $S^{-m}\mathcal L$.  Reflection
\eqref{eq:Xnonautreflection} identifies this dual layer with the first layer.
The boundary gauge \eqref{eq:Tgauge}, restricted to one characteristic,
factors into a common function of the evolution variable and a constant
factor depending on the chosen characteristic solution.  Thus the induced
intertwiner between the scalar operator and its adjoint is of order zero,
namely multiplication by a common scalar sequence $\eta_t$.  With the
complementary-Wronskian orientation used in
Lemma~\ref{lem:selfdualmodule}, the reflection sign is $\varepsilon$, which
gives \eqref{eq:rawprojectiveadjoint}.

Write
\[
 \mathcal A=\sum_{k=-m}^{m}\alpha_k(t)S^k,
 \qquad
 \alpha_m(t)=1,
 \qquad
 \alpha_k(t)=-c_{m+k}(t-m)\quad(k<m).
\]
Comparing the coefficient of $S^k$ in
\eqref{eq:rawprojectiveadjoint} gives
\begin{equation}\label{eq:rawadjointcoeffcompare}
 \alpha_{-k}(t+k)
 =\varepsilon\frac{\eta_t}{\eta_{t+k}}\alpha_k(t).
\end{equation}
For $k=m$ this is \eqref{eq:rawgeneralouteridentity}.  For
$1\le k\le m-1$, combine \eqref{eq:rawadjointcoeffcompare} with the shifted
instance of \eqref{eq:rawgeneralouteridentity}; after cancellation one gets
\eqref{eq:rawgeneraldualidentities}.  The case $k=0$ gives
\eqref{eq:rawgeneralcentralidentity}.  Finally, take $j=m-1$ in
\eqref{eq:rawgeneraldualidentities} and replace $t$ there by $t-m+1$; this
is exactly \eqref{eq:rawgeneralrtexplicit}.
\end{proof}

At a cut between positions $q-1$ and $q$, pair entries of $u$ to
the left with entries of $v$ to the right, and conversely.  The
weighted sum below is called a \emph{bilinear concomitant} in discrete
Lagrange identities \cite{Logan1973}.  We call it the \emph{flux}
through the cut.  Moving the cut one step will leave the flux unchanged
when both sequences solve the recurrence.

\begin{proposition}
\label{prop:rawcutflux}
Write
\begin{equation}\label{eq:rawcenteredalpha}
 \mathcal A=\sum_{k=-m}^{m}\alpha_k(t)S^k,
 \qquad
 \alpha_m(t)=1,
 \qquad
 \alpha_k(t)=-c_{m+k}(t-m)\quad(k<m).
\end{equation}
For integers $x<y$ with $1\le y-x\le m$, put
\begin{equation}\label{eq:rawedgeweight}
 \omega_{x,y}:=\eta_x\alpha_{y-x}(x).
\end{equation}
For every nonzero shift, projective adjoint symmetry gives the reverse-edge
rule
\begin{equation}\label{eq:rawreverseedge}
 \eta_y\alpha_{x-y}(y)=\varepsilon\omega_{x,y}.
\end{equation}
For two scalar sequences $u,v$, define the flux through the cut immediately
before $q$ by
\begin{equation}\label{eq:rawcutflux}
 \mathcal J_q(u,v):=
 \sum_{\substack{x<q\le y\\1\le y-x\le m}}
 \omega_{x,y}\bigl(u_xv_y-\varepsilon u_yv_x\bigr).
\end{equation}
Then the discrete Green identity is
\begin{equation}\label{eq:rawgreenidentity}
 \mathcal J_{q+1}(u,v)-\mathcal J_q(u,v)
 =\eta_q\Bigl(
 u_q(\mathcal Av)_q-\varepsilon v_q(\mathcal Au)_q
 \Bigr).
\end{equation}
Consequently $\mathcal J_q(u,v)$ is independent of $q$ whenever $u$ and
$v$ solve $\mathcal Af=0$.
\end{proposition}

\begin{proof}
When the cut moves from $q$ to $q+1$, the newly crossing edges are precisely
$(q,q+k)$, $1\le k\le m$, while the edges that cease to cross are
$(q-k,q)$, $1\le k\le m$.  Therefore
\begin{align*}
 \mathcal J_{q+1}-\mathcal J_q
 ={}&\sum_{k=1}^{m}\eta_q\alpha_k(q)
 \bigl(u_qv_{q+k}-\varepsilon u_{q+k}v_q\bigr)\\
 &-\sum_{k=1}^{m}\omega_{q-k,q}
 \bigl(u_{q-k}v_q-\varepsilon u_qv_{q-k}\bigr).
\end{align*}
By \eqref{eq:rawreverseedge},
$\omega_{q-k,q}=\varepsilon\eta_q\alpha_{-k}(q)$.
Substitution gives \eqref{eq:rawgreenidentity}; the central $k=0$ term is
zero because coefficient comparison in
\eqref{eq:rawprojectiveadjoint} gives
$(1-\varepsilon)\alpha_0(q)=0$.  The final assertion is immediate.
\end{proof}

To use this conservation law in the recurrence, divide the flux at
$q=t+m$ by $\eta_t$.  The normalized pairing now changes by the factor
$r_t^{-1}$ at each step, and its matrix uses only nearby coefficients.

\begin{theorem}
\label{thm:triangularraw}
Under the hypotheses of Lemma~\ref{lem:rawprojectiveadjoint}, define the
lower-triangular $m\times m$ matrix
\begin{equation}\label{eq:rawgeneralHref}
 \mathsf H_t=(h_{ij}(t))_{0\le i,j\le m-1},\qquad
 h_{ij}(t):=
 \begin{cases}
 R_j(t)\,\dfrac{c_{i-j}(t+j)}{c_0(t+j)},&j\le i,\\[7pt]
 0,&j>i.
 \end{cases}
\end{equation}
Then
\begin{equation}\label{eq:rawgeneralBref}
 \mathcal B_t:=
 \begin{bmatrix}
 0&\mathsf H_t\\
 -\varepsilon\mathsf H_t^T&0
 \end{bmatrix}
\end{equation}
is nondegenerate and satisfies
\begin{equation}\label{eq:rawgeneralBtransport}
 M_t^T\mathcal B_{t+1}M_t=r_t^{-1}\mathcal B_t,
\end{equation}
where $M_t$ is the $2m\times2m$ raw shift companion of
\eqref{eq:rawgeneralrec}.  In particular, the reflection-induced raw
concomitant can always be chosen with a lower-triangular cross block.
Moreover,
\begin{equation}\label{eq:rawgeneralHdet}
 \det\mathsf H_t
 =\prod_{h=0}^{m-2}r_{t+h}^{m-1-h}.
\end{equation}
Thus all entries of the concomitant are rational in a fixed finite window of
the original two-layer data.
\end{theorem}

\begin{proof}
Consider the cut $q=t+m$ and write
\[
 \mathbf u_t:=(u_t,u_{t+1},\ldots,u_{t+2m-1})^T,
 \qquad
 \mathbf v_t:=(v_t,v_{t+1},\ldots,v_{t+2m-1})^T.
\]
An edge crossing this cut has the form
\[
 x=t+i,\qquad y=t+m+j,
 \qquad 0\le i,j\le m-1.
\]
Its length is $m+j-i$, so such an edge exists in the range-$m$ operator if
and only if $j\le i$.  This already explains the lower-triangular support.
For $j\le i$, its normalized weight is
\begin{equation}\label{eq:rawHedgeweight}
 \frac{\omega_{t+i,t+m+j}}{\eta_t}
 =R_i(t)\alpha_{m+j-i}(t+i)
 =R_j(t)\frac{c_{i-j}(t+j)}{c_0(t+j)}
 =h_{ij}(t).
\end{equation}
For the second equality, use \eqref{eq:rawreverseedge} at the two endpoints
and then
$c_0(t+j)R_m(t+j)=-\varepsilon$ from
\eqref{eq:rawgeneralouteridentity}.  Hence the cut flux is exactly
\begin{equation}\label{eq:rawfluxmatrix}
 \mathcal J_{t+m}(u,v)
 =\eta_t\,\mathbf u_t^T\mathcal B_t\mathbf v_t.
\end{equation}

If $u$ and $v$ are solutions, Proposition~\ref{prop:rawcutflux} makes the
left side independent of the cut.  Since
$\mathbf u_{t+1}=M_t\mathbf u_t$ and
$\eta_{t+1}=r_t\eta_t$, equation \eqref{eq:rawfluxmatrix} at two consecutive
cuts gives
\[
 M_t^T\mathcal B_{t+1}M_t=r_t^{-1}\mathcal B_t.
\]
Thus the transport law is the conservation law for the discrete Green flux.
The diagonal entries of $\mathsf H_t$ are
$R_0(t),\ldots,R_{m-1}(t)$, whose product is
\eqref{eq:rawgeneralHdet}; hence the form is nondegenerate on the generic
chart.  Finally, \eqref{eq:rawgeneralrtexplicit} and
Theorem~\ref{thm:rawgeneral} give fixed-window rationality, and the identities
extend rationally across overlapping charts.
\end{proof}

\begin{remark}
\label{rem:rawcutnetwork}
Proposition~\ref{prop:rawcutflux} gives a combinatorial explanation of the
matrix $\mathsf H_t$.  Take the integer line as a vertex set and join $x$ to
$x+k$ for $1\le k\le m$, with edge weight
$\omega_{x,x+k}$.  At the cut $t+m$, the crossing edges are indexed by
pairs $(i,j)$ with $0\le j\le i\le m-1$, and their normalized edge-weight
matrix is precisely $\mathsf H_t$.  Thus each nonzero entry of the triangular
block is one crossing interaction, rather than a sum obtained after
elimination; triangularity is simply the finite interaction range.

This cut graph is not itself the folded planar network sought in the open
problems.  Indeed, for $m\ge5$ its bipartite crossing graph contains a
$K_{3,3}$ subgraph: take left indices $i=2,3,4$ and right indices $j=0,1,2$.
Therefore any genuinely planar realization for general $m$ must introduce
internal vertices, path sums, or an equivalent factorization.  The cut-flux
model identifies exactly what such a planar model must reproduce.
\end{remark}

A change of basis in the second half of each window makes the pairing
matrix independent of $t$ while leaving the principal minor unchanged.
We can then use the same reduced coordinates at every step.

\begin{corollary}
\label{cor:rawgeneralreflection}
Put
\begin{equation}\label{eq:rawgeneralstandardize}
 \mathsf S_t:=\diag(I_m,\mathsf H_t^{-1}),\qquad
 \mathsf N_t:=\mathsf S_{t+1}^{-1}M_t\mathsf S_t,
 \qquad
 J_\varepsilon:=
 \begin{bmatrix}0&I_m\\-\varepsilon I_m&0\end{bmatrix}.
\end{equation}
Then
\begin{equation}\label{eq:rawgeneralstandardtransport}
 \mathsf N_t^TJ_\varepsilon\mathsf N_t=r_t^{-1}J_\varepsilon,
 \qquad
 \det\mathsf N_t=\varepsilon r_t^{-m}.
\end{equation}
The standardization fixes the first $m$ coordinate vectors and hence preserves
the distinguished Pl\"ucker coordinate
$Z_n:=\Gamma_nD_n$ of Lemma~\ref{lem:rawgeneralcas}.

If $\varepsilon=1$, the standardized middle state evolves in the fixed
primitive space
\[
 \ker\bigl(\mathsf c_{J_1}:\Lambda^m\F^{2m}
 \longrightarrow\Lambda^{m-2}\F^{2m}\bigr).
\]
In characteristic zero this space has dimension
$\binom{2m}{m}-\binom{2m}{m-2}$.  If $\varepsilon=-1$, then after the same
harmless scalar extension as in Lemma~\ref{lem:middleisotropic}, the two fixed
middle Hodge halves have dimension $\frac12\binom{2m}{m}$ and one step
exchanges them, while two steps preserve each half.

Choose once and for all bases of these fixed primitive or Hodge spaces.  The
corresponding reduced transfer matrices are obtained from fixed linear
combinations of $m\times m$ minors of the $2m\times2m$ matrices
$\mathsf N_t$.  Thus the full $\binom{2m}{m}\times\binom{2m}{m}$ middle
compound need never be formed.
\end{corollary}

\begin{proof}
Equation~\eqref{eq:rawgeneralstandardtransport} follows by conjugating
\eqref{eq:rawgeneralBtransport}.  From \eqref{eq:rawgeneralHdet},
\[
 \frac{\det\mathsf H_{t+1}}{\det\mathsf H_t}
 =\frac{\prod_{h=1}^{m-1}r_{t+h}}{r_t^{m-1}}.
\]
Since $\det M_t=-c_0(t)$, the outer identity
\eqref{eq:rawgeneralouteridentity} gives
\[
 \det\mathsf N_t
 =-c_0(t)\frac{\det\mathsf H_{t+1}}{\det\mathsf H_t}
 =\varepsilon r_t^{-m}.
\]
The standardization matrix is the identity on the first coordinate half, so
it preserves the $0,1,\ldots,m-1$ Pl\"ucker coordinate.

For $\varepsilon=1$, \eqref{eq:rawgeneralstandardtransport} makes
$\mathsf N_t$ a symplectic similitude, and the primitive kernel is invariant
under its middle exterior power.  For $\varepsilon=-1$, it is an orthogonal
similitude.  The normalized determinant multiplier is
\[
 \frac{\det\mathsf N_t}{(r_t^{-1})^m}=-1,
\]
so the middle Hodge operator anticommutes with $\Lambda^m\mathsf N_t$; hence
one step exchanges its two eigenspaces.  Finally, every matrix entry of
$\Lambda^m\mathsf N_t$ is an $m\times m$ minor of $\mathsf N_t$.
Restricting to fixed bases of the invariant subspaces therefore uses only
fixed linear combinations of such minors.
\end{proof}

\section{Reflection coordinates and generic local orders}
\label{sec:reflection-coordinates}

Among the minors in Corollary~\ref{cor:rawgeneralreflection},
one gives the scaled principal determinant $Z_n:=\Gamma_nD_n$.  The linear functional that selects it is called the
\emph{principal observable}.  If two states give the same value of this
coordinate after every possible sequence of transfers, we can identify
them.  We first use this idea to reduce the number of coordinates in odd
characteristic.  We then show that the resulting dimension is the least
possible order of a local recurrence for generic data.

\subsection{Counting the coordinates needed in odd characteristic}
\label{sec:oddcharmodular}

Consider symmetric data first.  We label the basis vectors by paths.
Write $x_i:=e_{i-1}$ and $y_i:=e_{m+i-1}$, so that the alternating form
pairs $x_i$ with $y_i$.  Use the interleaved order
\[
 (x_1,y_1,\ldots,x_m,y_m),\qquad
 \Omega_i:=x_i\wedge y_i,
\]
and put $d_{ab}:=\Omega_a-\Omega_b$.  Juxtaposition denotes exterior product.

A \emph{two-colored Motzkin path} of length $m$ starts and ends at height
zero and never goes below it.  At each step it rises by one ($U$), falls
by one ($D$), or stays level in one of two colors ($H_x,H_y$).
Join each $U$ by an arc to the first subsequent $D$ returning to its
starting height.  These arcs do not cross.  Deleting the horizontal steps
leaves a \emph{Dyck path}, whose semilength is the number of up-steps.

To obtain the vector $\Phi_\gamma$ of a path $\gamma$, take the product of
$x_i$ or $y_i$ at each horizontal step $i$ of the corresponding color,
in increasing order of position, and one factor $d_{ab}$ per arc $(a,b)$,
$a<b$.  The arc factors have degree two and commute with all factors.
For $m=2$ the five vectors are
$x_1x_2,x_1y_2,y_1x_2,y_1y_2$ and $\Omega_1-\Omega_2$.
Thus even in this small case the path $UD$ records a difference of two
coordinate wedges.

We use $C_r:=\binom{2r}{r}/(r+1)$ for the Catalan numbers.  The groups
$\operatorname{Sp}_{2m}$ and $\operatorname{GSp}_{2m}$ preserve the
alternating form exactly and up to a nonzero factor, respectively.
A \emph{module} for a group is a vector space on which it acts linearly.
In the next proposition, $\Delta(\omega_m)$ denotes the Weyl module
associated with the last fundamental weight of the symplectic group.
We first need two concrete facts about it.  The path vectors are a
basis, and every standardized transfer preserves their span.

\begin{proposition}
\label{prop:motzkinweyl}
Let $K$ be a field of characteristic different from $2$, and let
\[
 W_m:=\operatorname{span}_K\{\Phi_\gamma:
       \gamma\text{ a two-colored Motzkin path of length }m\}
 \subseteq\Lambda^mK^{2m}.
\]
Then the Motzkin vectors are linearly independent and
\[
 \dim W_m=C_{m+1}
 =\binom{2m}{m}-\binom{2m}{m-2}.
\]
The space $W_m$ is stable under $\operatorname{GSp}_{2m}(K)$.  Restricted to
$\operatorname{Sp}_{2m}(K)$, it is the fundamental Weyl module
$\Delta(\omega_m)$.  In particular every Lagrangian Pl\"ucker vector belongs
to $W_m$.
\end{proposition}

\begin{proof}
The distinguished-coordinate argument in the proof of
Theorem~\ref{thm:sparsemiddlebasis} is unitriangular over the integers: for
fixed horizontal positions and colors, choosing $\Omega_a$ at every up-step
produces a coordinate monomial with coefficient $1$, while all other terms
are lexicographically later.  Hence the same Motzkin vectors remain
independent after reduction to any characteristic.  Their number is
$C_{m+1}$.

Let
\[
 v_+:=x_1\wedge\cdots\wedge x_m.
\]
For two positions $a<b$, the symplectic root shear
\[
 x_a\mapsto x_a+z y_b,\qquad
 x_b\mapsto x_b+z y_a
\]
acts on the corresponding factor by
\[
 x_a x_b\longmapsto
 x_a x_b+z(\Omega_a-\Omega_b)-z^2y_a y_b.
\]
For a disjoint matching, use independent commuting shears.  Repeated finite
differences between $z=1$ and $z=-1$ extract the product of the linear terms;
this is valid because $2$ is invertible.  Symplectic quarter-turns on the
unmatched positions change an $x_i$ singleton to a $y_i$ singleton.  Thus
every $\Phi_\gamma$ lies in the $\operatorname{Sp}_{2m}$-submodule generated
by $v_+$.

That cyclic module is a quotient of the Weyl module $\Delta(\omega_m)$, whose
dimension is
$\binom{2m}{m}-\binom{2m}{m-2}=C_{m+1}$; see, for example,
\cite{Foulle2005}.  Since it already contains the $C_{m+1}$ independent
Motzkin vectors, equality holds and the cyclic module is $W_m$.  Finally,
$\operatorname{GSp}_{2m}$ normalizes $\operatorname{Sp}_{2m}$ and preserves
Lagrangian subspaces, so the span of the Lagrangian Pl\"ucker orbit is
$\operatorname{GSp}_{2m}$-stable.
\end{proof}

In characteristic $p>2$, it will suffice to keep paths of height at most
$p-2$.  To count them, choose the $2s$ positions of the up- and down-steps
and color the remaining steps independently.  If $b_s(p)$ counts the
Dyck paths of semilength $s$ satisfying the height bound, with $b_0(p)=1$,
the resulting count is
\begin{equation}\label{eq:Dpm}
 D_p(m):=
 \sum_{s=0}^{\lfloor m/2\rfloor}
 \binom m{2s}2^{m-2s}b_s(p).
\end{equation}
If $P_{p-1}$ denotes the adjacency matrix of the path with vertices
$0,1,\ldots,p-2$, Xie's reflection-principle calculation gives equivalently
\begin{equation}\label{eq:Dpmwalk}
 D_p(m)=\bigl((2I+P_{p-1})^m\bigr)_{0,0}
 =\sum_{j\in\mathbb Z}
 \left[
 \binom{2m}{m+2pj}-\binom{2m}{m+2pj+2}
 \right].
\end{equation}
The sum is finite under the usual convention that an out-of-range binomial
coefficient is zero.

To see why this count arises, pair $\alpha,\beta\in W_m$ by taking
the coefficient of $x_1y_1\cdots x_my_m$ in $\alpha\wedge\beta$.
The \emph{radical} of this pairing consists of the vectors that pair to
zero with every vector of $W_m$.  Write
\[
 R_{m,p}:=\operatorname{rad}\bigl(\langle\ ,\ \rangle|_{W_m}\bigr).
\]
Passing to $W_m/R_{m,p}$ identifies states whose difference is in the
radical.  Pairing with $y_1\cdots y_m$ reads off the principal coordinate
up to sign, so this identification preserves the output.  Below we check
that it also preserves every future output.

Fixing the positions and colors of the horizontal steps gives a block of
path vectors.  Xie's results on invariant tensors \cite{Xie2026} describe
the radical in each block.  Its generators all use the same factor on
$2p-2$ positions, the \emph{Steinberg tensor} written in our coordinates
in \eqref{eq:structuralsteinberg}.

\begin{proposition}
\label{prop:steinbergradical}
Assume $\operatorname{char}K=p>2$.  Then
\[
 \dim(W_m/R_{m,p})=D_p(m).
\]
More explicitly, fix the horizontal positions $H\subseteq[m]$ and their
colors, put $E=[m]\setminus H$, and suppose $|E|=2s$.  For every
$J\subseteq E$ with $|J|=2p-2$ define
\begin{equation}\label{eq:structuralsteinberg}
 \mathfrak S_J:=
 \left(\sum_{j\in J}\Omega_j\right)^{p-1}.
\end{equation}
The radical in this horizontal block is spanned by the vectors
\begin{equation}\label{eq:steinbergpropagation}
 h_{H,\chi}\,\mathfrak S_J
 \prod_{\{a,b\}\in M}d_{ab},
\end{equation}
where $h_{H,\chi}$ is the fixed product of the colored horizontal singleton
factors and $M$ is a perfect matching of $E\setminus J$.  In particular the
radical is zero in every block with $s<p-1$.
\end{proposition}

\begin{proof}
Fix $H$ and its colors.  On each vertical position $i\in E$, identify the
two-state space $\langle1,\Omega_i\rangle$ with the natural
$\mathrm{SL}_2$-module $Ka\oplus Kb$ by
$1\leftrightarrow a$ and $\Omega_i\leftrightarrow b$.  Then, up to a harmless
sign, the alternating invariant tensor on positions $a,b$ maps to
$d_{ab}=\Omega_a-\Omega_b$.  Consequently the vertical part of the Motzkin
block is exactly the invariant tensor space
\[
 \bigl((Ka\oplus Kb)^{\otimes 2s}\bigr)^{\mathrm{SL}_2},
\]
with its noncrossing-matching basis.  The middle exterior pairing between this
block and the block with complementary horizontal colors becomes, up to one
nonzero scalar, the invariant pairing used by Xie.

By \cite[Proposition~3.2]{Xie2026}, its quotient by the radical has dimension
$b_s(p)$.  By \cite[Proposition~4.2]{Xie2026}, the entire invariant radical is
generated by inserting the bent Steinberg tensor on any $2p-2$ positions and
pairing the remaining positions.  Under the present identification that
Steinberg tensor is, up to the nonzero scalar $(p-1)!$,
\[
 \sum_{\substack{A\subseteq J\\|A|=p-1}}
 \prod_{i\in A}\Omega_i
 =\frac{1}{(p-1)!}
 \left(\sum_{j\in J}\Omega_j\right)^{p-1};
\]
here $(p-1)!\ne0$ in characteristic $p$.  This proves
\eqref{eq:steinbergpropagation}.

There are $\binom m{2s}$ choices of the vertical positions and
$2^{m-2s}$ choices of horizontal colors.  Summing the block ranks gives
\eqref{eq:Dpm}.
\end{proof}

The dimension alone does not specify which coordinates to keep.  The next
result gives a reduction rule for each path that exceeds the height bound.
Write $\operatorname{ht}(\gamma)$ for the maximum height of $\gamma$.

\begin{theorem}
\label{thm:boundedheightmotzkin}
Assume $\operatorname{char}K=p>2$.  The residue classes
\[
 \mathcal B_{m,p}:=
 \{\,\overline{\Phi_\gamma}:\
       \gamma\text{ a two-colored Motzkin path of length }m,\
       \operatorname{ht}(\gamma)\le p-2\,\}
\]
form a basis of $W_m/R_{m,p}$.  More precisely, in every fixed block of
horizontal positions and colors, every Dyck path reaching height $p-1$ has a
Steinberg relation in which it is the unique leading noncrossing state, and
all other states are strictly smaller in lexicographic Dyck-word order with
$U>D$.  Repeated reduction therefore terminates and gives a unique normal form
in the bounded-height basis.
\end{theorem}

\begin{proof}
Fix the horizontal positions and colors, let $E$ be the ordered set of the
remaining $2s$ vertical positions, and write $z_M$ for the vertical factor
associated with a noncrossing perfect matching $M$ of $E$.  Under the
identification $1\leftrightarrow a$, $\Omega_i\leftrightarrow b$ used in
the proof of Proposition~\ref{prop:steinbergradical}, order tensor words
lexicographically with $a>b$.  The unitriangular argument of
Proposition~\ref{prop:motzkinweyl} says that $z_M$ has a unique leading word
$w(M)$: it has $a$ at every left endpoint of $M$ and $b$ at every right
endpoint.  Equivalently, this is the leading-word triangularity in
\cite[Proposition~2.1]{Xie2026}.  These leading words are precisely the Dyck
words.

Put $r:=p-1$ and suppose the Dyck path of $M$ reaches height $r$.  Choose the
first cut at which the height becomes $r$.  Exactly $r$ arcs of $M$ cross
this cut.  Let $J$ be their $2r$ endpoints and let $M_0$ be the matching
obtained by deleting these arcs.  Noncrossing forces the selected arcs to be
the rainbow matching on $J$: in the induced order on $J$, all $r$ left
endpoints precede all $r$ right endpoints.

Consider the radical vector
\[
 h_{H,\chi}\,\mathfrak S_J z_{M_0},
 \qquad
 \mathfrak S_J=
 \left(\sum_{j\in J}\Omega_j\right)^r.
\]
By Proposition~\ref{prop:steinbergradical} it belongs to $R_{m,p}$.  Since
the $\Omega_j$ commute and square to zero,
\[
 \mathfrak S_J
 =r!\sum_{\substack{A\subseteq J\\|A|=r}}\prod_{i\in A}\Omega_i,
 \qquad r!=(p-1)!\ne0.
\]
Thus, on the positions $J$, its tensor expansion is a nonzero scalar multiple
of the sum of all balanced words with $r$ letters $a$ and $r$ letters $b$.
The unique lexicographically largest such word is $a^rb^r$, which is exactly
the restriction of $w(M)$ to $J$.  Multiplying by $z_{M_0}$ shows that the
whole radical vector has the unique leading word $w(M)$.

Expand this radical vector in the noncrossing-matching basis of the fixed
block.  Unitriangularity forces an expansion
\[
 c_M\Phi_M+\sum_N c_N\Phi_N,
 \qquad c_M\ne0,
 \qquad w(N)<w(M)\quad(c_N\ne0,\ N\ne M).
\]
Modulo $R_{m,p}$ this solves $\Phi_M$ in terms of strictly smaller Dyck
words.  The lexicographic order is finite, so repeated use of these relations
terminates.  A terminal path cannot reach height $r$, because the same
first-cut construction would reduce it again.  Hence the paths of height at
most $p-2$ span the quotient in this block.

Their number is $b_s(p)$, while Proposition~\ref{prop:steinbergradical}
gives quotient dimension $b_s(p)$ in the same block.  They are therefore a
basis.  Summing over the horizontal-position/color blocks proves the global
statement.  Uniqueness of the normal form follows from this basis property.
\end{proof}

\begin{theorem}
\label{thm:oddcharreflection}
Let the coefficient field have odd characteristic $p$, and assume symmetric
reflection-compatible balanced data on a generic regular chart.  After the
standardization of Corollary~\ref{cor:rawgeneralreflection}, the principal
middle state lies in $W_m$.  The subspace $R_{m,p}$ is invariant under every
standardized one-step transfer, the distinguished principal Pl\"ucker
observable vanishes on $R_{m,p}$, and the quotient cocycle has dimension
$D_p(m)$.  Consequently the principal determinant sequence satisfies a
homogeneous variable-coefficient recurrence of order at most $D_p(m)$, whose
coefficients may be chosen rational in a bounded window of the original
two-layer data.
\end{theorem}

\begin{proof}
The standardized symmetric transfer is a symplectic similitude, hence it
preserves the Lagrangian Pl\"ucker span $W_m$ by
Proposition~\ref{prop:motzkinweyl}.  For a similitude $g$ the top exterior
pairing satisfies
\[
 \langle g\alpha,g\beta\rangle
 =\det(g)\langle\alpha,\beta\rangle.
\]
Therefore its radical $R_{m,p}$ is invariant.  The principal standardized
state is the Pl\"ucker vector of a Lagrangian $m$-plane and so belongs to
$W_m$.

The distinguished all-$x$ coordinate is, up to a fixed sign, pairing with the
all-$y$ Motzkin state.  It therefore vanishes on $R_{m,p}$ and factors through
$W_m/R_{m,p}$.  Proposition~\ref{prop:steinbergradical} gives the quotient
dimension $D_p(m)$, while Theorem~\ref{thm:boundedheightmotzkin} gives its
explicit bounded-height Motzkin basis.  Finite-dimensional elimination now
produces an order-at-most-$D_p(m)$ scalar relation.  Undoing the standardizing gauge is
the same finite-window operation as in Theorem~\ref{thm:nonautreflection}, so
the recurrence coefficients are rational in a bounded window of the original
data.
\end{proof}

The lower bound on recurrence order will use one further fact about the
quotient.  After extension to an algebraic closure it is \emph{simple},
meaning that its only subspaces invariant under the whole symplectic group
are zero and the full space.  In particular, the images of any nonzero
vector under the group span the quotient.  The following remark identifies
it with the simple module denoted by $L_m(\omega_m)$.

\begin{remark}
\label{rem:foullequotient}
Proposition~\ref{prop:motzkinweyl} identifies $W_m$ with the Weyl module
$\Delta(\omega_m)$.  Foulle's $\bigl(\operatorname{Sp}_{2m},\operatorname{SL}_2\bigr)$
dual-pair description gives
\[
 \dim L_m(\omega_m)
 =\bigl[(\Lambda W)^{\otimes m}:T(0)\bigr],
\]
where $W$ is the natural two-dimensional $\operatorname{SL}_2$-module and
$\Lambda W\simeq2T(0)\oplus T(\rho)$ \cite{Foulle2005}.  In the tilting
semisimplification, tensoring by $T(\rho)$ has path-adjacency matrix
$P_{p-1}$ as in Xie's bounded-height calculation \cite{Xie2026}, so the
multiplicity of the unit is exactly
$((2I+P_{p-1})^m)_{0,0}=D_p(m)$.  Since a fundamental Weyl module has a unique
maximal proper submodule, the invariant radical above is that maximal
submodule after scalar extension, and
\[
 W_m/R_{m,p}\simeq L_m(\omega_m).
\]
Thus the Dodgson quotient is the canonical simple fundamental symplectic
module, not merely a quotient of the correct numerical size.
\end{remark}

For $p=3$ the height bound is one.  The only Dyck word of semilength $s$
that stays in this strip is $(UD)^s$.  Write $\Omega:=\sum_{i=1}^m\Omega_i$.

\begin{corollary}
\label{cor:char3allm}
In characteristic $3$ one has $b_s(3)=1$ for every $s$, and hence
\[
 D_3(m)=\frac{3^m+1}{2}.
\]
Thus every symmetric reflection-compatible nonautonomous balanced system has
structural recurrence order at most $(3^m+1)/2$; Theorem~\ref{thm:oddcharsharp}
below shows that this is the exact generic fixed-window local order.  At $m=4$,
\[
 \mathfrak S_{[4]}=\Omega^2
 =2\bigl(\Phi_{UUDD}-\Phi_{UDUD}\bigr),
\]
so the local quotient is precisely
$\Phi_{UUDD}=\Phi_{UDUD}$ and the state count is $42\to41$.
\end{corollary}

\begin{example}
\label{ex:char5m8}
Let $p=5$ and $m=8$.  The only first modular relation is the line generated by
\[
 \mathfrak S_{[8]}=(\Omega_1+\cdots+\Omega_8)^4.
\]
It eliminates the unique Dyck state of semilength four reaching height four.
Therefore
\[
 D_5(8)=C_9-1=4861.
\]
For $m<8$ no $8$-site Steinberg relation fits and $D_5(m)=C_{m+1}$.
At $m=9$ and $10$ we can insert the same relation on any eight
positions and use the remaining positions for horizontal steps or arcs.
This gives
$D_5(9)=16778$ and $D_5(10)=58598$; Theorem~\ref{thm:oddcharsharp} below
shows that these are also the corresponding generic fixed-window local
orders.  The $m=10$ case is the first in which the full contraction kernel is
larger than the Motzkin/Weyl module, which is why
Theorem~\ref{thm:oddcharreflection} is formulated on $W_m$.
\end{example}

\subsection{Sparse Catalan and Hodge coordinates}\label{sec:sparsemiddlebasis}

We now make the reduced transfer matrices explicit.  In characteristic
zero the path vectors give a basis of the full primitive space for
symmetric data.  For skew data the Hodge operator pairs coordinate wedges
up to sign, so sums and differences of at most two such wedges suffice.
Both constructions use the same reordering
\[
 (e_0,e_1,\ldots,e_{m-1},e_m,\ldots,e_{2m-1})
 \longmapsto
 (x_1,y_1,x_2,y_2,\ldots,x_m,y_m),
\]
with $x_i,y_i$ as in Section~\ref{sec:oddcharmodular}.  Neither basis
depends on the matrix entries.

Kim and Rhoades use decorated Motzkin paths to index a monomial basis of
a related exterior-algebra quotient \cite{KimRhoades2022}.  Here the arc
factor $\Omega_a-\Omega_b$ places our vectors in the primitive kernel.
Their method of replacing crossing arcs by linear combinations of
noncrossing diagrams \cite{KimRhoades2023} also has a counterpart in the
two-term rule \eqref{eq:motzkinPtolemy} below.

\begin{theorem}\label{thm:sparsemiddlebasis}
Work in characteristic zero.
\begin{enumerate}[label=(\roman*)]
\item In the symplectic case $\varepsilon=1$, the vectors
\[
 \{\Phi_\gamma:\gamma\text{ a two-colored Motzkin path of length }m\}
\]
form a basis of the primitive middle space
\[
 \ker\bigl(\mathsf c_{J_1}:\Lambda^m\F^{2m}\to
 \Lambda^{m-2}\F^{2m}\bigr).
\]
If $\gamma$ has $r$ up-steps, then $\Phi_\gamma$ has exactly $2^r$
coordinate-wedge terms.  More precisely, the number of basis vectors with
support size $2^r$ is
\begin{equation}\label{eq:motzkinprofile}
 N_{m,r}=\binom m{2r}2^{m-2r}C_r,
 \qquad
 C_r:=\frac1{r+1}\binom{2r}{r}.
\end{equation}
In particular,
\begin{equation}\label{eq:motzkincount}
 \sum_{r=0}^{\lfloor m/2\rfloor}N_{m,r}
 =C_{m+1}
 =\binom{2m}{m}-\binom{2m}{m-2}.
\end{equation}
The distinguished Pl\"ucker vector $e_0\wedge\cdots\wedge e_{m-1}$ is the
basis vector corresponding to the all-$H_x$ path.

\item In the orthogonal case $\varepsilon=-1$, after the same harmless scalar
extension as in Lemma~\ref{lem:middleisotropic}, let $\star$ be the normalized
middle Hodge operator for the standard split form.  In the same interleaved
coordinate order, put $[2m]:=\{1,\ldots,2m\}$ and let $\bar\imath$ exchange
the two members of each hyperbolic pair $(x_j,y_j)$.  For an $m$-subset
$I\subset[2m]$, set
\[
 \tau(I):=\overline{I^c}.
\]
Then, after fixing the orientation,
\begin{equation}\label{eq:hodgecoordinateinvolution}
 \star e_I=\sigma_I e_{\tau(I)},\qquad
 \sigma_I\in\{\pm1\},\qquad
 \sigma_I\sigma_{\tau(I)}=1.
\end{equation}
For each two-element $\tau$-orbit choose one representative $I$ and put
\begin{equation}\label{eq:sparsehodge}
 \Psi_I^\pm:=e_I\pm\sigma_Ie_{\tau(I)}.
\end{equation}
If $I=\tau(I)$, equivalently if $I$ contains exactly one member of each
hyperbolic pair, then $e_I$ itself belongs to the $\sigma_I$ Hodge half.
The vectors \eqref{eq:sparsehodge}, together with these fixed coordinate
wedges in their appropriate halves, form bases of the two Hodge halves.
Thus every Hodge basis vector has one or two coordinate-wedge terms.
\end{enumerate}
\end{theorem}

\begin{proof}
For (i), contraction by the inverse symplectic bivector acts on a squarefree
product of the $\Omega_i$ as the Boolean down operator
\[
 \mathsf D\!\left(\prod_{i\in A}\Omega_i\right)
 =\sum_{j\in A}\prod_{i\in A\setminus\{j\}}\Omega_i.
\]
Singleton factors $x_i$ or $y_i$ are untouched.  Because matched pairs use
disjoint indices,
\[
 \mathsf D(\Omega_a-\Omega_b)=1-1=0,
\]
and the ordinary product rule on these squarefree factors gives
$\mathsf c_{J_1}(\Phi_\gamma)=0$.

It remains to prove independence.  Fix the positions and colors of the
horizontal steps.  The remaining $2r$ positions carry a Dyck path.  In the
expansion of $\Phi_\gamma$, choose $\Omega_a$ from every matched factor
$\Omega_a-\Omega_b$ at its up-step $a$.  This gives a distinguished coordinate
monomial with coefficient $1$.  Every other term replaces at least one such
$a$ by its matched down-step $b>a$ and is therefore lexicographically later
when the nonhorizontal positions are read from left to right.  Ordering the
Dyck paths by their sets of up-step positions makes the coordinate matrix
unitriangular.  Different horizontal-position/color patterns have disjoint
coordinate supports, so all the $\Phi_\gamma$ are independent.

A path with $r$ up-steps has $r$ down-steps.  Choose their $2r$ positions,
choose one of the $C_r$ Dyck patterns on them, and color each of the remaining
$m-2r$ horizontal steps in two ways; this gives \eqref{eq:motzkinprofile}.
The usual doubling bijection sends
\[
 U\mapsto UU,\quad D\mapsto DD,\quad
 H_x\mapsto UD,\quad H_y\mapsto DU,
\]
and, after adjoining one initial $U$ and one final $D$, identifies these
paths with Dyck paths of semilength $m+1$.  Hence their total number is
$C_{m+1}$, which equals the primitive dimension in
Lemma~\ref{lem:middleisotropic}; this proves that the independent family is a
basis.  The all-$H_x$ assertion is immediate from the chosen pairing.

For (ii), the split bilinear form pairs $e_I$ nontrivially only with
$e_{\bar I}$.  By the defining wedge identity for the Hodge operator,
$\star e_I$ is therefore a nonzero multiple of the coordinate wedge whose
index is the complement of $\bar I$, namely $e_{\overline{I^c}}$; after the
normalization $\star^2=1$ this gives
\eqref{eq:hodgecoordinateinvolution}.  Its index involution $\tau$ has
one-element and two-element orbits.  On a two-element orbit,
\eqref{eq:sparsehodge} gives the two eigenvectors.  A fixed point satisfies
$I=\overline{I^c}$, which is equivalent to choosing exactly one member from
each hyperbolic pair, and its coordinate wedge is already a Hodge
eigenvector.  Collecting the appropriate eigenvectors over all orbits gives
bases of the two equal-dimensional Hodge halves.
\end{proof}

To compute the transfer in the path basis, it suffices to read one
distinguished coordinate per path and solve a triangular system.
Let $\widehat{\mathsf N}_t$
be $\mathsf N_t$ after the fixed interleaving permutation above.  For a
Motzkin path $\gamma$, let $I_\gamma$ denote the distinguished coordinate
monomial used in the proof, and let $\mathsf R_m$ be the matrix whose columns
are the $\Phi_\gamma$.  Let $\mathsf E_m$ select the coordinates $I_\gamma$, ordering paths first by
their horizontal-position/color pattern and then by the lexicographic order
used in the proof.  Then
\[
 \mathsf A_m:=\mathsf E_m\mathsf R_m
\]
is a fixed integer unitriangular matrix.  Therefore the symplectic reduced
transfer is
\begin{equation}\label{eq:motzkintransfer}
 \mathsf P_t^{\rm Mot}
 =\mathsf A_m^{-1}\mathsf E_m
   (\Lambda^m\widehat{\mathsf N}_t)\mathsf R_m.
\end{equation}
If the source path $\gamma$ has $r$ up-steps, every entry of the corresponding
column of the middle factor in \eqref{eq:motzkintransfer} is a signed sum of
at most $2^r$ ordinary $m\times m$ minors of $\widehat{\mathsf N}_t$; the
remaining conversion is the same fixed triangular straightening for every
time $t$.

In the orthogonal case the reduction is still sparser.  Choose one pivot
coordinate from every $\tau$-orbit occurring in each Hodge half: on a
two-element orbit use the chosen representative $I$ from
\eqref{eq:sparsehodge}, and on a fixed orbit use $I$ itself.  These pivot
coordinates read off the Hodge-basis coefficients directly.  If one step
sends the $-$ half to the $+$ half, then for a nonfixed source orbit its
reduced entries have the form
\begin{equation}\label{eq:hodgetwominors}
 \mathsf F_t[I,J]
 =\det(\widehat{\mathsf N}_t)_{I,J}
  -\sigma_J\det(\widehat{\mathsf N}_t)_{I,\tau(J)},
\end{equation}
with the evident one-minor specialization when $J=\tau(J)$.  The reverse
half-step has the same formula with the sign prescribed by the $+$ source
basis.  Hence every one-step Hodge entry is a sum or difference of at most
two ordinary $m\times m$ minors.  This is the direct arbitrary-$m$ analogue
of the one- and two-term $m=3$ bases in
\eqref{eq:m3Hminus}--\eqref{eq:m3Hplus}.

\subsubsection*{Updating the paths one step at a time}

We can also update a path directly.  The transfer first shifts the paired
coordinates cyclically, with signs and weights, then adds multiples of
individual coordinates to others.  These additions are called \emph{shears}.
To see this factorization, temporarily use the grouped basis
$(x_1,\ldots,x_m,y_1,\ldots,y_m)$ and let $J$ be the $m\times m$ forward
shift, $J_{i,i+1}=1$.  Put $e:=e_m$, $f:=e_1$, and
\begin{equation}\label{eq:motzkinrho-kappa}
 \rho_t:=r_t^{-1},\qquad
 \kappa_j(t):=c_j(t)\prod_{h=1}^{m-1}r_{t+h}
 \quad(1\le j\le m).
\end{equation}
Write $\boldsymbol\kappa_t=(\kappa_1(t),\ldots,\kappa_m(t))^T$ and define the
symmetric matrix supported on its last row and column (an arrowhead matrix)
\begin{equation}\label{eq:motzkinKt}
 K_t:=\boldsymbol\kappa_t e^T+e\boldsymbol\kappa_t^T
      -\kappa_m(t)ee^T.
\end{equation}

\begin{proposition}\label{prop:motzkinfactor}
On the generic chart of Theorem~\ref{thm:triangularraw}, the standardized
symplectic transfer of Corollary~\ref{cor:rawgeneralreflection} factors as
\begin{equation}\label{eq:motzkinNfactor}
 \mathsf N_t=\mathsf L(K_t)\mathsf Q_{\rho_t},\qquad
 \mathsf L(K):=\begin{bmatrix}I_m&0\\K&I_m\end{bmatrix},
\end{equation}
where
\begin{equation}\label{eq:motzkinQ}
 \mathsf Q_\rho:=
 \begin{bmatrix}
 J&ef^T\\
 -\rho ef^T&\rho J
 \end{bmatrix}.
\end{equation}
In particular, $\mathsf N_t$ has at most $4m-1$ nonzero entries in these
coordinates.  Moreover,
\begin{equation}\label{eq:motzkinshearfactor}
 \mathsf L(K_t)
 =\mathsf U_1(\kappa_1(t))\cdots
  \mathsf U_m(\kappa_m(t)),
\end{equation}
where the commuting elementary symplectic shears are
\begin{align}
 \mathsf U_j(z)&:=\mathsf L\bigl(z(E_{jm}+E_{mj})\bigr),
 &&1\le j<m,\label{eq:motzkinUj}\\
 \mathsf U_m(z)&:=\mathsf L(zE_{mm}).\label{eq:motzkinUm}
\end{align}
The cyclic factor is a symplectic similitude and the shears are symplectic:
\[
 \mathsf Q_\rho^TJ_1\mathsf Q_\rho=\rho J_1,
 \qquad
 \mathsf U_j(z)^TJ_1\mathsf U_j(z)=J_1.
\]
\end{proposition}

\begin{proof}
Substitute the explicit triangular block \eqref{eq:rawgeneralHref} into
$\mathsf S_{t+1}^{-1}M_t\mathsf S_t$.  The upper half is forced by the shift
companion.  The raw adjoint identities
\eqref{eq:rawgeneralouteridentity}--\eqref{eq:rawgeneraldualidentities}
reduce the lower half to
\begin{equation}\label{eq:motzkinNblocks}
 \mathsf N_t=
 \begin{bmatrix}
 J&ef^T\\[2pt]
 e\!\left(-\rho_tf^T+\displaystyle\sum_{j=1}^{m-1}
       \kappa_j(t)e_{j+1}^T\right)&
 \boldsymbol\kappa_t f^T+\rho_tJ
 \end{bmatrix}.
\end{equation}
Multiplying \eqref{eq:motzkinNfactor} gives exactly
\eqref{eq:motzkinNblocks}.  Since $K_t$ is the sum of the $m$ arrowhead
matrices in \eqref{eq:motzkinUj}--\eqref{eq:motzkinUm}, and lower unipotent
matrices of the form $\mathsf L(K)$ add their symmetric blocks, the shear
factorization follows.  The two displayed form identities are immediate
matrix multiplications.
\end{proof}

Conjugating by the fixed interleaving permutation of
Section~\ref{sec:sparsemiddlebasis} gives $\widehat{\mathsf N}_t$; below we
use the same symbols $\mathsf Q_\rho$ and $\mathsf U_j$ for these linear
maps written in the paired $x_i,y_i$ notation.  The factor
$\mathsf Q_\rho$ already acts combinatorially on the basis of
Theorem~\ref{thm:sparsemiddlebasis}.  For a Motzkin path $\gamma$, let
$u(\gamma)$ and $y(\gamma)$ denote the numbers of $U$ and $H_y$ steps and put
$h(\gamma):=m-2u(\gamma)$, the total number of horizontal steps.  Define the
\emph{promotion} $\operatorname{pr}(\gamma)$ as follows.
\begin{itemize}[leftmargin=2em]
\item If the first step is $H_x$, delete it, shift the remaining steps one
place to the left, and append $H_y$.
\item If the first step is $H_y$, do the same and append $H_x$.
\item If the first step is $U$, let its matching first-return $D$ occur at
position $b$.  Delete the initial $U$, shift left, change that $D$ into $U$,
and append a final $D$.
\end{itemize}
The first step cannot be $D$, and the result is again a two-colored Motzkin
path.

\begin{lemma}\label{lem:motzkinpromotion}
With the interleaved wedge convention of
Theorem~\ref{thm:sparsemiddlebasis},
\begin{equation}\label{eq:motzkinpromotion}
 (\Lambda^m\mathsf Q_\rho)\Phi_\gamma
 =q_\rho(\gamma)\Phi_{\operatorname{pr}(\gamma)},
\end{equation}
where
\begin{equation}\label{eq:motzkinpromotionscalar}
 q_\rho(\gamma)=
 \begin{cases}
 -\rho^{u(\gamma)+y(\gamma)},&\gamma_1=U,\\[2pt]
 (-1)^{h(\gamma)}\rho^{u(\gamma)+y(\gamma)+1},
     &\gamma_1=H_x,\\[2pt]
 (-1)^{h(\gamma)-1}\rho^{u(\gamma)+y(\gamma)-1},
     &\gamma_1=H_y.
 \end{cases}
\end{equation}
Thus the cyclic factor is a weighted permutation of the Catalan basis.
\end{lemma}

\begin{proof}
From \eqref{eq:motzkinQ},
\begin{align*}
 x_1&\longmapsto-\rho y_m,&
 y_1&\longmapsto x_m,\\
 x_i&\longmapsto x_{i-1},&
 y_i&\longmapsto\rho y_{i-1}\qquad(i>1).
\end{align*}
Consequently $\Omega_1\mapsto\rho\Omega_m$ and
$\Omega_i\mapsto\rho\Omega_{i-1}$ for $i>1$.  Every arc not incident with
position $1$ therefore shifts left, while an arc beginning at $1$ is rotated
to an arc ending at $m$ and reverses its orientation.  This is exactly the
three cases in the definition of $\operatorname{pr}$.  Counting the powers
of $\rho$ and restoring the interleaved exterior order gives
\eqref{eq:motzkinpromotionscalar}.
\end{proof}

It remains to propagate through the elementary shears.  Put
\[
 X_i:=x_i,\qquad Y_i:=y_i,\qquad
 d_{ab}:=\Omega_a-\Omega_b=-d_{ba}.
\]
A noncrossing Motzkin diagram is a product of singleton factors $X_i,Y_i$ and
noncrossing arc factors $d_{ab}$.  For $j<m$, the shear
$\mathsf U_j(z)$ acts only at $j$ and $m$:
\begin{equation}\label{eq:motzkinshearonV}
 X_j\mapsto X_j+zY_m,\qquad
 X_m\mapsto X_m+zY_j,
\end{equation}
while all $Y$'s are fixed.  Hence
\begin{equation}\label{eq:motzkinshearonOmega}
 \Omega_j\mapsto\Omega_j-zY_jY_m,
 \qquad
 \Omega_m\mapsto\Omega_m+zY_jY_m.
\end{equation}
Here and below juxtaposition denotes exterior product.  Moving the factors
incident with $j,m$ next to one another, applying
\eqref{eq:motzkinshearonV}--\eqref{eq:motzkinshearonOmega}, and then restoring
canonical order gives the local rules; representative nontrivial cases are
\begin{align}
 X_jX_m&\mapsto X_jX_m+z d_{jm}-z^2Y_jY_m,
 \label{eq:motzkinskeinXX}\\
 X_jd_{bm}&\mapsto X_jd_{bm}+z d_{bj}Y_m,
 \label{eq:motzkinskeinXa}\\
 d_{aj}X_m&\mapsto d_{aj}X_m+z d_{am}Y_j,
 \label{eq:motzkinskeinaX}\\
 d_{aj}d_{bm}&\mapsto d_{aj}d_{bm}+z d_{ba}Y_jY_m,
 \label{eq:motzkinskeinaa}\\
 d_{jm}&\mapsto d_{jm}-2zY_jY_m.
 \label{eq:motzkinskeinsame}
\end{align}
If the other endpoint of the arc at $j$ lies to its right, first reverse the
arc orientation using $d_{ab}=-d_{ba}$; thus the displayed rules cover both
orientations.  Factors not incident with $j,m$ are unchanged; if an affected endpoint is
already a $Y$ singleton, the possible correction wedges to zero.  The final
shear $\mathsf U_m(z)$ has the still simpler rule
$X_m\mapsto X_m+zY_m$ and fixes every arc factor.

A shear can create crossing arcs $(a,c)$ and $(b,d)$.  Replacing them by
the two noncrossing pairings gives the Pl\"ucker--Ptolemy \emph{skein relation}
\begin{equation}\label{eq:motzkinPtolemy}
 d_{ac}d_{bd}=d_{ab}d_{cd}+d_{ad}d_{bc},
 \qquad a<b<c<d.
\end{equation}
For the corresponding chord-diagram identity see
\cite[Sec.~8]{KimRhoades2023}.  Repeating the replacement, called
\emph{straightening}, terminates in noncrossing diagrams.  Restoring
the order of the singleton factors contributes a minus sign for each
interchange (the Koszul sign).

\begin{theorem}\label{thm:motzkinskeintransfer}
For generic symmetric reflection-compatible balanced $(m,m)$ data over a
field of characteristic different from $2$, one standardized step on the
Motzkin/Weyl module $W_m$ can be computed entirely within the two-colored
Motzkin basis as follows:
\begin{enumerate}[label=(\arabic*)]
\item apply the weighted promotion
\eqref{eq:motzkinpromotion} with $\rho=\rho_t$;
\item successively apply the commuting local shears
$\mathsf U_j(\kappa_j(t))$ using
\eqref{eq:motzkinshearonV}--\eqref{eq:motzkinskeinsame};
\item whenever arcs cross, resolve them locally by
\eqref{eq:motzkinPtolemy}, with the Koszul sign dictated by restoring the
canonical singleton order.
\end{enumerate}
The resulting linear combination of noncrossing colored partial matchings is
exactly the expansion of
$(\Lambda^m\widehat{\mathsf N}_t)\Phi_\gamma$ in the Motzkin basis.
Consequently the reduced transfer requires neither $m\times m$ minors nor the
global unitriangular inversion $\mathsf A_m^{-1}$ of
\eqref{eq:motzkintransfer}; it is generated by one weighted promotion, $m$
elementary local shears, and the universal two-term skein relation
\eqref{eq:motzkinPtolemy}.
\end{theorem}

\begin{proof}
Proposition~\ref{prop:motzkinfactor} writes the fundamental step as the stated
cyclic factor followed by the commuting shears.  Lemma~\ref{lem:motzkinpromotion}
computes the first factor exactly on every Motzkin basis vector.  For the
second factor, let $x_i^*,y_i^*$ be the dual coordinate covectors.  On the
exterior algebra the infinitesimal action of $\mathsf U_j(z)$, $j<m$, is
\[
 \mathcal E_j:=Y_m\wedge\iota_{x_j^*}
              +Y_j\wedge\iota_{x_m^*},
 \qquad
 \Lambda^m\mathsf U_j(z)
 =I+z\mathcal E_j+\frac{z^2}{2}\mathcal E_j^2,
\]
because $\mathcal E_j^3=0$.  This proves locality and gives
\eqref{eq:motzkinskeinXX}--\eqref{eq:motzkinskeinsame} directly.  The
identity \eqref{eq:motzkinPtolemy} follows by expanding both sides as
products of the commuting two-forms $\Omega_i$.

After each shear, ordinary Pl\"ucker straightening expresses every crossing
matching as a linear combination of noncrossing matchings.  These are
precisely the arc/singleton diagrams of two-colored Motzkin paths.  By
Proposition~\ref{prop:motzkinweyl} they are a basis of $W_m$ in every
characteristic different from $2$, so the straightened linear combination is
unique.  Each step is the exact exterior-algebra action
of the corresponding factor of $\mathsf N_t$; their composition is therefore
the required reduced transfer.
\end{proof}

\begin{corollary}
\label{cor:boundedheighttransfer}
Assume the hypotheses of Theorem~\ref{thm:motzkinskeintransfer} and
$\operatorname{char}K=p>2$.  In the quotient $W_m/R_{m,p}$, one standardized
step can be computed in the basis $\mathcal B_{m,p}$ of
Theorem~\ref{thm:boundedheightmotzkin} by the following local procedure:
\begin{enumerate}[label=(\arabic*)]
\item apply weighted promotion;
\item apply the elementary shears and ordinary Ptolemy straightening as in
Theorem~\ref{thm:motzkinskeintransfer};
\item whenever a resulting Motzkin path reaches height $p-1$, apply the
first-cut Steinberg straightening of
Theorem~\ref{thm:boundedheightmotzkin}, and repeat until every path has
height at most $p-2$.
\end{enumerate}
The last stage terminates because each Steinberg reduction strictly decreases
the vertical Dyck word.  The resulting transfer has exactly $D_p(m)$ states
and requires neither the full middle compound nor a global triangular
inversion.
\end{corollary}

\begin{remark}
The corollary gives a literal fixed-height strip for the modular state
dynamics: after every standardized step the state can be returned to
$0\le\operatorname{ht}\le p-2$ by local Steinberg straightening.  The bound
depends on the characteristic $p$ but not on the size of a finite ground
field.  Thus the modular ``band'' comes from a characteristic-$p$ local
relation, rather than from finiteness of the set of field values.
\end{remark}

\subsubsection*{Why a shorter local recurrence cannot work generically}

By \eqref{eq:local-recurrence-definition}, its coefficients use the same
rational rule in a window of bounded size as $n$ varies.  Consider matrices
that differ near the beginning but agree whenever both indices are large.
Once the window lies in this common tail, all the sequences obey the same
recurrence.  For a recurrence of order $r$, the columns of later values,
one entry per matrix, then span a space of dimension at most $r$.

We will obtain $D_p(m)$ independent columns by varying the leading blocks
to produce independent states, then choosing one common tail that
distinguishes them.  The first step is \emph{realization}, the construction
of actual matrix entries that give the prescribed transfers and starting
states.  The set of possible isotropic $m$-planes is called the
\emph{isotropic Grassmannian}.  The formula below describes those planes
that can be written as graphs of linear maps.

For the related interpretation of frieze reflection by projective duality see
\cite[Props.~4.4.4, 5.1.1, and~5.4.1]{MorierGenoudOvsienkoSchwartzTabachnikov2014}.

\begin{lemma}\label{lem:unitmatrixrealization}
Let $K$ have characteristic different from $2$, let $m\ge1$, and let
$\varepsilon\in\{1,-1\}$.  Suppose that the coefficients of a monic
order-$2m$ recurrence satisfy
\begin{equation}\label{eq:directunitcoeffs}
 c_0(t)=-\varepsilon,\qquad (1-\varepsilon)c_m(t)=0,\qquad
 c_{m+j}(t)=\varepsilon c_{m-j}(t+j)\quad(1\le j<m).
\end{equation}
Define $\alpha_k$ by \eqref{eq:rawcenteredalpha} and put
\begin{equation}\label{eq:directunitmatrix}
 a_{i,i+k}:=-\varepsilon\alpha_k(i-1)\quad(-m\le k\le m),
 \qquad a_{ij}:=0\quad(|j-i|>m),\qquad b_{ij}:=1.
\end{equation}
Then $A^T=\varepsilon A$, its lower extreme diagonal is $-1$, and its
upper extreme diagonal is $-\varepsilon$.  Its raw fundamental recurrence
is exactly the prescribed recurrence, and the extraction matrix $H_t$ in
\eqref{eq:rawgeneralH} has determinant $1$.

If the coefficients for $t\ge0$ are fixed, the leading block
$C:=A[1,\ldots,m;1,\ldots,m]$ may be varied freely subject to
$C^T=\varepsilon C$, while every entry outside that block remains fixed.
At raw time $0$, the standardized principal middle plane is
\begin{equation}\label{eq:directunitgraph}
 \left\{\begin{bmatrix}x\\\varepsilon Cx\end{bmatrix}:x\in K^m\right\}.
\end{equation}
Thus the initial plane ranges over an open chart of the appropriate
isotropic Grassmannian with an identical raw matrix tail.  For this
ordinary-determinant realization,
\begin{equation}\label{eq:directunitGamma}
 \Gamma_n=(-1)^{(m-1)n}\qquad(n\ge m).
\end{equation}
\end{lemma}

\begin{proof}
Equation~\eqref{eq:directunitcoeffs} gives
$\mathcal A^*=\varepsilon\mathcal A$ for
$\mathcal A=S^{-m}\mathcal L$.  In particular,
$\alpha_{-k}(x+k)=\varepsilon\alpha_k(x)$, which proves
$A^T=\varepsilon A$.  The two extreme entries follow from
$\alpha_m=1$ and $\alpha_{-m}=\varepsilon$.  Since $B$ is identically one,
the compatibility condition \eqref{eq:compat} holds at every zero of $A$,
and the generalized minors are ordinary determinants.

The near-edge block defining $U_i(n)$ in \eqref{eq:rawgeneralUi} is upper
Hessenberg with subdiagonal $-1$.  Set $U_i(i-1):=1$ and use zero for the
preceding initial continuants.  Expansion along its last column gives
\begin{equation}\label{eq:directunitcontinuant}
 U_i(n)=\sum_{k=1}^{2m}a_{n-k+1,n-m+1}U_i(n-k)
 \qquad(n\ge i),
\end{equation}
where terms preceding the initial continuant are zero.  The cofactor sign
$(-1)^{k-1}$ is canceled by the $k-1$ subdiagonal factors.  With
$n=t+2m$ and $r=2m-k$, formal adjoint symmetry gives
\[
 a_{t+r+1,t+m+1}
 =-\varepsilon\alpha_{m-r}(t+r)=c_r(t)
 \qquad(0\le r<2m).
\]
This proves the prescribed recurrence.  For $2m$ consecutive starting
indices, the initial evaluation matrix of the continuants is triangular
with diagonal entries $1$.  Moving that evaluation window forward by
$2m$ steps multiplies its determinant by
$\prod(-c_0)=\varepsilon^{2m}=1$.  Reversing both the starting-index
order and the time-column order gives exactly $H_t$, so $\det H_t=1$.

For the initial-plane assertion, take the $m$ continuants
$U_1,\ldots,U_m$.  On the finite left boundary used in this calculation,
their values at $-m,\ldots,-1$ are zero, and their first $m$ values form
a triangular matrix with diagonal entries $1$.  The continuant equation
is the column equation for $A$, hence also the row equation because
$A^T=\varepsilon A$.  Write a state as $(x,y)$ with the first and last
$m$ coordinates grouped.  The first $m$ row equations therefore read
\[
 Cx-\varepsilon\mathsf H_0y=0,
 \qquad
 A[1,\ldots,m;m+1,\ldots,2m]=-\varepsilon\mathsf H_0.
\]
Here $\mathsf H_0$ is the lower-triangular concomitant block in
\eqref{eq:rawgeneralHref}, with $r_t=1$.  Standardization by
$\mathsf S_0=\operatorname{diag}(I_m,\mathsf H_0^{-1})$ replaces $y$
by $\mathsf H_0y$, proving \eqref{eq:directunitgraph}.  These graph planes
are exactly the Lagrangian graph chart when $\varepsilon=1$ and one
maximal-isotropic graph chart when $\varepsilon=-1$.

Every prescribed coefficient with $t\ge0$ is read from column
$t+m+1\ge m+1$ in \eqref{eq:directunitcontinuant}.  Consequently changing
$C$ leaves that recurrence tail, its concomitant, and all raw matrix
entries outside the leading block unchanged.  Finally, each lower-edge
minor in \eqref{eq:rawgeneralGamma} is triangular with diagonal $-1$;
its order is $n-m+2r$.  Summing these orders for $1\le r<m$ gives
$(m-1)n$, proving \eqref{eq:directunitGamma}.
\end{proof}

We can therefore prescribe the shear parameters while varying the initial
plane independently.  Taking $\rho_t=1$ makes every transfer preserve
the form exactly.  We call this the \emph{unit-similitude} case.

\begin{proposition}\label{prop:modularrealization}
Let $K$ have characteristic different from $2$, and fix a finite time
interval $I$.  Prescribe parameters $\kappa_j(t)$, $1\le j\le m$, on a
sufficiently large finite enlargement of $I$.  There exist symmetric
reflection-compatible balanced two-layer data, with $B$ identically one,
whose standardized transfers satisfy
\[
 \rho_t=1,\qquad
 \mathsf N_t=\mathsf U_1(\kappa_1(t))\cdots
 \mathsf U_m(\kappa_m(t))\mathsf Q_1\qquad(t\in I).
\]
After adjoining a finite prefix before the prescribed window, the initial
Lagrangian plane may independently be prescribed on a nonempty open chart.
The construction is rational in the parameters and the plane coordinates.
Any finite collection of such initial planes can be realized with the same
raw tail.  In particular, the map to each finite unit-similitude
shift--shear parameter window is dominant.
\end{proposition}

\begin{proof}
Put $r_t=1$ and define
\begin{equation}\label{eq:unitrealizationcoeffs}
 c_0(t):=-1,\qquad c_j(t):=\kappa_j(t)\quad(1\le j\le m),\qquad
 c_{m+j}(t):=c_{m-j}(t+j)\quad(1\le j<m).
\end{equation}
Apply Lemma~\ref{lem:unitmatrixrealization} with $\varepsilon=1$.
Its extraction matrix is invertible, so the raw coefficients recovered
from the realizing matrices are precisely those in
\eqref{eq:unitrealizationcoeffs}.  Proposition~\ref{prop:motzkinfactor}
therefore gives the required standardized transfer.

Place the variable leading block before the entire prescribed parameter
window and fill the intervening finite interval identically in every
realization.  Transport through this fixed invertible interval takes the
graph chart \eqref{eq:directunitgraph} to a nonempty open Lagrangian chart
at the chosen initial time.  Inverse transport and graph coordinates are
rational on that chart.  Only the earlier leading block varies, which
proves the common-tail assertion as well as the claimed independent
initial-plane freedom.
\end{proof}

We next show that products of these transfers are sufficiently rich to
test every state.  We use Zariski closure, so a polynomial identity valid
on a set of matrices also holds on its closure.

\begin{proposition}
\label{prop:modulargeneration}
Over an algebraic closure of a field of characteristic different from $2$,
the Zariski-closed subgroup generated by
\[
 \mathsf N(\boldsymbol\kappa)
 :=\mathsf U_1(\kappa_1)\cdots\mathsf U_m(\kappa_m)\mathsf Q_1,
 \qquad \boldsymbol\kappa\in K^m,
\]
is $\operatorname{Sp}_{2m}$.  The same conclusion holds if
$\boldsymbol\kappa$ is restricted to any nonempty Zariski-open subset of
$K^m$, in particular to the realization chart of
Proposition~\ref{prop:modularrealization}.
\end{proposition}

\begin{proof}
Write $Q:=\mathsf Q_1$.  The full affine family contains $Q$ and
\[
 \mathsf N(ze_j)Q^{-1}=\mathsf U_j(z).
\]
For $j<m$, the latter is the root subgroup for $-e_j-e_m$; for $j=m$ it is
the root subgroup for $-2e_m$.  On the weight lattice the Weyl element of
$Q$ acts by
\[
 e_1\longmapsto-e_m,
 \qquad
 e_i\longmapsto e_{i-1}\quad(i>1).
\]
Conjugating $\mathsf U_m$ by powers of $Q$ therefore gives every long-root
subgroup $\pm2e_i$, while conjugating the $m-1$ subgroups
$-e_j-e_m$ gives every short-root subgroup $\pm e_i\pm e_j$.  These root
subgroups generate $\operatorname{Sp}_{2m}$.  Restricting the parameters to a
nonempty open set does not change the Zariski closure of the one-step family,
so it does not change the generated closed subgroup.
\end{proof}

One issue remains.  A proposed rational recurrence could have a zero
denominator whenever $B$ is identically one.  We need to vary both
layers while keeping the common tail and preserving the independence
of the selected output columns.

\begin{lemma}\label{lem:common-tail-perturbation}
Work over an algebraically closed field of characteristic different from
$2$, with fixed semibandwidth $m\ge1$ and reflection sign $\varepsilon$.
Suppose that $D$ ordinary-determinant specializations, with $B$ identically
one, share a southeast tail and that their values at $D$ selected tail
times form a nonsingular matrix.  Then this output determinant is nonzero
on a nonempty open subset of the generic compatible $D$-tuple family
with a common southeast tail.  The tuple can also be chosen so that any
specified finite collection of nonzero rational functions of the common
tail is defined and nonzero.
\end{lemma}

\begin{proof}
Only finitely many entries and times are involved.  Take a finite
denominator matrix $B=(b_{ij})_{1\le i,j\le N}$ containing the required
window, with all entries nonzero.  Compatibility with the forced zeros
outside the band is equivalent, above the diagonal, to
\begin{equation}\label{eq:compatibletailchart}
 b_{ij}=\frac{b_{i,j-1}b_{i+1,j}}{b_{i+1,j-1}}
 \qquad(j-i\ge m+2).
\end{equation}
Choose the upper entries with $0\le j-i\le m+1$ freely and compute
the others in increasing order of $j-i$.  Symmetry gives the lower entries.  In the
skew case, compatibility with the forced diagonal zeros of $A$ adds
\[
 b_{ii}b_{i+1,i+1}=b_{i,i+1}^{\,2}.
\]
Choose $b_{NN}$ and the upper entries with $1\le j-i\le m+1$
freely, then determine the diagonal backwards.  These are torus
parametrizations of the generic compatible denominator charts.

To make $D$ arrays agree for both indices at least $L$, share the free
parameters in that southeast subarray and, in the skew case, the terminal
diagonal parameter.  Earlier parameters vary independently in each copy.
Equation~\eqref{eq:compatibletailchart} then gives a common southeast
tail.  The permitted upper-band entries of $A$ are independent parameters,
with the diagonal omitted in the skew case.  Those with both indices at
least $L$ are also shared, and the earlier entries vary independently;
no additional zeros are imposed on the generic chart.  These finite
charts extend to coherent bi-infinite arrays by freely selecting the
remaining band parameters and applying the same recursions in increasing
offset; in the skew case the diagonal propagates in both directions from
one nonzero value.  The resulting common-tail parameter space
is irreducible and projects dominantly onto each single-array chart and
onto the common-tail chart.

The ordinary witness may first be perturbed within $B\equiv1$, retaining
a common tail and a nonzero output determinant, to a regular chart for
the finite strip.  Every required ordinary contiguous minor inside the
strip is a nonzero polynomial except the odd principal minors of a skew
matrix.  Indeed, a shifted block can be made triangular using its offset
diagonal, an unshifted symmetric block can be made diagonal, and an even
skew principal block can be made a direct sum of nonsingular
$2\times2$ skew blocks.  These finitely many nonvanishing conditions
therefore hold simultaneously on a nonempty open set.  The odd skew
principal entries are set to zero by reflection; the other entries can
be advanced using \eqref{eq:octminus} with nonzero denominators of the
same offset and parity.  To check the skipped central identities, put
\[
 E_r(i):=\Delta_{i,i}^{(2r)},\qquad
 F_r(i):=\Delta_{i,i+1}^{(2r)},\qquad
 G_r(i):=\Delta_{i,i+1}^{(2r+1)}.
\]
The denominator compatibility gives $E_1(i)E_1(i+1)=F_1(i)^2$.
For $r\ge2$, the remaining updates give
\[
 E_r(i)=\frac{G_{r-1}(i)^2}{E_{r-1}(i+1)},\qquad
 F_r(i)=\frac{G_{r-1}(i)G_{r-1}(i+1)}{F_{r-1}(i+1)}.
\]
Hence $E_r(i)E_r(i+1)=F_r(i)^2$ by induction.  This is precisely the
zero numerator required at the skipped odd central entry.  Thus the
assigned zeros satisfy every central octahedron identity, and the
output determinant has a regular, nonzero specialization on the
ordinary locus.  The forced exterior identities also have zero
numerators.  This argument uses the finite strip and does not require
literal division at those exterior zeros.

It follows that the output determinant is a nonzero rational function
on the irreducible common-tail parameter space.  Its nonvanishing locus
intersects the domains and nonvanishing loci of the specified nonzero
tail functions, since all are dense open subsets.  This also covers
coefficient rules that have poles, or vanish, on the entire normalized
ordinary specialization used for the initial witness.
\end{proof}

\begin{theorem}\label{thm:oddcharsharp}
Let the generic coefficient field have odd characteristic $p$, and work on
the symmetric reflection-compatible balanced $(m,m)$ family.  Then the
generic fixed-window local recurrence order of the principal determinant
sequence is exactly
\[
 \operatorname{ord}_{\mathrm{loc}}(D_n)=D_p(m).
\]
Equivalently, after scalar extension to an algebraic closure, no nonzero
fixed-window local relation of order smaller than $D_p(m)$ holds identically
on the generic symmetric two-layer family.
\end{theorem}

\begin{proof}
Theorem~\ref{thm:oddcharreflection} gives the upper bound.  Work over the
algebraic closure and put
\[
 V:=W_m/R_{m,p},\qquad D:=\dim V=D_p(m).
\]
By Remark~\ref{rem:foullequotient}, $V\simeq L_m(\omega_m)$ is a simple
$\operatorname{Sp}_{2m}$-module.  The all-$H_x$ Pl\"ucker state $v_+$
survives in $V$.  The Lagrangian graph chart in
Lemma~\ref{lem:unitmatrixrealization} is dense in its isotropic
Grassmannian, so its Pl\"ucker images span $V$: their span contains the
span of the group orbit of $v_+$, which is all of $V$.  Consequently
$D$ choices of the leading symmetric block give independent actual
states at one common cut, with every raw tail entry identical.

Let $\ell$ be the all-$x$ principal observable.  Simplicity of $V^*$ and
Proposition~\ref{prop:modulargeneration} imply that
\[
 \operatorname{span}\{\ell P:P\text{ is a finite product of the
 unit-similitude transfers}\}=V^*.
\]
These products are physically realized by
Proposition~\ref{prop:modularrealization}.  A single common tail with
$D$ independent observation rows can be built successively.  If $P$ is
the product already accumulated and the rows chosen so far span a
proper subspace, append a finite product $Q$ for which $\ell QP$
lies outside that subspace.  Such a product exists because right
multiplication by $P$ is invertible.  Repeating this gives selected
observation times whose rows form a basis of $V^*$.

Suppose now that a generic fixed-window local relation of order $r<D$
exists, and let $R$ be its locality radius.  Insert a sufficiently long
common invertible interval before choosing the observation tail, so that
all coefficient windows from an initial $r$-term output window through
the last selected observation lie beyond the varying leading blocks and
the recurrence is asserted to hold at every needed index.
This interval preserves independence of the $D$ incoming states.  The
matrix of standardized outputs at the selected times is then
\[
 Y=(\ell_b(v_a))_{1\le a,b\le D},
\]
and is nonsingular.  Equation~\eqref{eq:directunitGamma} shows directly
that the corresponding ordinary determinant output matrix is also
nonsingular.

Apply Lemma~\ref{lem:common-tail-perturbation} to this finite witness.
We may perturb both the prefixes and their common tail in the full
compatible two-layer family so that the output determinant remains
nonzero, every coefficient of the hypothetical relation is defined at
the finitely many needed times, and its last nonzero coefficient does
not vanish.  Thus no specialization of that rational rule at $B=1$
or at fixed extreme diagonals is being assumed.

For these perturbed arrays let $y_n\in K^D$ collect the $D$ principal
determinant values.  Their raw coefficient windows agree, so after
normalizing its last coefficient the same order-$r$ scalar relation
holds for all $D$ arrays.  Every subsequent $y_n$ lies in the span of
$r$ consecutive initial columns.  The selected $D$ columns therefore
have rank at most $r$, contradicting their nonsingularity.  This proves
the lower bound.

More generally, whenever standardized outputs are used after the
perturbation, \eqref{eq:rawgeneralGammaratio} shows that their factors
$\Gamma_n$ have common successive ratios on the identical raw tails.
The standardized and raw output matrices consequently differ by
nonzero row and column scalings, preserving the same rank argument.
\end{proof}

For a constant transfer $T$, the rows $\ell,\ell T,\ell T^2,\ldots$
give successive outputs from the same initial state.  Stacking these
rows gives an \emph{observability matrix}.  If they span the dual
space, the outputs determine the state, and we call $\ell$ a
\emph{cyclic} observable.

\begin{example}
\label{ex:char3m4sharp}
For $p=3$ and $m=4$, the bounded-height quotient has dimension $41$.  The
constant unit-similitude specialization
\[
 \rho=1,
 \qquad
 (\kappa_1,\kappa_2,\kappa_3,\kappa_4)=(1,1,0,0)
\]
lies in the open raw chart $\kappa_1\ne0$.  Let $T$ be the quotient transfer
of Corollary~\ref{cor:boundedheighttransfer}, with its $41$ bounded-height
Motzkin basis vectors ordered lexicographically by $H_x<H_y<U<D$.
For the all-$x$ observable $\ell$, the observability matrix
\[
 \begin{bmatrix}
 \ell\\ \ell T\\ \ell T^2\\ \vdots\\ \ell T^{40}
 \end{bmatrix}
\]
has determinant $2\in\mathbb F_3$.  Thus the quotient is already cyclic for
one constant transfer in the interior chart.
\end{example}

\subsubsection*{An example over the field of five elements}

A nonempty open set over an algebraic closure need not contain a point
over the prime field.  Here we exhibit a matrix over $\mathbb F_5$ for
which the state vectors and the observation rows both attain the full
rank $42$.

\begin{example}
\label{ex:f5m4matrixsharp}
Work over $\mathbb F_5$, put $m=4$, and take the denominator layer to be
constant,
\[
 B_{ij}=1\qquad(i,j\in\mathbb Z).
\]
Define a symmetric semibandwidth-four first layer $A=(a_{ij})$ by
\[
 a_{i,i}=-1,
 \qquad
 a_{i,i+1}=a_{i,i+4}=(-1)^{i+1},
 \qquad
 a_{i,i+2}=1,
 \qquad
 a_{i,i+3}=-1,
\]
with $a_{j,i}=a_{i,j}$ and $a_{ij}=0$ for $|i-j|>4$.
Thus the five upper diagonals, listed by the parity of their left endpoint,
are
\[
\begin{array}{c|ccccc}
 &0&1&2&3&4\\
\hline
 i\equiv0\pmod2&4&4&1&4&4\\
 i\equiv1\pmod2&4&1&1&4&1
\end{array}
\qquad(\bmod 5).
\]
By Theorem~\ref{thm:classical}, every generalized Dodgson block with this
all-ones denominator layer is the corresponding ordinary determinant, so the
example is a genuine matrix specialization of the two-layer construction.

Applying the raw extraction formula \eqref{eq:rawgeneralc} gives the
period-two order-eight fundamental coefficients
\begin{equation}\label{eq:f5m4rawcoeffs}
 (c_0,\ldots,c_7)=
 \begin{cases}
 (4,1,1,4,1,4,1,4),&t\equiv0\pmod2,\\
 (4,1,4,1,4,1,4,4),&t\equiv1\pmod2.
 \end{cases}
\end{equation}
The standardized reflection parameters are
\begin{equation}\label{eq:f5m4standardized}
 \rho_t=4,
 \qquad
 \boldsymbol\kappa_t=
 \begin{cases}
 (4,4,1,4),&t\equiv0\pmod2,\\
 (4,1,4,1),&t\equiv1\pmod2.
 \end{cases}
\end{equation}
Let $N_0,N_1$ be the corresponding standardized one-step transfers, extend
them by $N_{t+2}=N_t$, and put $P_0=I$, $P_t=N_{t-1}\cdots N_0$.  Let
$v_+=x_1\wedge x_2\wedge x_3\wedge x_4$ and let $\ell$ be the matching
all-$x$ Pl\"ucker coordinate.  In the standard $70$-coordinate basis of
$\Lambda^4\mathbb F_5^8$, exact arithmetic gives
\[
 \operatorname{rank}\{(\Lambda^4P_t)v_+:0\le t<42\}=42,
 \qquad
 \operatorname{rank}\{\ell\Lambda^4P_t:0\le t<42\}=42.
\]
Use lexicographic order on the $4$-subsets of
$(x_1,x_2,x_3,x_4,y_1,y_2,y_3,y_4)$, and write the state
and observation vectors as rows in increasing $t$.  In each resulting
$42\times70$ matrix, scan columns from left to right and retain a column
exactly when it is independent of the previously retained columns.
The resulting $42\times42$ minors,
with rows and columns in their original order, have determinants $4$ and $3$,
respectively, in $\mathbb F_5$.  Since
$m=4<2p-2=8$, the symmetric middle Weyl module has its characteristic-zero
dimension
\[
 D_5(4)=C_5=42.
\]
Thus both the canonical state and the principal observable are cyclic for
this period-two matrix-level cocycle over the prime field itself.  In
particular, the full nonautonomous structural rank is realized without any
scalar extension.
\end{example}

\begin{remark}
\label{rem:f5m4regularity}
The initial denominator layer in Example~\ref{ex:f5m4matrixsharp} is everywhere
nonzero, but some higher ordinary contiguous determinants of $A$ vanish.
This is not merely an unfortunate arithmetic specialization:
Proposition~\ref{prop:forcedrawzero} shows that literal nonvanishing of every
raw denominator is impossible for every sufficiently large banded block over
\emph{any} field.  The example is nevertheless valid under the regularization
convention of Section~\ref{sec:generalized}, and the extracted raw reflection
chart \eqref{eq:f5m4rawcoeffs}--\eqref{eq:f5m4standardized} is nondegenerate.
The meaningful finite-field question is therefore nonvanishing inside the
finite T-system strip after the forced off-band zero region has been removed.
\end{remark}

\subsubsection*{The least local order for skew-symmetric data}

For skew-symmetric data the odd terms vanish, so we observe the state
every two steps.  Each pair of steps preserves a Hodge half.  Even in odd
characteristic, this half has no proper nonzero subspace invariant under
the full special orthogonal group, the form-preserving matrices of
determinant one.  We will show that the available two-step transfers
already force us to use its full dimension.

\begin{proposition}
\label{prop:oddhodgeirreducible}
Let $K$ be algebraically closed of characteristic different from $2$, and let
$V$ be the natural split $2m$-dimensional orthogonal module.  The two middle
Hodge summands
\[
 \Lambda^mV=\Lambda^m_+V\oplus\Lambda^m_-V
\]
are simple $\operatorname{SO}(V)$-modules, each of dimension
\[
 D_{\mathrm O}(m)=\frac12\binom{2m}{m}.
\]
For $m\ge4$ their highest weights are $2\lambda_{m-1}$ and $2\lambda_m$,
respectively.  Thus, unlike the symplectic primitive module, neither Hodge
half develops an odd-characteristic modular radical.
\end{proposition}

\begin{proof}
For $m\ge4$ this is the standard type-$D_m$ middle-exterior-power
decomposition
\[
 \Lambda^mV\simeq V(2\lambda_{m-1})\oplus V(2\lambda_m)
\]
in odd characteristic; see \cite[Sec.~2.7]{Liebeck2026Exterior}.  The two
summands are interchanged by the graph automorphism.  The cases $m=1$ and
$m=2$ are immediate, while $m=3$ follows from
$D_3\simeq A_3$: the two ten-dimensional halves are the symmetric squares of
the natural four-dimensional module and its dual, which are simple in
characteristic different from $2$.  The dimension statement is
\eqref{eq:Hodgesplit}.
\end{proof}

\begin{proposition}
\label{prop:orthogonalshiftshear}
Assume skew-symmetric reflection-compatible balanced data and restrict to the
unit-similitude chart $r_t=1$.  Then
\begin{equation}\label{eq:orthogonalrawcoeffs}
 c_0(t)=1,\qquad c_m(t)=0,\qquad
 c_{m+j}(t)=-c_{m-j}(t+j)\quad(1\le j<m).
\end{equation}
Put
\[
 \kappa_j(t):=c_j(t),\qquad 1\le j<m,
\]
and in the grouped basis $(x_1,\ldots,x_m,y_1,\ldots,y_m)$ set
\[
 J_{\mathrm O}:=\begin{bmatrix}0&I_m\\ I_m&0\end{bmatrix},
 \qquad e:=e_m,\qquad f:=e_1,
\]
\[
 \mathsf Q_{\mathrm O}:=
 \begin{bmatrix}J&ef^T\\ ef^T&J\end{bmatrix},
 \qquad
 K_t:=\sum_{j=1}^{m-1}\kappa_j(t)(E_{mj}-E_{jm}),
\]
where $J_{i,i+1}=1$.  Then the standardized one-step transfer is
\begin{equation}\label{eq:orthogonalshiftshear}
 \mathsf N_t=\mathsf L(K_t)\mathsf Q_{\mathrm O},
 \qquad
 \mathsf L(K):=\begin{bmatrix}I_m&0\\ K&I_m\end{bmatrix},
\end{equation}
and
\[
 \mathsf L(K_t)=\prod_{j=1}^{m-1}\mathsf V_j(\kappa_j(t)),
 \qquad
 \mathsf V_j(z):=
 \mathsf L\bigl(z(E_{mj}-E_{jm})\bigr).
\]
Every factor $\mathsf V_j(z)$ is orthogonal, while
\[
 \mathsf Q_{\mathrm O}^TJ_{\mathrm O}\mathsf Q_{\mathrm O}=J_{\mathrm O},
 \qquad
 \det\mathsf Q_{\mathrm O}=-1.
\]
Hence one step exchanges the two Hodge halves and every two-step product
preserves each half.
\end{proposition}

\begin{proof}
With $\varepsilon=-1$ and $r_t=1$, the outer, central, and dual identities
\eqref{eq:rawgeneralouteridentity}--\eqref{eq:rawgeneralcentralidentity}
give \eqref{eq:orthogonalrawcoeffs}.  Substitute these identities and the
triangular block \eqref{eq:rawgeneralHref} into
$\mathsf S_{t+1}^{-1}M_t\mathsf S_t$.  The same block multiplication as in
Proposition~\ref{prop:motzkinfactor}, with the signs dictated by
$J_{-1}$, gives \eqref{eq:orthogonalshiftshear}.  Since $K_t^T=-K_t$,
$\mathsf L(K_t)$ preserves $J_{\mathrm O}$, and the displayed factorization
into the commuting arrowhead root shears is immediate.  Direct multiplication
shows that $\mathsf Q_{\mathrm O}$ is orthogonal and has determinant $-1$.
The Hodge-exchange assertion is also the unit-similitude specialization of
Corollary~\ref{cor:rawgeneralreflection}.
\end{proof}

\begin{proposition}\label{prop:orthogonalrealizationgeneration}
Over an algebraic closure of a field of characteristic different from $2$,
consider the one-step family
\[
 \mathsf N(\boldsymbol\kappa)
 =\mathsf V_1(\kappa_1)\cdots
  \mathsf V_{m-1}(\kappa_{m-1})\mathsf Q_{\mathrm O}.
\]
If $m\ge2$, its generated Zariski-closed group is
$\operatorname{O}_{2m}$, and finite even-length products are
Zariski-dense in $\operatorname{SO}_{2m}$.  For $m=1$, the generated
group is $\{I_2,\mathsf Q_{\mathrm O}\}$ and every even product is $I_2$.

For every $m\ge1$, prescribed finite parameter windows are realized by
skew-symmetric balanced two-layer data with $B$ identically one.  After
adjoining a finite prefix before the prescribed window, the initial
maximal-isotropic plane may independently be prescribed on a nonempty
open chart.  The construction is rational, and finitely many such planes
may be realized with one identical raw tail.
\end{proposition}

\begin{proof}
First assume $m\ge2$ and write $Q:=\mathsf Q_{\mathrm O}$.  The family
contains $Q$, and
\[
 \mathsf N(ze_j)Q^{-1}=\mathsf V_j(z),\qquad j<m.
\]
These are the root subgroups for $-e_j-e_m$.  The Weyl action of $Q$ is
\[
 e_1\longmapsto-e_m,\qquad e_i\longmapsto e_{i-1}\quad(i>1).
\]
Conjugating the displayed root subgroups by powers of $Q$ gives every
root subgroup $\pm e_i\pm e_j$ of type $D_m$.  They generate
$\operatorname{SO}_{2m}$.  Moreover $Q^{2m}=I$, so
$\mathsf V_j(z)=\mathsf N(ze_j)Q^{2m-1}$ is an even-length product.
Its conjugates by powers of $Q$ are likewise even-length products.
Thus finite even products generate a dense subgroup of
$\operatorname{SO}_{2m}$, and every even product lies in that group.
Since $\det Q=-1$, the full generated closed group is
$\operatorname{O}_{2m}$.  For $m=2,3$ this is the same root calculation
under $D_2=A_1\times A_1$ and $D_3=A_3$.  When $m=1$, there are no
shear parameters and $Q=\left[\begin{smallmatrix}0&1\\1&0\end{smallmatrix}\right]$,
which proves the stated exception.

For realization, put
\[
 c_0(t):=1,\qquad c_j(t):=\kappa_j(t)\ (1\le j<m),\qquad
 c_m(t):=0,\qquad c_{m+j}(t):=-c_{m-j}(t+j).
\]
Lemma~\ref{lem:unitmatrixrealization}, with $\varepsilon=-1$, gives
genuine skew-symmetric matrices whose near-edge determinants recover
exactly these coefficients.  Their standardized initial plane is
$\{(x,-Cx):x\in K^m\}$ with $C$ arbitrary skew-symmetric.  This is
the open graph chart in one component of the maximal-isotropic
Grassmannian.  Only the leading block changes with $C$.
Proposition~\ref{prop:orthogonalshiftshear} gives the prescribed
transfers.  Translating the free block before the prescribed window
and transporting through a fixed intervening interval gives the desired
chart at its initial cut, rationally and with all later raw entries
identical, exactly as in Proposition~\ref{prop:modularrealization}.
\end{proof}

\begin{theorem}\label{thm:oddcharskewsharp}
Let the generic coefficient field have characteristic different from $2$, and
work on the skew-symmetric reflection-compatible balanced $(m,m)$ family.
For the even subsequence $E_r:=D_{2r}$, the generic fixed-window local
recurrence order is exactly
\begin{equation}\label{eq:skewgenericsharp}
 \operatorname{ord}_{\mathrm{loc}}(E_r)
 =D_{\mathrm O}(m)
 =\frac12\binom{2m}{m}.
\end{equation}
Equivalently, the generic recurrence for the full sequence using only even
shifts has minimal total shift width $\binom{2m}{m}$.
\end{theorem}

\begin{proof}
The upper bound is Theorem~\ref{thm:nonautreflection}.  If $m=1$, it
is $1$, and an order-zero relation is impossible because the even
determinant sequence is generically nonzero.  For example, the ordinary
skew tridiagonal matrix with upper diagonal $1$ and lower diagonal $-1$
has $D_{2r}=1$ for every $r$.  This handles $m=1$ without a
group-generation assertion.

Assume $m\ge2$ and work over the algebraic closure.  Fix the Hodge half
$H$ containing the all-$x$ Pl\"ucker state at an even cut.  By
Proposition~\ref{prop:oddhodgeirreducible}, $H$ and $H^*$ are simple
$\operatorname{SO}_{2m}$-modules, of dimension $D_{\mathrm O}(m)$.
The graph chart furnished by
Proposition~\ref{prop:orthogonalrealizationgeneration} is dense in the
corresponding maximal-isotropic component.  Its actual Pl\"ucker states
therefore span $H$, and independent choices are realized by leading
skew blocks with identical raw tails.

Finite even-length products of the unit transfers are Zariski-dense in
$\operatorname{SO}_{2m}$ by the same proposition.  Thus the principal
observable has a spanning orbit in $H^*$.  Successively append finite
even-length products to obtain one common tail with
$D_{\mathrm O}(m)$ independent observation rows at even times.  A common
even-length initial interval may be inserted to place all coefficient
windows beyond the variable prefixes and all observations beyond the
recurrence's eventual starting index, while preserving the independence
of their states.  This produces a nonsingular square matrix of even
outputs.  By \eqref{eq:directunitGamma}, its ordinary raw determinant
values already equal its standardized values at these even times.

If a smaller generic fixed-window local recurrence existed, apply
Lemma~\ref{lem:common-tail-perturbation} to this finite output witness.
Choose a generic compatible tuple with the same raw tail, preserving
the nonzero output determinant and avoiding all coefficient poles and
zeros of the last coefficient at the needed times.  The same scalar
recurrence would then act on every row of the output matrix.  As in
Theorem~\ref{thm:oddcharsharp}, its order bounds the rank of all later
output columns, contradicting the full rank
$D_{\mathrm O}(m)$.  Hence the upper bound is exact.
\end{proof}

\begin{example}
\label{ex:char3m3skewsharp}
Over $\mathbb F_3$, let $m=3$ and alternate the one-step parameters
\[
 (\kappa_1,\kappa_2)=(1,0),(0,1),(1,0),(0,1),\ldots .
\]
Put $T:=\Lambda^3(\mathsf N(0,1)\mathsf N(1,0))$, with $\mathsf N$ as in
Proposition~\ref{prop:orthogonalrealizationgeneration}.  For the all-$x$
principal observable $\ell$, the ten rows $\ell T^r$, $0\le r<10$, have
rank $10$, which equals
\[
 D_{\mathrm O}(3)=\frac12\binom63=10.
\]
Order the exterior coordinates lexicographically by the $3$-subsets of
$(x_1,x_2,x_3,y_1,y_2,y_3)$, numbered from $1$ to $20$.  The minor on
columns $1,2,3,5,8,9,10,14,15,17$, with rows in increasing $r$, has
determinant $1\in\mathbb F_3$.  Thus the
first nontrivial odd-characteristic skew test already realizes the full Hodge
rank over the prime field.
\end{example}

\begin{remark}\label{rem:motzkinweb}
The Motzkin states now have an exact local dynamics: promotion rotates the
noncrossing matching, each elementary shear modifies only the two paired
positions $j,m$, and the only nonlocal-looking event---an arc crossing---is
removed by the universal Ptolemy skein relation.  There is, however, an
important distinction between a planar model for the \emph{fundamental}
$2m$-dimensional transfer and a planar model whose boundary states are already
the $C_{m+1}$ Motzkin states.  The former is supplied by the recent type-$C$
network theory of Izosimov \cite{Izosimov2025Networks}; the latter remains a
more restrictive problem.
\end{remark}

\section{Applications to narrow bands and low-rank blocks}
\label{sec:selected-applications}

We first compute the recurrence coefficients for matrices with three or
five diagonals.  The pentadiagonal case shows how a symmetry can reduce
the order from six to five, even for certain permanents.  We then ask
how a dense matrix can produce a narrow band under condensation and how
to compute the entries that survive.

\subsection{Variable tridiagonal data}

Index each diagonal by the smaller of the row and column indices.
Thus $a_0[k]:=a_{kk}$, $a_1[k]:=a_{k,k+1}$ and $a_{-1}[k]:=a_{k+1,k}$,
and similarly for $B$.  When all entries of $B$ are one, the last two
terms in parentheses below cancel, giving the usual tridiagonal
determinant recurrence.

\begin{theorem}\label{thm:variabletri}
Let $\mathcal D_k$ be the Dodgson determinant of a tridiagonal block with
position-dependent diagonals $a_{-1}[k],a_0[k],a_1[k]$ and denominator layer
$b_{-1}[k],b_0[k],b_1[k]$.  Assuming all displayed denominators are nonzero,
\begin{align}\label{eq:DdetTB}
\mathcal D_k={}&\left(
\frac{a_0[k]}{b_0[k-1]}
-\frac{a_{-1}[k-1]a_1[k-1]}{b_0[k-1]a_0[k-1]}
+\frac{b_0[k-2]a_{-1}[k-1]a_1[k-1]}
 {b_{-1}[k-2]b_1[k-2]a_0[k-1]}
\right)\mathcal D_{k-1}\\
&-\frac{a_{-1}[k-1]a_1[k-1]}
 {b_{-1}[k-2]b_1[k-2]}\mathcal D_{k-2}.
\end{align}
\end{theorem}

\begin{proof}
Write the generalized Desnanot--Jacobi identity for two consecutive
tridiagonal descendants.  The two one-sided descendants contain only a
single active off-diagonal and can be eliminated explicitly.  After
substitution and cancellation, the coefficient of $\mathcal D_{k-1}$ is the
parenthesized expression in \eqref{eq:DdetTB}, and the remaining product gives
the coefficient of $\mathcal D_{k-2}$.
\end{proof}

\subsection{Pentadiagonal transfers}\label{sec:rawpenta}

Here $m_1=m_2=2$.  Each solution of the fundamental recurrence is
advanced by keeping four consecutive values.  Place two such columns
side by side.  Their six $2\times2$ minors form the state we use for
the determinant.  For symmetric data one linear relation among these
minors allows us to keep just five of them.

For integers $i$ and $t$, put
\begin{equation}\label{eq:rawUi}
 U_i(t):=\Delta_{i,i-1}^{(t-i+1)}.
\end{equation}
By \eqref{eq:rawgeneralrec}, these sequences satisfy the common raw recurrence
\begin{equation}\label{eq:rawfundrec}
 U_i(t+4)=c_3(t)U_i(t+3)+c_2(t)U_i(t+2)
          +c_1(t)U_i(t+1)+c_0(t)U_i(t).
\end{equation}
For $0\le h\le3$ and $0\le r\le4$, define
\begin{equation}\label{eq:rawUhr}
 U_{h,r}(t):=\Delta_{t-h,t-h-1}^{(h+r+1)},
\end{equation}
and set
\begin{equation}\label{eq:rawH}
 H_t:=\bigl(U_{h,3-r}(t)\bigr)_{0\le h,r\le3},
 \qquad v_t:=\bigl(U_{h,4}(t)\bigr)_{0\le h\le3}^{T}.
\end{equation}
The extraction \eqref{eq:rawgeneralc} specializes to
\begin{equation}\label{eq:rawc}
 \begin{bmatrix}c_3(t)\\c_2(t)\\c_1(t)\\c_0(t)\end{bmatrix}
 =H_t^{-1}v_t.
\end{equation}
Only generalized minors of order at most eight are required.
The companion matrix $M_t$ advances a column of four consecutive values.
Its exterior square $K_t$ advances the six minors, with $ij$ denoting
the pair of rows $i,j$ in zero-based numbering.  In the order
$(01,02,03,12,13,23)$ the two matrices are
\begin{equation}\label{eq:rawM}
 M_t:=\begin{bmatrix}
 0&1&0&0\\0&0&1&0\\0&0&0&1\\
 c_0(t)&c_1(t)&c_2(t)&c_3(t)
 \end{bmatrix},
\end{equation}
\begin{equation}\label{eq:rawK}
 K_t:=\Lambda^2M_t=
 \begin{bmatrix}
 0&0&0&1&0&0\\
 0&0&0&0&1&0\\
 -c_0&0&0&c_2&c_3&0\\
 0&0&0&0&0&1\\
 0&-c_0&0&-c_1&0&c_3\\
 0&0&-c_0&0&-c_1&-c_2
 \end{bmatrix},
\end{equation}
where $c_j=c_j(t)$ in the latter display.

To obtain a scalar recurrence, read the first minor at seven consecutive
times.  The seven rows that give these values from the same six initial
coordinates must be linearly dependent.  With $\ell:=(1,0,0,0,0,0)$,
these rows are
\begin{equation}\label{eq:rawrows}
 \mathcal R_0(n):=\ell,\qquad
 \mathcal R_r(n):=\ell K_{n+r-1}\cdots K_n
 \quad(1\le r\le6).
\end{equation}
If $\mathcal O_n$ has these rows, define
\begin{equation}\label{eq:rawQ}
 Q_j(n):=(-1)^j\det\mathcal O_n^{\widehat j},\qquad0\le j\le6,
\end{equation}
where the hat means deletion of the indicated row, numbered from zero.
These signed minors give a nontrivial dependence when
$\mathcal O_n$ has rank six.  At lower rank they all vanish.
To recover $D_n$ from the first minor, we need the boundary factor
of Lemma~\ref{lem:rawgeneralcas}, here given by
\begin{equation}\label{eq:rawL}
 L_n:=\Delta_{2,0}^{(n)},
\end{equation}
and the first minor is
\begin{equation}\label{eq:rawcas}
 L_nD_n=\Delta_{1,0}^{(n)}\Delta_{2,1}^{(n)}
       -\Delta_{2,1}^{(n-1)}\Delta_{1,0}^{(n+1)}.
\end{equation}

\begin{theorem}\label{thm:rawpenta}
For generic coherent position-dependent pentadiagonal two-layer data,
\begin{equation}\label{eq:rawpenta6}
 \sum_{j=0}^{6}Q_j(n)L_{n+j}D_{n+j}=0.
\end{equation}
Equivalently,
\begin{equation}\label{eq:rawpenta6local}
 \sum_{j=0}^{6}\widehat Q_j(n)D_{n+j}=0,
 \qquad\widehat Q_j(n):=Q_j(n)\frac{L_{n+j}}{L_n}.
\end{equation}
Writing $a_{-2}[r]:=a_{r+2,r}$ and $b_{-2}[r]:=b_{r+2,r}$, the local
boundary conversion is
\begin{equation}\label{eq:rawLratio}
 \frac{L_{n+j}}{L_n}
 =\frac{\displaystyle\prod_{r=n}^{n+j-1}a_{-2}[r]}
        {\displaystyle\prod_{r=n-1}^{n+j-2}b_{-2}[r]}
 \qquad(1\le j\le6),
\end{equation}
with value $1$ for $j=0$.  Thus every coefficient is rational in a fixed
finite window of the original two layers.
\end{theorem}

\begin{proof}
This is the $p=q=2$ realization of Theorem~\ref{thm:rawgeneral}.
The extraction system is \eqref{eq:rawgeneralc}; the signed maximal minors
in \eqref{eq:rawQ} give the dependence of seven functionals on one
six-dimensional state.  Equation~\eqref{eq:rawcas} identifies the observed
coordinate with $L_nD_n$, and \eqref{eq:rawgeneralGammaratio} gives
\eqref{eq:rawLratio}.  The minors in \eqref{eq:rawUhr} use indices between
$t-4$ and $t+4$, so all coefficients at $n$ can, for example, be read from
indices between $n-4$ and $n+9$.
\end{proof}

For the all-ones denominator layer, the generalized minors are ordinary
connected minors.  The construction thus gives a scalar recurrence for
generic position-dependent pentadiagonal determinants.

\subsubsection*{The symmetric reduction}
\label{sec:symrawpenta}
Suppose $A^T=A$ and $B^T=B$.  The next lemma gives an alternating
form that pairs adjacent solution columns to zero.  Expanding this
pairing will give the promised relation among the six minors.
Where the denominators below are nonzero, write
\[
 a_t:=c_0(t),\qquad b_t:=c_1(t),\qquad
 c_t:=c_2(t),\qquad d_t:=c_3(t).
\]

\begin{lemma}\label{lem:rawsymplecticm2}
For symmetric pentadiagonal data, the coefficients extracted by
\eqref{eq:rawc} satisfy
\begin{equation}\label{eq:rawselfdualidentity}
 b_t b_{t+1}+a_{t+1}d_t d_{t-1}=0.
\end{equation}
Put
\begin{equation}\label{eq:sigmatauraw}
 \sigma_t:=-\frac{b_t}{a_t},\qquad
 \tau_t:=-\frac{b_t}{a_t d_{t-1}},
\end{equation}
and define
\begin{equation}\label{eq:Jrawm2}
 J_t:=
 \begin{bmatrix}
 0&0&1&0\\
 0&0&-\sigma_t&\tau_t\\
 -1&\sigma_t&0&0\\
 0&-\tau_t&0&0
 \end{bmatrix}.
\end{equation}
Then $J_t$ is nondegenerate and alternating, and the raw companion matrix
$M_t$ from Section~\ref{sec:rawpenta} satisfies
\begin{equation}\label{eq:rawsymplectictransport}
 M_t^T J_{t+1}M_t=\tau_t^{-1}J_t.
\end{equation}
Moreover, if $v_i(t):=(U_i(t),U_i(t+1),U_i(t+2),U_i(t+3))^T$, then every
adjacent characteristic plane
\[
 \operatorname{span}\{v_i(t),v_{i+1}(t)\}
\]
is $J_t$-isotropic.
\end{lemma}

\begin{proof}
For $m=2$, the triangular block in \eqref{eq:rawgeneralHref} is
\[
 \begin{bmatrix}1&0\\b_t/a_t&r_t\end{bmatrix}.
\]
The $j=1$ identity in \eqref{eq:rawgeneraldualidentities}, shifted by one,
gives $r_t=-b_t/(a_td_{t-1})=\tau_t$.  The outer identity
$a_t\tau_t\tau_{t+1}=-1$ is then equivalent to
\eqref{eq:rawselfdualidentity}.  Theorem~\ref{thm:triangularraw} gives
exactly \eqref{eq:Jrawm2} and its transport law.  Isotropy is the raw form
of the adjacent-characteristic assertion in Lemma~\ref{lem:selfdualmodule}.
\end{proof}

We can now see the reduction directly.  Let
\[
 w=(w_{01},w_{02},w_{03},w_{12},w_{13},w_{23})^T\in\Lambda^2\F^4.
\]
For $w=u\wedge v$, each coordinate is $w_{ij}=u_i v_j-u_j v_i$.
Expanding $u^TJ_t v=0$ gives the linear equation defining the
primitive subspace $\ker\mathsf c_{J_t}$, namely
\begin{equation}\label{eq:primitiveconstraintm2}
 w_{02}-\sigma_t w_{12}+\tau_t w_{13}=0.
\end{equation}
Use the five primitive coordinates
\begin{equation}\label{eq:primitivecoordsm2}
 y:=(w_{01},w_{03},w_{12},w_{13},w_{23})^T,
\end{equation}
with $w_{02}$ reconstructed from \eqref{eq:primitiveconstraintm2}.

\begin{theorem}
\label{thm:symrawpenta}
Under the hypotheses above, the primitive middle state evolves by the
$5\times5$ matrix
\begin{equation}\label{eq:primitiveM5}
 \mathsf P_t:=
 \begin{bmatrix}
 0&0&1&0&0\\
 -a_t&0&c_t&d_t&0\\
 0&0&0&0&1\\
 0&0&0&-b_t/d_{t-1}&d_t\\
 0&-a_t&0&-b_t&-c_t
 \end{bmatrix}.
\end{equation}
In particular, if
\[
 Z_n:=L_nD_n,
\]
then $Z_n$ is the first coordinate of a solution of
\begin{equation}\label{eq:primitiveevolutionm2}
 y_{t+1}=\mathsf P_t y_t.
\end{equation}
Consequently $Z_n$, and hence $D_n$, satisfies a homogeneous
variable-coefficient recurrence of order at most five.  No $6\times6$
compound matrix is required.
\end{theorem}

\begin{proof}
In \eqref{eq:rawK}, insert
$w_{02}=\sigma_t w_{12}-\tau_t w_{13}$ and retain the coordinates
\eqref{eq:primitivecoordsm2}.  Since
$\sigma_t=-b_t/a_t$ and
$\tau_t=-b_t/(a_td_{t-1})$, the resulting map is exactly
\eqref{eq:primitiveM5}.  Equation~\eqref{eq:rawsymplectictransport} guarantees
that the image satisfies the primitive constraint at time $t+1$.
Finally, \eqref{eq:rawcas} identifies $Z_n=L_nD_n$ with the $w_{01}$
coordinate of the raw Casoratian state.  Elimination from the five-state
cocycle gives order at most five.
\end{proof}

\subsection{Zero-diagonal pentadiagonal permanents}
\label{sec:penta-permanent-applications}

Recall from Section~\ref{sec:perm-condensation} that a P\'olya
signing cancels the permutation sign in each nonzero determinant
term.  For the classical connection with Pfaffian orientations, see \cite[Sections~2--3]{VaziraniYannakakis1989}.

For a pentadiagonal matrix with zero main diagonal, it suffices to negate
the first superdiagonal \cite{AlekseyevKhomovskySymmetries2026}.  This
rule depends only on the permitted positions, so the entries may vary
along each diagonal.  It explains why this family admits a determinant
recurrence despite the counterexample in
Section~\ref{sec:perm-condensation}.

\begin{corollary}
\label{cor:polya-pentaperm}
Let $M=(m_{ij})_{i,j\ge1}$ be a position-dependent matrix satisfying
\[
 m_{ij}=0\qquad\text{unless}\qquad 0<|i-j|\le2,
\]
and let $M_n$ denote its leading $n\times n$ principal section.  Obtain
$\widetilde M$ from $M$ by negating precisely the first superdiagonal,
\[
 \widetilde m_{ij}:=
 \begin{cases}
  -m_{ij},&j=i+1,\\
  m_{ij},&\text{otherwise}.
 \end{cases}
\]
Then, for every $n$,
\begin{equation}\label{eq:polya-pentaperm}
 \operatorname{per} M_n=\det\widetilde M_n.
\end{equation}
For generic entries on the four permitted off-diagonals, applying
Theorem~\ref{thm:rawpenta} to $\widetilde M$ gives an order-six recurrence
for $P_n:=\operatorname{per}M_n$.  Its coefficients are rational functions
of a fixed finite window of these four diagonals.
\end{corollary}

\begin{proof}
The position-dependent P\'olya--Kasteleyn signing proved in the earlier
symmetry paper \cite{AlekseyevKhomovskySymmetries2026} gives
\eqref{eq:polya-pentaperm}; the signing depends only on the support and is
obtained by reversing the sign of the first superdiagonal.  The signed matrix
$\widetilde M$ is again position-dependent pentadiagonal, so the preceding
ordinary-determinant specialization of Theorem~\ref{thm:rawpenta} applies
on its generic domain.  The constant-diagonal calculation
in Proposition~\ref{prop:polya-penta-sharp} below verifies that the
extraction matrix is generically invertible and that the leading minor
$Q_6(n)$ is generically nonzero even with the main diagonal fixed at zero.
\end{proof}

We can read the fourth-order recurrence directly from the four
off-diagonals, bypassing the linear system \eqref{eq:rawc}.  The order
six in the corollary comes from tracking the six minors of two solutions
of this fourth-order recurrence.

\begin{lemma}
\label{lem:polya-penta-raw}
Write the four off-diagonals of $M$ as
\begin{equation}\label{eq:penta-perm-variable-diagonals}
 p_i:=m_{i+2,i},\qquad q_i:=m_{i+1,i},\qquad
 r_i:=m_{i,i+1},\qquad s_i:=m_{i,i+2}.
\end{equation}
For the P\'olya-signed matrix $\widetilde M$, the raw fundamental sequences
$U_i(t)$ of \eqref{eq:rawUi} satisfy
\begin{align}\label{eq:penta-perm-variable-rawrec}
 U_i(t+4)={}&q_{t+3}U_i(t+3)
 -p_{t+1}p_{t+2}r_{t+2}U_i(t+1)\notag\\
 &-p_tp_{t+1}p_{t+2}s_{t+1}U_i(t).
\end{align}
Thus, in the notation
$a_t:=c_0(t)$, $b_t:=c_1(t)$, $c_t:=c_2(t)$, $d_t:=c_3(t)$ used below,
\begin{equation}\label{eq:penta-perm-variable-rawcoeff}
 a_t=-p_tp_{t+1}p_{t+2}s_{t+1},\qquad
 b_t=-p_{t+1}p_{t+2}r_{t+2},\qquad
 c_t=0,\qquad d_t=q_{t+3}.
\end{equation}
Hence the matrix-dependent part of the order-six permanent recurrence can be
read directly from the four diagonals, without evaluating generalized minors
or solving \eqref{eq:rawc}.
\end{lemma}

\begin{proof}
For fixed $i$, the determinant $U_i(T)$ is an upper-Hessenberg continuant.
In its consecutive row/column coordinates the main diagonal is
$q_{k-1}$, the subdiagonal is $p_{k-2}$, the first superdiagonal is zero,
the second superdiagonal is $-r_k$, and the third superdiagonal is $s_k$.
Expanding the last column gives
\begin{align*}
 U_i(T)={}&q_{T-1}U_i(T-1)
 -p_{T-3}p_{T-2}r_{T-2}U_i(T-3)\\
 &-p_{T-4}p_{T-3}p_{T-2}s_{T-3}U_i(T-4).
\end{align*}
Putting $T=t+4$ yields \eqref{eq:penta-perm-variable-rawrec} and
\eqref{eq:penta-perm-variable-rawcoeff}.
\end{proof}

The exceptional equation below has a simple interpretation.
Multiply the entries of $M$ along the cycle $i\to i+1\to i+2\to i$.
We call the triangle \emph{balanced} if the reverse cycle gives the
same product, that is, $p_ir_ir_{i+1}=s_iq_iq_{i+1}$.  For constant
diagonals this condition becomes $pr^2=q^2s$.

Two determinants test different properties when the diagonals are
constant.  The Hankel determinant tests whether six consecutive shifts
of the permanent sequence are linearly independent.  The observability
determinant tests whether six consecutive outputs determine all six
coordinates of an arbitrary initial state.  Its nonvanishing is what we
mean by \emph{observability}.  In the proposition, $M$ in $\Lambda^2M$
denotes the $4\times4$ companion matrix of \eqref{eq:rawM}.

\begin{proposition}
\label{prop:polya-penta-sharp}
In Corollary~\ref{cor:polya-pentaperm}, specialize to a zero-diagonal Toeplitz
matrix with constant off-diagonals
\[
 m_{i+2,i}=p,\qquad m_{i+1,i}=q,\qquad
 m_{i,i+1}=r,\qquad m_{i,i+2}=s,
\]
and put $P_n:=\operatorname{per}M_n$, with $P_0:=1$.  If
\begin{equation}\label{eq:penta-perm-sharp-condition}
 ps\bigl(pr^2-q^2s\bigr)\ne0,
\end{equation}
then $(P_n)$ has minimal homogeneous constant-coefficient recurrence degree
six.  More precisely,
\begin{equation}\label{eq:penta-perm-hankel6}
 \det\bigl(P_{i+j}\bigr)_{0\le i,j<6}
 =p^{12}s^{12}\bigl(pr^2-q^2s\bigr)^2.
\end{equation}

For the P\'olya-signed determinant realization, the raw fourth-order
coefficients of \eqref{eq:rawfundrec} are
\begin{equation}\label{eq:penta-perm-rawc}
 c_3=q,\qquad c_2=0,\qquad c_1=-p^2r,\qquad c_0=-p^3s.
\end{equation}
If $K=\Lambda^2M$ is the constant matrix \eqref{eq:rawK} and
$\ell=(1,0,0,0,0,0)$, then the six-row observability matrix
\begin{equation}\label{eq:penta-perm-observability}
 \mathcal O^{(6)}:=
 \begin{bmatrix}
 \ell\\ \ell K\\ \ell K^2\\ \ell K^3\\ \ell K^4\\ \ell K^5
 \end{bmatrix}
\end{equation}
satisfies
\begin{equation}\label{eq:penta-perm-observability-det}
 \det\mathcal O^{(6)}
 =p^{12}s^3\bigl(pr^2-q^2s\bigr).
\end{equation}
Consequently the six-state raw exterior-square realization is generically
observable on the full position-dependent zero-diagonal pentadiagonal
permanent locus.
\end{proposition}

\begin{proof}
After the P\'olya signing of Corollary~\ref{cor:polya-pentaperm}, the constant
diagonals of the determinant matrix are
\[
 a_{-2}=p,\qquad a_{-1}=q,\qquad a_0=0,\qquad
 a_1=-r,\qquad a_2=s.
\]
Lemma~\ref{lem:polya-penta-raw} gives
\eqref{eq:penta-perm-rawc} immediately.  As a check against the general raw
extraction, the shifted contiguous-minor solve has
\[
 \det H_t=p^{12}s^4,
 \qquad
 H_t^{-1}v_t=(q,0,-p^2r,-p^3s)^T.
\]
Substitution into \eqref{eq:rawK} and direct Krylov elimination gives
\eqref{eq:penta-perm-observability-det}.

The same constant transfer, after undoing the geometric boundary factor in
\eqref{eq:rawLratio}, yields the degree-six annihilator
\begin{align}\label{eq:penta-perm-toeplitz-rec}
 P_{n+6}={}&(ps+qr)P_{n+4}+(pr^2+q^2s)P_{n+3}\notag\\
 &+ps(ps+qr)P_{n+2}-(ps)^3P_n,
\end{align}
which is the zero-diagonal specialization of the pentadiagonal permanent
recurrence in the earlier symmetry paper
\cite{AlekseyevKhomovskySymmetries2026}.  Its initial values begin
\[
 P_0=1,\quad P_1=0,\quad P_2=qr,\quad
 P_3=pr^2+q^2s,\quad P_4=(ps+qr)^2,\quad
 P_5=(pr^2+q^2s)(ps+2qr).
\]
Using \eqref{eq:penta-perm-toeplitz-rec} to generate through $P_{10}$ and
evaluating the $6\times6$ Hankel determinant gives
\eqref{eq:penta-perm-hankel6}.  Under
\eqref{eq:penta-perm-sharp-condition} this determinant is nonzero, so no
homogeneous constant-coefficient recurrence of degree below six can
annihilate $(P_n)$; the displayed degree-six recurrence gives the matching
upper bound.

Finally, for the general position-dependent family, the determinant of the
six-row observability matrix is a rational function of a fixed finite window
of the four off-diagonal sequences.  Equation
\eqref{eq:penta-perm-observability-det} gives a specialization at which that
rational function is nonzero.  Hence it is nonzero on a nonempty Zariski-open
subset of the full position-dependent permanent locus, proving generic
observability of the six-state realization.  This last statement concerns
state-space observability; by itself it does not identify a minimal local
scalar recurrence order.  On the triangle-balance locus, that fixed-window
minimality problem is settled in Theorem~\ref{thm:penta-perm-local-minimal} below.
\end{proof}

For example, when $p=q=r=s=1$, the signing still works, but
\eqref{eq:penta-perm-observability-det} vanishes.  Once a row $\ell K^j$
is a linear combination of earlier rows, multiplying by $K$ shows that
all later rows lie in the same span.  Hence every $Q_j(n)$ in
\eqref{eq:rawQ} vanishes here.  The constant-coefficient recurrence
\eqref{eq:penta-perm-toeplitz-rec} remains valid, and
Corollary~\ref{cor:penta-perm-degree-drop} gives minimal order five
in characteristic zero.

Could a shorter recurrence use the varying entries near the current
index?  As in \eqref{eq:local-recurrence-definition}, its coefficients
may read a fixed window on the four off-diagonals.  Change only the
initial entries of the matrix in six different ways.  Far enough along
the common tail, all six sequences must obey the same local rule.
Six independent rows of consecutive outputs will therefore rule out
every order below six.

\begin{theorem}
\label{thm:penta-perm-local-minimal6}
Assume characteristic zero and work on the generic nonzero family of
position-dependent zero-diagonal pentadiagonal matrices.  The generic
fixed-window local recurrence order of
\[
 P_n:=\operatorname{per}M_n
\]
is exactly six.  In particular, the same generic order holds on the dense
complement of the triangle-balance locus
\eqref{eq:penta-perm-triangle-balance}.  Hence the order-six recurrence of
Corollary~\ref{cor:polya-pentaperm} is generically minimal among homogeneous
scalar recurrences whose coefficients are rational functions of a uniformly
bounded moving window of the four off-diagonals.
\end{theorem}

\begin{proof}
Corollary~\ref{cor:polya-pentaperm} gives the upper bound.  For the lower
bound, take the common constant tail
\begin{equation}\label{eq:penta-perm-order6-tail-data}
 p_i=q_i=s_i=1,\qquad r_i=2\qquad(i\ge1),
\end{equation}
and form six families by leaving this array unchanged, or by making one of the
five prefix changes
\[
 p_1=2,\qquad p_2=2,\qquad p_3=2,\qquad p_4=2,
 \qquad p_1=p_2=2,
\]
respectively.  Thus all six arrays agree from index $5$ onward.  Direct
width-two permanent expansion gives
\begin{equation}\label{eq:penta-perm-prefix-matrix6}
 \mathcal R_8^{(6)}:=
 \bigl(P_{8+j}^{(a)}\bigr)_{1\le a\le6,\ 0\le j\le5}
 =\begin{bmatrix}
321&760&1800&4265&10106&23940\\
474&1121&2655&6290&14907&35310\\
359&857&2025&4799&11372&26940\\
403&944&2250&5323&12614&29880\\
403&949&2220&5296&12529&29682\\
521&1243&2937&6959&16494&39070
\end{bmatrix},
 \qquad \det\mathcal R_8^{(6)}=180\ne0.
\end{equation}
The common tail is genuinely off the balance locus, since
\[
 p_ir_ir_{i+1}-s_iq_iq_{i+1}=4-1=3.
\]

Once the modified prefix has passed out of the local transfer window, the raw
six-state transfer is constant.  Specializing
\eqref{eq:penta-perm-toeplitz-rec} at $(p,q,r,s)=(1,1,2,1)$ gives
\begin{equation}\label{eq:penta-perm-order6-tail-rec}
 P_{n+6}=3P_{n+4}+5P_{n+3}+3P_{n+2}-P_n.
\end{equation}
This is the Cayley--Hamilton relation of the constant six-state tail transfer,
so it holds for every trajectory entering that tail, independently of its
prefix.  The companion transition on six consecutive values has determinant
$1$.  Consequently the six row vectors in
\eqref{eq:penta-perm-prefix-matrix6} remain linearly independent after any
number of common constant-tail steps.

Suppose now that a generic fixed-window local recurrence
\eqref{eq:local-recurrence-definition} of order $r\le5$ exists, and let $R$
be a locality radius.  Choose an index $N$ far enough into a common tail that
$N-R$ lies beyond every prefix change.  The preceding constant-tail
specialization shows that the determinant
\[
 \det\bigl(P_{N+j}^{(a)}\bigr)_{1\le a\le6,\ 0\le j\le5}
\]
is not identically zero as a function of the finitely many common-tail
variables involved up to $N+5$.  We may therefore choose those variables in a
nonempty Zariski-open set on which this determinant is nonzero and all
coefficients of the hypothetical rational recurrence are defined.  The six
families then have identical coefficient windows at $N$, so the vector
$(A_0(N),\ldots,A_r(N))$, padded with zeros to length six, lies in the right
kernel of this nonsingular $6\times6$ output matrix.  After normalizing the
relation on its generic domain, this vector is nonzero, a contradiction.

Thus no generic fixed-window local recurrence of order at most five exists.
Together with the order-six construction, this proves generic local order six.
Since the triangle-balance equations define a proper exceptional subfamily
and the witness tail above violates them, the same conclusion holds
generically off that locus.
\end{proof}

For constant diagonals we can identify every drop in order when
$ps\ne0$.  A shorter recurrence appears when the generating function
has a common factor in its numerator and denominator.

\begin{corollary}
\label{cor:penta-perm-degree-drop}
Assume characteristic zero and retain the Toeplitz specialization of
Proposition~\ref{prop:polya-penta-sharp}, with $ps\ne0$.  Then the minimal
homogeneous constant-coefficient recurrence degree of $(P_n)$ is classified
as follows:
\begin{enumerate}[label=(\roman*)]
\item if $pr^2-q^2s\ne0$, the degree is $6$;
\item if $pr^2=q^2s$ and $qr\ne0$, the degree is $5$;
\item if $q=r=0$, the degree is $4$.
\end{enumerate}
Consequently, on the genuine pentadiagonal locus $ps\ne0$, the recurrence
degree drops below six exactly on the hypersurface
\begin{equation}\label{eq:penta-perm-drop-hypersurface}
 pr^2=q^2s,
\end{equation}
and its generic value on that hypersurface is five.
\end{corollary}

\begin{proof}
Part (i) is Proposition~\ref{prop:polya-penta-sharp}.  Summing
\eqref{eq:penta-perm-toeplitz-rec} with its initial values gives
\begin{equation}\label{eq:penta-perm-gf}
 \sum_{n\ge0}P_nz^n
 =\frac{1-ps z^2}
 {1-(ps+qr)z^2-(pr^2+q^2s)z^3
   -ps(ps+qr)z^4+(ps)^3z^6}.
\end{equation}
Suppose now that \eqref{eq:penta-perm-drop-hypersurface} holds and $qr\ne0$.
Put
\begin{equation}\label{eq:penta-perm-tv}
 t:=\frac{pr}{q},\qquad v:=qr.
\end{equation}
Then $ps=t^2$ and $pr^2+q^2s=2tv$.  The denominator in
\eqref{eq:penta-perm-gf} factors as
\begin{align}\label{eq:penta-perm-drop-factor}
 &(1+tz)^2
 \bigl(1-2tz+(2t^2-v)z^2-2t^3z^3+t^4z^4\bigr),
\end{align}
whereas the numerator is $(1-tz)(1+tz)$.  Cancelling one common factor gives
\begin{equation}\label{eq:penta-perm-gf5}
 \sum_{n\ge0}P_nz^n
 =\frac{1-tz}
 {1-tz-vz^2-tvz^3-t^4z^4+t^5z^5}.
\end{equation}
Equivalently,
\begin{equation}\label{eq:penta-perm-rec5}
 P_{n+5}=tP_{n+4}+vP_{n+3}+tvP_{n+2}+t^4P_{n+1}-t^5P_n.
\end{equation}
Thus $(P_n)$ has an annihilator of degree five.  Directly from the first nine
coefficients of \eqref{eq:penta-perm-gf5},
\begin{equation}\label{eq:penta-perm-hankel5}
 \det\bigl(P_{i+j}\bigr)_{0\le i,j<5}=-2t^{18}v.
\end{equation}
This is nonzero under the present hypotheses, so the degree is exactly five.

Finally, if \eqref{eq:penta-perm-drop-hypersurface} holds with $ps\ne0$ and
$qr=0$, then necessarily $q=r=0$.  With $u:=ps$, formula
\eqref{eq:penta-perm-gf} reduces to
\[
 \sum_{n\ge0}P_nz^n=\frac{1}{1-u^2z^4},
\]
whose reduced denominator has degree four; equivalently,
$P_{n+4}=u^2P_n$.  This proves (iii) and completes the classification.
\end{proof}

\begin{remark}
\label{rem:penta-perm-symmetrizable}
The equation \eqref{eq:penta-perm-drop-hypersurface} has a structural
interpretation.  On its generic part $qr\ne0$, choose $c$ in an algebraic
closure with $c^2=q/r$ and put
$S_n:=\operatorname{diag}(1,c,\ldots,c^{n-1})$.  Then
$S_n^{-1}M_nS_n$ is a symmetric zero-diagonal Toeplitz matrix: its two
first off-diagonals are equal and its two second off-diagonals are both
$t=pr/q$.  Conversely, compatibility of these two symmetry conditions is
exactly $pr^2=q^2s$.  The case $q=r=0$ is likewise symmetrizable after
choosing $c^4=p/s$.

The permanent is invariant under diagonal conjugation.  On the generic part,
if $w^2=qr$, the phase conversion of the earlier symmetry paper
\cite{AlekseyevKhomovskySymmetries2026} therefore sends the symmetrized
permanent to the symmetric determinant with diagonals
\[
 (-t,iw,0,iw,-t).
\]
Thus the generic degree-five drop is the permanent-side image of the
balanced symmetric determinant reduction at $m=2$, rather than an accidental
factor cancellation.  Formula \eqref{eq:penta-perm-drop-factor} makes the
same mechanism visible directly in the scalar generating function.  The following
theorem shows that \eqref{eq:penta-perm-drop-hypersurface} is the constant
specialization of a completely local condition for varying diagonals.
\end{remark}

The next theorem relates triangle balance to diagonal symmetrization,
that is, making a matrix symmetric by a diagonal change of basis.

\begin{theorem}
\label{thm:penta-perm-triangle-balance}
Assume characteristic different from $2$ and that the four quantities in
\eqref{eq:penta-perm-variable-diagonals} are nonzero wherever they occur.
The following conditions are equivalent:
\begin{enumerate}[label=(\roman*)]
\item for every $i$,
\begin{equation}\label{eq:penta-perm-triangle-balance}
 p_i r_i r_{i+1}=s_i q_i q_{i+1};
\end{equation}
\item the original zero-diagonal matrix $M$ is diagonally symmetrizable over
an algebraic closure of $\F$;
\item its P\'olya-signed determinant matrix $\widetilde M$ is diagonally
symmetrizable over an algebraic closure of $\F$;
\item the raw coefficients \eqref{eq:penta-perm-variable-rawcoeff} satisfy
for every $t$
\begin{equation}\label{eq:penta-perm-variable-selfdual}
 b_tb_{t+1}+a_{t+1}d_td_{t-1}=0.
\end{equation}
\end{enumerate}
Moreover, condition~\eqref{eq:penta-perm-triangle-balance} gives a
square-root-free weighted symmetry for $\widetilde M$.  Namely, choose
nonzero weights recursively by
\begin{equation}\label{eq:penta-perm-weight-ratio}
 \frac{w_{i+1}}{w_i}=-\frac{q_i}{r_i}.
\end{equation}
Then
\begin{equation}\label{eq:penta-perm-weighted-symmetry}
 \widetilde M W=W\widetilde M^T,
 \qquad W:=\diag(w_i),
\end{equation}
and \eqref{eq:penta-perm-triangle-balance} is exactly the condition ensuring
$w_{i+2}/w_i=p_i/s_i$ on every second-neighbor edge.
\end{theorem}

\begin{proof}
Suppose first that $G=\diag(g_i)$ makes
$G^{-1}\widetilde M G$ symmetric.  Equality on the first-neighbor edges gives
\[
 \left(\frac{g_{i+1}}{g_i}\right)^2=-\frac{q_i}{r_i},
\]
while equality on the second-neighbor edges gives
\[
 \left(\frac{g_{i+2}}{g_i}\right)^2=\frac{p_i}{s_i}.
\]
Multiplying the two consecutive first-neighbor identities shows that these
requirements are compatible exactly when
\eqref{eq:penta-perm-triangle-balance} holds.  Conversely, under that
condition one chooses the first ratios recursively and the second-neighbor
identities follow.  Removing the minus sign gives the same argument for $M$,
with $(g_{i+1}/g_i)^2=q_i/r_i$.  Equivalently, if
$\zeta^2=-1$, the symmetrizers of $M$ and $\widetilde M$ differ by the
universal phase factor $\zeta^{i-1}$ in the $i$th diagonal entry.  This proves
the equivalence of (i)--(iii).

For the square-root-free statement, \eqref{eq:penta-perm-weight-ratio}
gives
\[
 \frac{w_{i+2}}{w_i}
 =\frac{q_iq_{i+1}}{r_ir_{i+1}}.
\]
Thus \eqref{eq:penta-perm-triangle-balance} is equivalent to
$w_{i+2}/w_i=p_i/s_i$, and the entrywise identities
$\widetilde m_{ij}w_j=w_i\widetilde m_{ji}$ give
\eqref{eq:penta-perm-weighted-symmetry}.

Finally, Lemma~\ref{lem:polya-penta-raw} gives
\begin{align*}
 &b_tb_{t+1}+a_{t+1}d_td_{t-1}\\
 &\quad=p_{t+1}p_{t+2}p_{t+3}
 \bigl(p_{t+2}r_{t+2}r_{t+3}
       -s_{t+2}q_{t+2}q_{t+3}\bigr).
\end{align*}
On the nonzero locus this vanishes for every $t$ exactly when
\eqref{eq:penta-perm-triangle-balance} holds for every $i$.  Hence (i) and
(iv) are equivalent.
\end{proof}

Under triangle balance the same linear constraint
\eqref{eq:primitiveconstraintm2} eliminates $w_{02}$ at every step.
The resulting five-dimensional subspaces, one for each $t$ and mapped
into one another by the transfer, form the subbundle in the next result.

\begin{corollary}
\label{cor:penta-perm-five-state}
Under the nonzero hypotheses and triangle-balance condition
\eqref{eq:penta-perm-triangle-balance}, let
$P_n:=\operatorname{per}M_n$ and retain the raw coefficients
\eqref{eq:penta-perm-variable-rawcoeff}.  The six-state exterior-square
realization underlying Corollary~\ref{cor:polya-pentaperm} has a canonical
rank-five primitive symplectic subbundle containing the principal state.
In the primitive coordinates \eqref{eq:primitivecoordsm2}, its transfer is
\begin{equation}\label{eq:penta-perm-P5}
 \mathsf P_t^{\rm per}=
 \begin{bmatrix}
 0&0&1&0&0\\
 -a_t&0&0&d_t&0\\
 0&0&0&0&1\\
 0&0&0&-b_t/d_{t-1}&d_t\\
 0&-a_t&0&-b_t&0
 \end{bmatrix}.
\end{equation}
If $Z_n:=L_nP_n$, then $Z_n$ is its first coordinate.  Consequently
$(P_n)$ is annihilated by a homogeneous variable-coefficient recurrence of
order at most five.  More explicitly, let $\mathcal O_n^{(5)}$ have the six rows
\begin{equation}\label{eq:penta-perm-observation5}
 e,\quad e\mathsf P_n^{\rm per},\quad
 e\mathsf P_{n+1}^{\rm per}\mathsf P_n^{\rm per},\quad\ldots,\quad
 e\mathsf P_{n+4}^{\rm per}\cdots\mathsf P_n^{\rm per},
 \qquad e:=(1,0,0,0,0).
\end{equation}
With $\pi_j(n):=(-1)^j\det(\mathcal O_n^{(5)})^{\widehat j}$, one has
\begin{equation}\label{eq:penta-perm-variable-order5}
 \sum_{j=0}^{5}\pi_j(n)L_{n+j}P_{n+j}=0,
\end{equation}
where, in the ordinary-determinant specialization $B=J$,
\begin{equation}\label{eq:penta-perm-Lratio}
 \frac{L_{n+j}}{L_n}=\prod_{r=n}^{n+j-1}p_r.
\end{equation}
Thus all scalar recurrence coefficients are rational functions of a fixed
finite window of the original four off-diagonals; no square-root symmetrizer
is required.  The reduced five-state realization is generically observable
on the triangle-balance locus.
\end{corollary}

\begin{proof}
By Theorem~\ref{thm:penta-perm-triangle-balance}, the raw coefficients satisfy
\eqref{eq:penta-perm-variable-selfdual}.  This is exactly the identity
\eqref{eq:rawselfdualidentity} used in the direct verification of
Lemma~\ref{lem:rawsymplecticm2}.  Since here $c_t=0$, the same calculation,
now entirely over the original coefficient field, gives the alternating
concomitant \eqref{eq:Jrawm2} and its transport law
\eqref{eq:rawsymplectictransport}.  Hence the primitive hyperplane
\eqref{eq:primitiveconstraintm2} is invariant.

It remains to identify the distinguished raw trajectory with this primitive
subbundle.  Over an algebraic closure choose
$G=\diag(g_i)$ with $G^{-1}\widetilde M G$ symmetric, as supplied by
Theorem~\ref{thm:penta-perm-triangle-balance}.  Ordinary contiguous minors
transform by
\[
 \Delta_{i,j}^{G^{-1}\widetilde M G,(n)}
 =\frac{\prod_{k=j}^{j+n-1}g_k}{\prod_{k=i}^{i+n-1}g_k}
  \Delta_{i,j}^{\widetilde M,(n)}.
\]
In particular, the raw fundamental solutions satisfy
\begin{equation}\label{eq:penta-perm-raw-gauge}
 U_i^{G^{-1}\widetilde M G}(t)
 =\frac{g_{i-1}}{g_t}U_i^{\widetilde M}(t).
\end{equation}
Thus the two order-four difference modules differ only by a common time gauge
and solution-wise constants.  The adjacent two-planes producing the principal
Casoratian are therefore the gauge images of the Lagrangian planes in the
symmetric system.  Pulling back its alternating concomitant and normalizing
the $(0,2)$ entry gives exactly \eqref{eq:Jrawm2}; hence the principal wedge
trajectory lies in \eqref{eq:primitiveconstraintm2}.  Substituting $c_t=0$
into \eqref{eq:primitiveM5} now gives \eqref{eq:penta-perm-P5}.

The raw Casoratian identity \eqref{eq:rawcas}, together with
\eqref{eq:polya-pentaperm}, identifies its first coordinate with
$Z_n=L_nP_n$.  The signed maximal-minor dependence of the six rows in
\eqref{eq:penta-perm-observation5} gives
\eqref{eq:penta-perm-variable-order5}.  Formula
\eqref{eq:penta-perm-Lratio} is \eqref{eq:rawLratio} with the all-ones
denominator layer.

The construction is canonical at the difference-module level: the
alternating concomitant is specified rationally by the raw coefficients up
to an overall nonzero scalar, and the reduced subbundle is the kernel of its
contraction on the exterior square.  Thus it is independent, up to the
natural gauge equivalence, of any choice of square roots used to symmetrize
$M$ or $\widetilde M$.

For generic observability, specialize to the Toeplitz triangle-balance locus
of Corollary~\ref{cor:penta-perm-degree-drop} with $qr\ne0$.  There the
scalar sequence has exact recurrence degree five by
\eqref{eq:penta-perm-hankel5}.  A five-dimensional constant realization of
such a sequence cannot have a nontrivial unobservable quotient.  Therefore
the five-state observability determinant is nonzero at this specialization,
and hence generically nonzero on the full triangle-balance locus.
\end{proof}

To show that five coordinates are still necessary for a local rule,
we repeat the common-tail argument with five different initial segments.
This time every entry must respect \eqref{eq:penta-perm-triangle-balance}.

\begin{theorem}
\label{thm:penta-perm-local-minimal}
Assume characteristic zero and the nonzero triangle-balance hypotheses of
Theorem~\ref{thm:penta-perm-triangle-balance}.  Then the generic fixed-window
local recurrence order of
\[
 P_n:=\operatorname{per}M_n
\]
is exactly five.  Consequently the order-five recurrence
\eqref{eq:penta-perm-variable-order5} is generically minimal among homogeneous
scalar recurrences whose coefficients are rational functions of a uniformly
bounded moving window of the four off-diagonals.
\end{theorem}

\begin{proof}
Corollary~\ref{cor:penta-perm-five-state} gives the upper bound.  For the
lower bound, it is useful first to parameterize the whole nonzero
triangle-balance locus by a symmetric core and a diagonal gauge.  Choose
nonzero sequences $x_i,y_i,h_i$ and put
\begin{equation}\label{eq:penta-perm-gauge-param}
 q_i=h_i x_i,\qquad r_i=h_i^{-1}x_i,\qquad
 p_i=h_i h_{i+1}y_i,\qquad
 s_i=(h_i h_{i+1})^{-1}y_i.
\end{equation}
Then \eqref{eq:penta-perm-triangle-balance} holds identically.  If $S$ is the
symmetric zero-diagonal pentadiagonal matrix with first off-diagonal $x_i$ and
second off-diagonal $y_i$, and $G=\diag(g_i)$ is chosen with
$g_{i+1}/g_i=h_i$, then $M=GSG^{-1}$.  Hence
\begin{equation}\label{eq:penta-perm-gauge-invariance}
 \operatorname{per}M_n=\operatorname{per}S_n.
\end{equation}
Conversely, after an algebraic scalar extension, every generic nonzero
triangle-balanced family has such a representation.  Thus
\eqref{eq:penta-perm-gauge-param} is a dominant parameterization of the locus
relevant for generic identities.

We next give a finite reachability certificate.  Take five symmetric cores
which have $x_i=y_i=1$ except for the indicated single change:
\[
 \varnothing,\qquad x_1=2,\qquad x_1=3,\qquad
 x_2=2,\qquad y_4=2.
\]
Let $P_n^{(a)}$ denote their five permanent sequences, in the displayed
order.  Direct width-two permanent expansion gives
\begin{equation}\label{eq:penta-perm-prefix-matrix}
 \mathcal R_8:=\bigl(P_{8+j}^{(a)}\bigr)_{
  1\le a\le5,\ 0\le j\le4}
 =
 \begin{bmatrix}
 45&84&160&300&565\\
 112&210&397&744&1405\\
 205&384&724&1356&2565\\
 57&110&208&390&733\\
 64&128&248&454&856
 \end{bmatrix},
 \qquad
 \det\mathcal R_8=16\ne0.
\end{equation}
All five cores have the same values $x_i=y_i=1$ for every $i\ge5$.  On the all-one tail the
order-five Toeplitz specialization of
\eqref{eq:penta-perm-variable-order5} is
\begin{equation}\label{eq:penta-perm-allone-tail}
 P_{n+5}=P_{n+4}+P_{n+3}+P_{n+2}+P_{n+1}-P_n,
\end{equation}
whose companion transition on five consecutive values has determinant
$-1$.  Thus the five row vectors in
\eqref{eq:penta-perm-prefix-matrix} remain linearly independent after any
number of common all-one tail steps.  For every later cut, the same all-one specialization therefore shows
that the $5\times5$ output determinant is a nonzero rational function of
the finitely many common-tail parameters involved.  It remains nonzero on a
nonempty Zariski-open set of those parameters.

Suppose, toward a contradiction, that a generic local relation
\eqref{eq:local-recurrence-definition} of order $r\le4$ exists.  Normalize it
to be monic in its highest shift, and let $R$ be a locality radius for its
coefficients.  Append to the five prefixes above a sufficiently long common
triangle-balanced tail and choose an index $N$ with $N-R$ beyond every place
where the prefixes differ.  The tail may be chosen generically so that all
coefficients of the hypothetical relation are defined and the propagated
$5\times5$ output determinant is nonzero; the dominant gauge
parameterization \eqref{eq:penta-perm-gauge-param} allows the same choice away
from every denominator locus while leaving the permanent invariant under the
gauge.

At index $N$ the coefficients $A_j(N)$ are identical for all five families,
because their entire locality windows agree.  Padding
$(A_0(N),\ldots,A_r(N))$ with zeros to length five therefore gives a nonzero
vector in the right kernel of
\[
 \bigl(P_{N+j}^{(a)}\bigr)_{1\le a\le5,\ 0\le j\le4},
\]
contradicting its nonsingularity.  Hence no generic fixed-window local
recurrence of order at most four exists, and the upper bound five is minimal.
\end{proof}

\begin{remark}
\label{rem:penta-perm-locality-essential}
Theorems~\ref{thm:penta-perm-local-minimal6} and
\ref{thm:penta-perm-local-minimal} are deliberately stated for fixed-window
coefficients, which is the notion used by all nonautonomous recurrence
algorithms in this paper.  If arbitrary rational dependence on the entire
growing prefix were allowed, then any nonzero scalar sequence would satisfy
the tautological first-order relation
\[
 P_{n+1}-\frac{P_{n+1}}{P_n}P_n=0.
\]
Thus an unrestricted ``Ore order'' of the distinguished scalar sequence would
not measure the finite-state complexity at issue here.  Fixed-window local
order does, and the theorem shows that the five-state symplectic reduction is
generically optimal in that sense.
\end{remark}

\subsection{An example with seven diagonals}
\label{sec:rawm3-example}

Assume characteristic different from $2$.  With three diagonals on
either side of the main diagonal, the fundamental recurrence has order
six.  The $3\times3$ minors of three solution columns give
$\binom63=20$ coordinates.  In the symmetric case, the kernel of
symplectic contraction has dimension $14$.  Here we work out the
skew-symmetric case, in which one step exchanges two spaces of
dimension $10$.  Their bases make the two-term minor formula
\eqref{eq:hodgetwominors} explicit.

Write $e_{ijk}:=e_i\wedge e_j\wedge e_k$, with indices $0,\ldots,5$,
and write $N_t:=\mathsf N_t$ for the standardized six-dimensional transfer from
\eqref{eq:rawgeneralstandardize}.  The standard split symmetric form pairs
$e_i$ with $e_{i+3}$ for $0\le i\le2$.  For the orientation
$e_0\wedge\cdots\wedge e_5$, its normalized Hodge eigenspaces have bases
\begin{align}
 \mathcal H^-:=\operatorname{span}\{&
 e_{012},e_{045},e_{135},e_{234},
 e_{013}-e_{125},e_{014}+e_{025},
 e_{023}+e_{124},\notag\\[-2pt]
 &e_{034}+e_{245},e_{035}-e_{145},e_{134}-e_{235}\},
 \label{eq:m3Hminus}\\
 \mathcal H^+:=\operatorname{span}\{&
 e_{015},e_{024},e_{123},e_{345},
 e_{013}+e_{125},e_{014}-e_{025},
 e_{023}-e_{124},\notag\\[-2pt]
 &e_{034}-e_{245},e_{035}+e_{145},e_{134}+e_{235}\}.
 \label{eq:m3Hplus}
\end{align}
Let $B_-$ and $B_+$ be the embedding matrices of these ordered bases, and
let $E_-$ and $E_+$ select the first coordinate appearing in each basis
vector.  Thus $E_\pm B_\pm=I_{10}$.  The reduced one-step maps are
\[
 \mathsf F_t:=E_+(\Lambda^3N_t)B_-,\qquad
 \mathsf G_t:=E_-(\Lambda^3N_t)B_+.
\]
Each entry is a sum or difference of at most two $3\times3$ minors of
$N_t$.  The normalized determinant multiplier in
\eqref{eq:rawgeneralstandardtransport} is $-1$, so one step exchanges
the two Hodge signs and the even-time state evolves by
$\mathsf G_{t+1}\mathsf F_t$.
The principal Casoratian $\Gamma_nD_n$ is the $012$ coordinate.
This coordinate occurs in $\mathcal H^-$ and vanishes identically on
$\mathcal H^+$, displaying $D_{2r+1}=0$ directly and giving order at most
ten for the even subsequence.  These statements follow by applying the
standard Hodge involution to the displayed basis vectors and restricting
the general transfer; no separate scalarization argument is required.

\subsection{From a low-rank matrix to a banded descendant}

Suppose each entry of $A_k=(a_{ij})_{1\le i,j\le k}$ is a sum of
$\ell$ products, each separating the row and column variables,
\begin{equation}\label{eq:separable}
 a_{ij}=\sum_{s=1}^{\ell}f_s(i)g_s(j),
\end{equation}
where the $f_s$ and $g_s$ are functions of one index.  Thus $A_k$
has rank at most $\ell$.  Subtracting $xI_k$ can raise
the rank, but leaves every block disjoint from the main diagonal
unchanged.  In particular, every connected minor of size $\ell+1$
in that region still vanishes.  This is how $\ell$ condensation steps
produce a band of semibandwidth $\ell$.

\begin{corollary}\label{cor:lowrank}
For generic generator data in \eqref{eq:separable}, the sequence
\[
 \Phi_k(x):=\det(A_k-xI_k)
\]
is annihilated by a homogeneous variable-coefficient recurrence of order at
most
\begin{equation}\label{eq:lowrankorder}
 \binom{2\ell}{\ell}.
\end{equation}
Its coefficients may be chosen rational in a finite window of the functions
$f_s,g_s$ and their shifts.
\end{corollary}

\begin{proof}
A contiguous $(\ell+1)\times(\ell+1)$ minor of the rank-at-most-$\ell$
array $(a_{ij})$ vanishes.  In the condensation of $A_k-xI_k$, the entries
lying more than $\ell$ diagonals from the main diagonal after $\ell$ steps
are exactly such off-diagonal contiguous minors.  Hence the first layer of the $\ell$th
descendant is coherently $(\ell,\ell)$-banded, with
position-dependent diagonal data; its denominator may still be dense.  Apply Theorem~\ref{thm:nonaut} with
$m_1=m_2=\ell$.
\end{proof}

To obtain the recurrence, take the first linear dependence among the
rows that give successive outputs of the finite T-system.  Solving for
the last output divides by a nonzero minor of the preceding rows.
If that minor vanishes for particular data, the state relation and the
equation with denominators cleared still hold.  Solving for the last
output at that index requires a nonvanishing minor.

\begin{example}\label{ex:ranktwo-power-T}
Let $p_1,p_2,q_1,q_2$ be nonnegative integers, and put
\[
 H_{ij}:=w_1i^{p_1}j^{q_1}+w_2i^{p_2}j^{q_2}-x\delta_{ij},
 \qquad \Phi_N:=\det H[1:N,1:N].
\]
Here $\delta_{ij}$ is the Kronecker symbol.  Two condensation steps give
a pentadiagonal first layer, whose entries and denominator are specified by
fixed minors:
\begin{equation}\label{eq:ranktwo-power-T-layers}
 a_{ij}:=\det H[i:i+2,j:j+2],\qquad
 b_{ij}:=\det H[i+1:i+2,j+1:j+2].
\end{equation}
Indeed, a connected $3\times3$ block lying outside the two-diagonal band
contains only the rank-at-most-two separated kernel.  The size-$k$
Dodgson determinant of these layers is $D_k=\Phi_{k+2}$.

Apply the raw T-system construction of Theorem~\ref{thm:rawpenta} to
\eqref{eq:ranktwo-power-T-layers}.  Equations
\eqref{eq:rawH}--\eqref{eq:rawQ}, followed by the boundary ratio
\eqref{eq:rawLratio}, give the explicit finite-window recurrence
\begin{equation}\label{eq:ranktwo-power-T-recurrence}
 \sum_{j=0}^6\widehat Q_j(k)\Phi_{k+j+2}=0\qquad(k\ge5).
\end{equation}
The threshold $k\ge5$ keeps the full coefficient window within
positive original indices.  Thus the order is at most six on the
regular raw-data chart, with
coefficients determined by a fixed number of arithmetic operations and
fixed-size determinants in the original $w_a,p_a,q_a,x$ and shifted
indices.  This specifies the recurrence without expanding the usually
large rational coefficients.  Rank-degenerate cases can be treated by
reducing the separated representation or by regular specialization.
\end{example}

\begin{remark}\label{rem:ranktwo-frozen-ratios}
The changing coefficients must be transported through the T-system;
substituting the current ratios into a constant-mode characteristic
polynomial does not in general produce the Ore recurrence.  For example,
take $f_1=g_1=1$, $f_2(i)=g_2(i)=i$, and $x=2$.  Direct determinants give
\[
 (\Phi_0,\ldots,\Phi_6)=(1,0,-9,48,-176,528,-1360).
\]
At index six, freezing the four ratios
$f_a(6)/f_a(5)$, $g_a(6)/g_a(5)$ in the constant-mode formula would use
\[
 P(z):=(z+2)^2(z+12/5)^2(z+72/25)^2.
\]
Let $S$ denote forward shift.  The resulting expression $P(S)\Phi_0$
equals $62256/3125$, not zero.  The finite-window construction in
\eqref{eq:ranktwo-power-T-recurrence} retains the required shift dependence.
\end{remark}

\subsection{Computing the surviving band from off-diagonal blocks}

A matrix can have full rank even when every block strictly above or
below the main diagonal has small rank.  Such matrices are called
\emph{quasiseparable}.  To see how their entries are generated, first
consider the upper triangle.  A row vector $g_i$ starts at index $i$,
is multiplied by one transition matrix $b_k$ for each intermediate
index, and is paired with a column vector $h_j$ at index $j$.
For an upper representation of order $r$ this gives
\begin{equation}\label{eq:upperqsgenerator}
 a_{ij}=g_i b_{i+1}\cdots b_{j-1}h_j,
 \qquad i<j,
\end{equation}
where $g_i\in\F^{1\times r}$, $h_j\in\F^{r\times1}$, and
$b_k\in\F^{r\times r}$.  Lower generators are defined by the reflected
formula
\begin{equation}\label{eq:lowerqsgenerator}
 a_{ij}=p_i a_{i-1}\cdots a_{j+1}q_j,
 \qquad i>j.
\end{equation}
For the standard theory of these representations see
\cite{EidelmanGohbergHaimovici2014}, and for the extension outside a
diagonal band see \cite{EidelmanGohberg2008}.

Recall that $C_t(i,j)$ is the determinant of the $t\times t$ block
starting at $(i,j)$.  If the upper order is $r$, blocks strictly above
the diagonal have rank at most $r$, so $C_{r+1}(i,j)=0$ for $j-i>r$.
To see what happens one step earlier, collect the row and column
vectors for a block of size $r$ into the matrices
\begin{equation}\label{eq:qsfartailGH}
 G_i^+:=
 \begin{bmatrix}
 g_i b_{i+1}\cdots b_{i+r-1}\\
 g_{i+1}b_{i+2}\cdots b_{i+r-1}\\
 \vdots\\
 g_{i+r-2}b_{i+r-1}\\
 g_{i+r-1}
 \end{bmatrix},
 \qquad
 H_j^+:=
 \begin{bmatrix}
 h_j & b_jh_{j+1} & \cdots & b_j\cdots b_{j+r-2}h_{j+r-1}
 \end{bmatrix},
\end{equation}
and put
\[
 \Gamma_i^+:=\det G_i^+,
 \qquad
 \Theta_j^+:=\det H_j^+.
\]

\begin{proposition}
\label{prop:qsrankonetail}
For $j-i\ge r$,
\begin{equation}\label{eq:qsrankonetail}
 C_r(i,j)
 =\Gamma_i^+
  \left(\prod_{k=i+r}^{j-1}\det b_k\right)
  \Theta_j^+,
\end{equation}
where the empty product is $1$.  In particular the far upper tail of the
size-$r$ connected-minor array has rank one in the sense that
\begin{equation}\label{eq:qsrankoneidentity}
 C_r(i,j)C_r(i+1,j+1)
 =C_r(i,j+1)C_r(i+1,j)
\end{equation}
whenever all four terms lie in the region $j-i\ge r$.
\end{proposition}

\begin{proof}
The two length-$r$ intervals are disjoint.  Factoring their generator
representation gives
\[
 A[I,J]
 =G_i^+\,(b_{i+r}\cdots b_{j-1})\,H_j^+.
\]
Taking determinants yields \eqref{eq:qsrankonetail}.  The four products of
transition determinants in \eqref{eq:qsrankoneidentity} have the same total
multiplicity, so the adjacent $2\times2$ minor vanishes identically, without
any invertibility assumption on the $b_k$.
\end{proof}

The factorization accounts for the vanishing adjacent minors in the
far upper part of the array.  We now compute the entries that survive
at the next step.  A block of size $r+1$ starting $s$ places above
the diagonal has $s$ row indices to the left of the overlap and $s$
column indices to its right.  We separate these two groups from the
indices common to both intervals.

Fix $0\le s\le r$, put
\begin{equation}\label{eq:qsfullbandq}
 q:=r+1-s,
\end{equation}
and consider
\[
 I=\{i,\ldots,i+r\},
 \qquad
 J=\{i+s,\ldots,i+s+r\}.
\]
Their overlap is
\[
 K=I\cap J=\{k,\ldots,m\},
 \qquad k=i+s,
 \qquad m=i+r,
 \qquad |K|=q.
\]
Let $G_{i,k}^{(s)}\in\F^{s\times r}$ have row indexed by
$u=i,\ldots,k-1$
\begin{equation}\label{eq:qsfullbandG}
 g_u b_{u+1}\cdots b_{k-1},
\end{equation}
and let $H_m^{(s)}\in\F^{r\times s}$ have column indexed by
$v=m+1,\ldots,m+s$
\begin{equation}\label{eq:qsfullbandH}
 b_{m+1}\cdots b_{v-1}h_v.
\end{equation}
For $s=0$ these matrices are empty.

Define local matrices $X_{k,q}\in\F^{r\times q}$,
$T_{k,q}\in\F^{r\times r}$, and $Y_{k,q}\in\F^{q\times r}$ by
\begin{align}\label{eq:qsfullbandlocal}
 (X_{k,q})_{*,v}&:=b_k\cdots b_{v-1}h_v
 &&(v=k,\ldots,m),\\
 T_{k,q}&:=b_k\cdots b_m,\\
 (Y_{k,q})_{u,*}&:=g_u b_{u+1}\cdots b_m
 &&(u=k,\ldots,m),
\end{align}
and form the bordered coupling matrix
\begin{equation}\label{eq:qscouplingC}
 \mathsf C_{k,q}:=
 \begin{bmatrix}
  X_{k,q}&T_{k,q}\\
  A[K,K]&Y_{k,q}
 \end{bmatrix}.
\end{equation}
Then the connected block has the exact rectangular factorization
\begin{equation}\label{eq:qsrectfactor}
 A[I,J]
 =
 \begin{bmatrix}G_{i,k}^{(s)}&0\\0&I_q\end{bmatrix}
 \mathsf C_{k,q}
 \begin{bmatrix}I_q&0\\0&H_m^{(s)}\end{bmatrix}.
\end{equation}

Cauchy--Binet expands the two outer factors using their maximal
minors.  Listed in a fixed order, the $s\times s$ minors of $G$ and
$H$ are their \emph{Pl\"ucker coordinates}.  For $S,T\subseteq[r]$
with $|S|=|T|=s$, let
\[
 \Delta_S(G):=\det G[:,S],
 \qquad
 \Delta_T(H):=\det H[T,:],
\]
and let $\kappa_{S,T}^{(q)}(k)$ be the $(r+1)\times(r+1)$ minor of
$\mathsf C_{k,q}$ obtained by taking the state rows $S$ together with all
$q$ overlap rows, and all $q$ overlap columns together with the state
columns $T$.  Write
\begin{equation}\label{eq:qscouplingK}
 \mathsf K_{k,q}^{(s)}
 :=\bigl(\kappa_{S,T}^{(q)}(k)\bigr)_{|S|=|T|=s}.
\end{equation}

\begin{theorem}
\label{thm:qsfullbandplucker}
With the notation above,
\begin{equation}\label{eq:qsfullbandplucker}
 C_{r+1}(i,i+s)
 =
 \sum_{\substack{|S|=s\\|T|=s}}
 \Delta_S\!\left(G_{i,k}^{(s)}\right)
 \kappa_{S,T}^{(q)}(k)
 \Delta_T\!\left(H_m^{(s)}\right).
\end{equation}
Equivalently, if $\operatorname{Pl}_s$ denotes the vector of $s$th Pl\"ucker
coordinates,
\begin{equation}\label{eq:qsfullbandpairing}
 C_{r+1}(i,i+s)
 =\operatorname{Pl}_s\!\left(G_{i,k}^{(s)}\right)
  \mathsf K_{k,q}^{(s)}
  \operatorname{Pl}_s\!\left(H_m^{(s)}\right).
\end{equation}
The local coupling operator acts on $\Lambda^s\F^r$ and therefore has size
\begin{equation}\label{eq:qspascaldim}
 \binom rs=\binom r{q-1}.
\end{equation}
As one moves from the outer boundary $s=r$ to the main diagonal $s=0$, the
coupling dimensions form the Pascal row
\[
 1,\ r,\ \binom r2,\ldots,\ r,\ 1.
\]
The lower half-band has the transposed description obtained from the lower
quasiseparable generators.
\end{theorem}

\begin{proof}
Apply Cauchy--Binet twice to \eqref{eq:qsrectfactor}.  A nonzero maximal
minor of the left rectangular factor must select all $q$ identity columns
and exactly $s$ state columns $S$; its determinant is
$\Delta_S(G_{i,k}^{(s)})$.  A nonzero maximal minor of the right factor must
select all $q$ identity rows and exactly $s$ state rows $T$; its determinant
is $\Delta_T(H_m^{(s)})$.  The intervening maximal minor of
$\mathsf C_{k,q}$ is exactly $\kappa_{S,T}^{(q)}(k)$.  Summing over $S,T$
gives \eqref{eq:qsfullbandplucker}.  No genericity or invertibility
assumption is required.
\end{proof}

\begin{proposition}
\label{prop:qscouplinggeneric}
For every $r$ and $0\le s\le r$, the matrix
$\mathsf K_{k,q}^{(s)}$, $q=r+1-s$, is generically invertible.
\end{proposition}

\begin{proof}
It suffices to give one specialization.  Set the local transitions to
$b_k=\cdots=b_m=I_r$, set all local upper generators $g,h$ equal to zero,
and take $A[K,K]=I_q$.  Then
\[
 \mathsf C_{k,q}
 =\begin{bmatrix}
 0_{r\times q}&I_r\\
 I_q&0_{q\times r}
 \end{bmatrix}.
\]
The coupling minor vanishes unless $S=T$, while for $S=T$ it equals
$(-1)^{sq}$.  Hence
\[
 \mathsf K_{k,q}^{(s)}=(-1)^{sq}I_{\binom rs}.
\]
Its determinant is nonzero.  Since the determinant of
$\mathsf K_{k,q}^{(s)}$ is polynomial in the local data, invertibility holds
on a nonempty Zariski-open set.
\end{proof}

\begin{corollary}
\label{cor:qsouterboundary}
For $s=r$ the coupling space is one-dimensional.  With
\begin{equation}\label{eq:qschi}
 \chi_k^+:=
 \det\begin{bmatrix}h_k&b_k\\d_k&g_k\end{bmatrix},
 \qquad d_k:=a_{kk},
\end{equation}
we obtain
\begin{equation}\label{eq:qsouterboundary}
 C_{r+1}(i,i+r)
 =\Gamma_i^+\,\chi_{i+r}^+\,\Theta_{i+r+1}^+.
\end{equation}
On the open chart where $\chi_{i+r}^+\ne0$, the outer edge retreats locally
exactly when one of the consecutive maximal generator minors
$\Gamma_i^+$ or $\Theta_{i+r+1}^+$ vanishes.  For inner diagonals, local
narrowing is governed instead by the bilinear equation
\eqref{eq:qsfullbandpairing}; genuine cancellation may occur even when all
individual Pl\"ucker coordinates are nonzero.
\end{corollary}

\begin{remark}
\label{rem:qsnovelty}
Quasiseparable generators and their low-rank off-diagonal blocks are standard,
and rank-one Green matrices have classical factorizations of their minors;
see the modern account \cite{DelgadoPenaPena2023}.  We therefore do not regard
support vanishing or generator factorization alone as the point of the
result.  The condensation-specific statement is that the last nonbanded
connected-minor layer has rank-one far tails, the next Dodgson layer is a
canonical fixed band, and the whole surviving band is organized by the
exterior hierarchy \eqref{eq:qspascaldim}.  The outer product
\eqref{eq:qsouterboundary} is the one-dimensional endpoint of this hierarchy.
\end{remark}

For the specialization $A=D+UV^T$, with
$D:=\operatorname{diag}(d_1,\ldots,d_n)$ and
$U,V\in\F^{n\times r}$, all surviving connected minors have the
explicit diagonal-minor expansion of
\cite[Proposition~4.3]{AlekseyevKhomovskyVapor2026}.  In particular,
the outer edge is
\[
 C_{r+1}(i,i+r)=(-1)^r d_{i+r}
 \det U[i:i+r-1,:]\,\det V[i+r+1:i+2r,:].
\]
Only one product occurs here because the two index intervals overlap
in just one position.

\begin{remark}
\label{rem:qstoeplitzexp}
When the data are translation invariant and the quasiseparable generators come
from finitely many exponential modes, the consecutive Pl\"ucker coordinates
in \eqref{eq:qsfullbandplucker} are Casoratian/exponential sequences, while
the local coupling matrices are translation invariant up to the natural
gauge.  Thus the critical rank-one tails are geometric and the surviving band
is Toeplitz up to gauge.  This gives a structural explanation for the finite-sum
separable and exponential examples in which repeated condensation produces a
clean band rather than merely an arbitrary sparse descendant.
\end{remark}

\section{Discussion and open problems}\label{sec:conclusion}

Two calculations determine the recurrence for a growing block.
First, a linear system of size $m_1+m_2$ recovers the recurrence for
the shifted values next to the edge of the band.  Second, we follow
the minors that give the principal value.  Reflection can reduce the
number of minors we need.  By varying the beginning of the arrays and
keeping their tails fixed, we proved that the resulting local orders
are best possible for generic symmetric data in odd characteristic and
generic skew-symmetric data in characteristic different from two.

Special families can admit shorter recurrences.  For a sum of two
exponentials we found a conserved ratio of three consecutive
determinants.  For odd powers of the distance between indices we
obtained a bound by counting repeated characteristic roots with their
multiplicities.  The bound in \eqref{eq:struct-poly-improved-degree}
is attained generically for powers $1,3,5$.  Is it attained for every
higher odd power?  For diagonals that vary with position, a different
issue arises.  Successive updates use coefficients at different
positions, so inserting the current coefficients into the polynomial
for a constant matrix can give an incorrect recurrence.

Two questions concern how to represent the same calculation in
different coordinates.  For an ordinary banded matrix one can record
minors along the boundary of a growing block.  With two independent
layers, the pairing of Section~\ref{sec:rawreflectiongeneral} gives the
Hodge reduction, but there need be no single ordinary matrix whose
boundary columns supply its coefficients.  Can one update a suitable
set of two-layer boundary minors directly, perhaps by keeping finitely
many additional quantities?

When an ordinary matrix realizing both layers is available, as in
\cite{AlekseyevKhomovskyVapor2026}, one can compare the entire sets of
intermediate quantities.  When is there an explicit change of coordinates
between the boundary minors and the states constructed from the Q-system
or T-system?  Such a change must respect the reflection pairing and
the chosen continuation through zero denominators.

\section*{Acknowledgements}

The authors acknowledge the use of ChatGPT (OpenAI) for assistance with
the preparation of this manuscript.  The authors are responsible for
its content.

\end{document}